\newif\ifpaperclassavailable
\IfFileExists{paper.cls}{\paperclassavailabletrue}{\paperclassavailablefalse}
\ifpaperclassavailable
\documentclass[a4paper,11pt]{paper}
\else
\documentclass[a4paper,11pt]{article}
\usepackage{sectsty}
\newcommand{\titlefont}[1]{\gdef\papertitlefont{#1}}
\newcommand{\paperinstitution}{}
\newcommand{\institution}[1]{\gdef\paperinstitution{#1}}
\makeatletter
\renewcommand{\@maketitle}{\newpage\null\vskip 2em
\begin{center}{\papertitlefont\@title\par}\vskip 1.5em
{\large\lineskip .5em\begin{tabular}[t]{c}\@author\end{tabular}\par}
\vskip .7em{\paperinstitution\par}
\vskip 1em{\large\@date}\end{center}\par\vskip 1.5em}
\makeatother
\fi
\usepackage{amsmath,amssymb,amsthm,mathtools,mathrsfs,booktabs,enumitem,array,xcolor,graphicx,tikz,microtype}
\usetikzlibrary{arrows.meta,calc,positioning,decorations.pathreplacing}
\usepackage[english]{babel}
\usepackage{float,needspace}
\usepackage[top=1in,left=1in,right=1in,bottom=0.8in]{geometry}
\sectionfont{\Large\sffamily\bfseries\color{black!50!blue}}
\subsectionfont{\large\sffamily\bfseries\color{black!50!blue}}
\titlefont{\LARGE\sffamily\bfseries\color{black!50!blue}}
\usepackage[hidelinks,hypertexnames=false]{hyperref}
\hypersetup{pdftitle={Exact triangles for rational tangle replacement},pdfauthor={Eaman Eftekhary}}
\setlist{leftmargin=*,itemsep=3pt}
\numberwithin{equation}{section}
\newtheorem{thm}{\bfseries\color{black!50!blue} Theorem}[section]

\newtheorem{lemma}[thm]{\bfseries\color{black!50!blue} Lemma}

\newtheorem{prop}[thm]{\bfseries\color{black!50!blue} Proposition}

\newtheorem{cor}[thm]{\bfseries\color{black!50!blue} Corollary}

\newtheorem{definition}[thm]{\bfseries\color{black!50!blue} Definition}
\newtheorem{conj}[thm]{\bfseries\color{black!50!blue} Conjecture}

\renewenvironment{proof}[1][Proof]{\par\vspace{1.0ex}\noindent{\sffamily\bfseries\color{black!50!blue}#1.}\enspace}{\unskip\nobreak\hfill\rule{5pt}{5pt}\par\medskip}
\DeclareMathOperator{\Hom}{Hom}
\DeclareMathOperator{\End}{End}
\DeclareMathOperator{\HF}{HF}
\DeclareMathOperator{\CF}{CF}
\DeclareMathOperator{\CFK}{CFK}
\DeclareMathOperator{\Cone}{Cone}
\DeclareMathOperator{\coker}{coker}
\DeclareMathOperator{\corank}{corank}
\DeclareMathOperator{\rank}{rank}

\DeclareMathOperator{\im}{im}

\DeclareMathOperator{\SpinC}{Spin^c}

\newcommand{\FF}{\mathbb F}
\newcommand{\Sbb}{\mathbb S}
\newcommand{\Sigmai}{\Sigma^{\rm i}}
\newcommand{\Sigmao}{\Sigma^{\rm o}}
\newcommand{\Hbb}{\mathbb H}
\newcommand{\Z}{\mathbb Z}
\newcommand{\Q}{\mathbb Q}
\newcommand{\R}{\mathbb R}

\newcommand{\K}{\mathbf{k}}

\newcommand{\HFK}{\operatorname{HFK}}
\newcommand{\HFKh}{\widehat{\HFK}}
\newcommand{\id}{\operatorname{id}}

\newcommand{\PDom}{\operatorname{Period}}

\newcommand{\pp}{\mathbf p}
\newcommand{\qq}{\mathbf q}
\newcommand{\zz}{\mathbf z}
\newcommand{\ww}{\mathbf w}

\newcommand{\Hcal}{\mathcal H}
\newcommand{\Hcalo}{\Hcal^{\rm o}}
\newcommand{\Fmap}{\mathsf F}
\newcommand{\Gmap}{\mathsf G}
\newcommand{\Hmap}{\mathsf H}
\newcommand{\fmap}{\mathsf f}

\newcommand{\hmap}{\mathsf h}
\newcommand{\alphas}{\boldsymbol\alpha}
\newcommand{\betas}{\boldsymbol\beta}
\newcommand{\betaso}{\betas^{\rm o}}
\newcommand{\gammas}{\boldsymbol\gamma}

\newcommand{\spinc}{\mathfrak s}
\newcommand{\ones}{\mathbf 1}

\newif\ifshowrevisions
\showrevisionstrue
\newcommand{\rev}[1]{{\ifshowrevisions\color{red!80!black}\else\color{black}\fi#1}}

\title{Exact Triangles for Rational Tangle Replacements}
\author{Eaman Eftekhary}
\institution{\small\sf School of Mathematics, Institute for Research in Fundamental Sciences (IPM), Tehran, Iran}
\date{\rev{Draft---4 December 2026}}
\begin{document}
\maketitle

\begin{abstract}
We give mapping-cone formulas for computing the knot Floer homology
of rational tangle replacements in closed oriented $3$-manifolds.
Fix an oriented exterior tangle whose closed components are null-homologous
and whose two arcs become null-homologous after closure by paths in the
replacement ball. After a single choice of boundary
parametrization, the knot Floer groups of the six reference fillings
of slopes $0,\infty,\pm\tfrac12,\pm2$, together with sixteen Hopf maps between them, determine those of every rational completion compatible with the
exterior orientation, in the relative Maslov and total Alexander
gradings of each ambient $\SpinC$ summand. The same reference data recover
the relatively $\delta$-graded groups without the orientation
restriction. A new slope uses two reference groups and four maps,
combined with universal graded coefficient matrices. In the chosen
parametrization these matrices depend only on the target slope.
The exterior calculations and the universal matrices can therefore
be tabulated separately and reused.

The construction extends the crossing-and-resolution skein triangle.
The two crossing fillings of slopes $1,-1$ recover the relatively
$\delta$-graded groups of every target $r=p/q$ with $p^2>3q^2$ or
$q^2>3p^2$, and the full grading whenever the three fillings have
compatible orientations. The proof constructs homogeneous exact
triangles for rational curves on the pillowcase and transfers them
to common Heegaard diagrams. The resulting cone formulas use the
reference maps on homology and recover the graded hat groups by
finite-dimensional linear algebra.

\end{abstract}

\section{Introduction}\label{sec:introduction}
Exact triangles have played a central role in the development of
knot and link Floer homology, introduced by Ozsv\'ath--Szab\'o and
Rasmussen~\cite{OSknots,OSlinks,Rasmussen}; see
\cite{Ef-LFH} for the non-null-homologous case. They relate the invariants of
three-manifolds under surgery~\cite{OS} and those of links under
local changes of a diagram. In knot Floer theory, the oriented skein
sequence relates a positive crossing, a negative crossing, and their
oriented resolution~\cite{OSknots,OSSkein}. In rational-tangle
coordinates these are the fillings of slopes $1,-1,0$.
Manolescu's unoriented triangle relates a crossing to its two
resolutions~\cite{Manolescu}. Tangle versions of these
relations are developed in \cite{PW,VVW}. Unlike a skein relation for a knot
polynomial, an exact triangle involves maps as well as invariants.
Knowing these maps makes it possible to recover the homology of one
link from the groups of two simpler links, rather than merely to
relate their Euler characteristics.

This observation suggests a question about rational tangle
replacement. If the exterior of a tangle is fixed, how much of its
Floer theory must be computed to determine the groups of all its
rational completions? In~\cite{E25}, we constructed skein triangles
for the slope triples $(0,1,2n+1)$ and described how exact triples of
comparison generators give knot Floer triangles. Two fixed fillings
thus suffice for the corresponding family of odd integral slopes.
Here six reference fillings suffice for every rational slope. A single normalization of the boundary parametrization
for a prescribed exterior orientation also allows us to construct the
Maslov and Alexander gradings, separately in each ambient $\SpinC$
summand, for every compatible filling. The essential point is that
the maps depending on the exterior may be computed before the target
slope is specified; the remaining calculation is a mapping cone with
coefficient matrices determined by the local geometry.

Let $Y$ be a closed, connected, oriented $3$-manifold, let
$B\subset Y$ be a ball, and let $T\subset Y\setminus\operatorname{int}(B)$
be an exterior tangle with four endpoints and possibly closed
components. Assume throughout that each closed component, and each exterior
arc closed by a path in $B$, is null-homologous in $Y$. This is
automatic for $Y=S^3$ and ensures that all rational completions
are componentwise null-homologous.  Choose a parametrization of
$\partial B$, let $R_r\subset B$ denote the rational tangle determined by the slope $r$ and write
\[
 L_r=T\cup R_r,\qquad r\in\Q\cup\{\infty\}.
\]
A common bridge diagram and common marked points give complexes
$C_r$ for the links $L_r$ (decorated with marked points) and homology groups $\Hbb_r(T)=H_*(C_r)$ over
$\FF=\Z/2$. Write $\Hbb_r(T,\spinc)$ for their summands indexed
by $\spinc\in\SpinC(Y)$, and suppress $(T,\spinc)$ when these
are fixed. We use $\delta=M-A$, where $M$ is the Maslov grading
and $A$ is the full total Alexander grading.
For the closed components $K_1,\ldots,K_\ell$ of $T$, keep their
individual Alexander gradings $A_1,\ldots,A_\ell$. When the fillings
extend a fixed orientation of the exterior strands, let $A_0$ be
the sum of the Alexander gradings of the components meeting $B$.
Their number may change under replacement, but
$A=A_0+A_1+\cdots+A_\ell$ is defined for every oriented filling.

The statements use compatible relative Maslov origins and affine
Alexander origins. In a torsion $\SpinC$ summand the relative
Maslov and $\delta$ gradings are integral, while in a nontorsion summand
they are read modulo the divisibility $d(\spinc)$ of $c_1(\spinc)$
on $H_2(Y;\Z)$. The Alexander coordinates remain affine integral.
Section~\ref{sec:gradings} specifies these conventions and the known
factors relating the common pointed groups to the usual hat groups.

If $r=p/q$ and $r'=p'/q'$ satisfy $|pq'-p'q|=2$, gluing their
rational tangles along the parametrized boundaries, with the
boundary orientation reversed, gives a comparison Hopf link
(or its mirror). Choose the geometric basis of four generators
in its hat knot Floer group. Triangle counts with these generators
as comparison corners define four \emph{Hopf comparison maps} (or simply \emph{Hopf maps}) 
$\Hbb_r\to\Hbb_{r'}$. Reversing the comparison gives
four maps in the other direction. The superscript $*$ on the
reverse Hopf maps below denotes this reversal (and not the linear dual). In the global diagrams, each
local generator is paired with the continuation generators on
the unchanged curves; Section~\ref{sec:gluing} gives the
construction. 

\begin{thm}
	\label{thm:main-two}
	Fix an exterior tangle $T\subset Y\setminus\operatorname{int}(B)$ as above and $\spinc\in\SpinC(Y)$. 	Let 
	\[\hmap_j:\Hbb_{+1}(T,\spinc)\to\Hbb_{-1}(T,\spinc)\qquad\text{and}\qquad \hmap^*_j:\Hbb_{-1}(T,\spinc)\to\Hbb_{+1}(T,\spinc),\qquad\text{for}\ \ j=1,2,3,4\]
	denote the Hopf maps.
	For every reduced slope $r=p/q$ with $q\geq0$ and
	$p^2>3q^2$, there are graded \emph{coefficient spaces}
	$V^r_+,\, V^r_-$ and $V$ over a finite extension $\K/\FF$, of dimensions $|p+q|,\, |p-q|$ and $2$ respectively,
	which admit exact triangles
	\begin{equation}\label{eq:intro-two-triangle}
		\begin{tikzpicture}[>=Stealth,baseline=(a.base)]
			\node (a) at (0,0) {$\Hbb_{+1}(T,\spinc)\otimes V^r_{+}$};
			\node (b) at (4.0,0) {$\Hbb_{-1}(T,\spinc)\otimes V^r_{-}$};
			\node (c) at (8.0,0) {$\Hbb_{-1}(T,\spinc)\otimes V^r_{-}$};
			\node (d) at (12.0,0) {$\Hbb_{+1}(T,\spinc)\otimes V^r_{+}$};
			\node (e) at (2,-1.5) {$\Hbb_{r}(T,\spinc)\otimes V$};
			\node (f) at (10,-1.5) {$\Hbb_{1/r}(T,\spinc)\otimes V$};
			\draw[->] (a)--node[above] {$\Fmap_r$}(b);
			\draw[->] (b)--(e);
			\draw[->] (e)--node[right] {$^{[1]}$}(a);
			\draw[->] (c)--node[above] {$\Fmap_{1/r}$}(d);
			\draw[->] (d)--(f);
			\draw[->] (f)--node[right] {$^{[1]}$}(c);
		\end{tikzpicture}
	\end{equation}
	The {\emph{cone maps}} $\Fmap_r$ and $\Fmap_{1/r}$ are of the form
	\[
	\begin{aligned}
		\Fmap_r=\sum_{j=1}^4\hmap_j\otimes A_j^r\quad\text{and}\quad
		\Fmap_{1/r}=\sum_{j=1}^4\hmap_j^*\otimes A_j^{1/r},\quad\text{where}\quad
		A_j^r:V^r_+\longrightarrow V^r_-,\quad 
		A_j^{1/r}:V^r_-\longrightarrow V^r_+.
	\end{aligned}
	\]
	The spaces $V^r_\pm$ and the matrices $A_j^{r}$ and $A_j^{1/r}$ 
	may be chosen using only $r$, independently
	of the exterior $T$. Each coefficient space is supported in one
	$\delta$-degree. The same underlying spaces occur in both
	triangles, with relative grading shifts chosen separately for
	each triangle. The triangles preserve the relative
	$(\delta,A_1,\ldots,A_\ell)$ grading. In particular,
	\[
	\Hbb_r(T,\spinc)\otimes V\cong H_*(\Cone(\Fmap_r)),\qquad
	\Hbb_{1/r}(T,\spinc)\otimes V\cong H_*(\Cone(\Fmap_{1/r})).
	\]
	For either displayed target separately, if the chosen exterior
	orientation extends over the two crossing fillings and that target,
	the corresponding cone isomorphism also respects
	$(M,A_0,A_1,\ldots,A_\ell)$, with
	$V=\K_{(0,0)}\oplus\K_{(1,1)}$. The two cones may use different
	colorings and coefficient gradings. 
\end{thm}

For a calculation in the full Alexander grading, the reference fillings
must extend the chosen orientation of the exterior strands. In contrast
with the prescribed crossing coordinates of Theorem~\ref{thm:main-two},
we are free to choose the parametrization of $\partial B$ before
specifying the reference fillings. In the pillowcase parametrization
$\partial B=(\R^2/(2\Z)^2)/\{\pm1\}$, the four markings are
identified with the elements of $(\Z/2)^2$.
In appropriate coordinates, the $w$ corners are $(0,0),(1,1)$, the $z$
corners are $(0,1),(1,0)$, and each strand in the exterior connects a $w$ marking to a $z$ marking. A rational slope $r=p/q$ corresponds to a filling that extends the exterior orientation if and only if $p+q$ is odd. In particular, 
the six reference fillings of slopes $0,\infty,\pm1/2,\pm2$ all
extend the exterior orientation. All slope labels in the following theorem
refer to this single normalized parametrization.

\begin{thm}[Rational Reconstruction]\label{thm:main-all}
Let $T$ be an oriented exterior tangle as above. Consider the
six reference groups of slopes $0,\infty,\pm\tfrac12,\pm2$ and the four
Hopf maps on each directed arrow in
\begin{equation}\label{eq:graded-reference-data}
 -\frac12\longrightarrow\infty\longrightarrow\frac12,
 \qquad 2\longrightarrow0\longrightarrow-2.
\end{equation}
These data, with their gradings, determine, for every reduced slope
$r=p/q$ and each $\spinc\in\SpinC(Y)$, the group $\Hbb_r(T,\spinc)$
in the relative $(\delta,A_1,\ldots,A_\ell)$ grading. If $p+q$ is odd,
then $L_r$ extends the chosen exterior orientation and the same data
determine $\Hbb_r(T,\spinc)$ in the full grading
$(M,A_0,A_1,\ldots,A_\ell)$.
More precisely, for each slope $r\notin\{0,\infty,\pm2,\pm\tfrac12\}$, one of the four arrows $(r_0,r_1)$ in
\eqref{eq:graded-reference-data} admits graded coefficient spaces
$V_0,V_1$,  four maps $A_0^j:V_0\to V_1$ over a finite extension
$\K/\FF$ depending only on $r$ in the normalized coordinates, and four Hopf maps $\fmap^j$   on this arrow, so that
\begin{equation}\label{eq:intro-graded-cone-map}
 \Gmap_r=\sum_{j=1}^4 \fmap^j\otimes A_0^j:
 \Hbb_{r_0}(T,\spinc)\otimes V_0
 \longrightarrow\Hbb_{r_1}(T,\spinc)\otimes V_1
\end{equation}
has degree zero and gives a graded vector-space isomorphism
\begin{equation}\label{eq:intro-graded-cone}
 \Hbb_r(T,\spinc)\otimes V
 \cong H_*(\Cone(\Gmap_r)),\qquad
 \dim_\K V=2.
\end{equation}
This isomorphism respects $(\delta,A_1,\ldots,A_\ell)$ in general.
If $p+q$ is odd, it respects $(M,A_0,A_1,\ldots,A_\ell)$ with
$V=\K_{(0,0)}\oplus\K_{(1,1)}$ in the $(M,A_0)$ degrees.
With compatible origins, the coefficient spaces have
$\delta=A_1=\cdots=A_\ell=0$. 
The isomorphism need not be canonical. Tensor products involving
$\K$-coefficient spaces are taken after extending the reference groups
from $\FF$ to $\K$.
\end{thm}

For a given oriented rational completion, the normalization is
performed using the orientation it induces on $T$. 
Once performed, it is fixed for all further
completions extending the same exterior orientation. In particular,
the full grading statement has no slope-range restriction other
than $p+q$ being odd, which is precisely orientation
compatibility in these coordinates. If no orientation is prescribed,
one can choose an orientation for any given completion and restrict
it to $T$ before normalizing. A reference filling already has its
group among the prescribed data.

The separation between the exterior and the filling parameter is
reminiscent of the rational surgery formulas in Heegaard Floer theory,
where the filtered knot complex governs the Floer groups of rational
surgeries~\cite{OSrational,Ef-surgery,HL-surgery}; see
also the recent reformulation using exact triangles in the
Fukaya category of the torus~\cite{ZemkeSurgery}. Here the exterior data consist of homology
groups and maps between them. For a fixed oriented exterior, one
records the six graded reference groups and sixteen Hopf maps in
\eqref{eq:graded-reference-data}, including their $\SpinC$ labels
and grading shifts. Independently of the exterior, the coefficient
matrices and their gradings may be tabulated for each normalized
slope. These two collections can be used repeatedly: the first for
different fillings of one exterior, and the second for the same
rational replacement in different exteriors. Once the relevant
matrices are available, a new filling requires only a block map and
the computation of its kernels and cokernels in the desired degrees.
This is particularly useful when the reference fillings are easier
to analyze than the target links, or when several replacements of a
single tangle are to be compared.

The organization of rational replacements into families is natural
also from a geometric perspective. The Montesinos trick identifies the
double branched covers of rational completions with Dehn fillings of a
fixed manifold with torus boundary. McCoy and Zentner~\cite{MZ23}
use this correspondence to study proper rational unknotting, where a
replacement preserves the endpoint pairing. On the Floer-theoretic
side, Zibrowius~\cite{Zib20} constructs an invariant of a four-ended
tangle and expresses link Floer homology through a gluing formula.
In the immersed-curve description, rational completions are obtained
by pairing the exterior invariant with rational curves on the
four-punctured sphere. Our construction uses the same local geometry
but takes the Floer groups and maps of a finite collection of actual
completions as the reference data. In this respect it complements the
gluing formalism: the calculation can be carried out without first
determining an invariant of the exterior tangle itself.

Rational replacements also occur naturally in bounds for unknotting.
Alishahi and the author~\cite{AE20} showed that the torsion order of
minus knot Floer homology bounds the unknotting number. The
author~\cite{Eft25} subsequently proved that this torsion order bounds
the number of orientation-preserving rational replacements needed to
unknot a knot, and hence also the number of proper rational
replacements. A different specialization of the knot Floer complex
gives a bound without the orientation restriction. These bounds
extend to replacements involving more strands~\cite{EftTor}.
Iltgen, Lewark and Marino~\cite{ILM25} obtain analogous bounds for
proper rational unknotting from Khovanov homology. The cone formulas
provide a complementary way of studying these questions.

The proof separates the local geometry from its application to
links. Section~\ref{sec:pillowcase} describes the pillowcase (the
sphere with four punctures), on which rational tangles correspond
to simple closed curves $\beta_{p/q}$. Their signed intersection
determinants give the numerical obstruction $\kappa$ and lead to
a conjecture about exactness for arbitrary admissible triples.
Although the conjecture remains open in general,
Section~\ref{sec:local-proof} establishes the family
$(\infty,1/2,-p/q)$ needed for the main theorems. Triangle counts,
a marked-point calculation detecting the continuation unit, and
an induction on rational slopes give the coefficient matrices; the technical construction is in Appendix~\ref{app:coefficient-construction}.
Section~\ref{sec:gluing} transfers these local triangles to common
Heegaard diagrams for rational completions. Section~\ref{sec:gradings}
then treats the orientation condition, proves the graded refinement,
and completes the proofs of the main theorems. The homogeneous
coefficient construction is proved in
Appendix~\ref{app:full-alexander}, using graded rank charts and
incidence estimates in the Farey assembly.

\paragraph{\color{black!50!blue} Acknowledgment.}
The author thanks the Beijing International Center for Mathematical
Research (BICMR) for its warm hospitality during the visit in which part
of this work, particularly its final stages, was carried out.

\section{The pillowcase, signed determinants, and the exactness conjecture}\label{sec:pillowcase}

Let $\Sbb$ be a sphere with four marked points, called the
\emph{pillowcase}. We regard these points as punctures for all
Floer counts. Its double cover branched at the marked points is
the torus:
\[\Sbb=\widetilde{\Sbb}/\bigl((x,y)\sim(-x,-y)\bigr)\qquad\text{where}\qquad
 \widetilde{\Sbb}=\R^2/(2\Z)^2.\]
The four branch points are the images of $\Z^2$. For a primitive
vector $(p,q)$, use the family of lines
\[
 \mathcal L_{p/q}^{k+1/2}
 =\{(x,y)\in\R^2:px+qy=k+\tfrac12\},\qquad k\in\Z,
\]
where the slope label $p/q$ records the normal vector to these lines.
We choose $q>0$ for finite slopes and $(p,q)=(1,0)$ for
$\infty$; the vectors $(p,q)$ and $(-p,-q)$ represent the same
slope. All the lines in this family project to one simple closed
curve, denoted by $\beta_{p/q}=\beta_{(p,q)}$. The curve separates
the pillowcase into two disks, each containing two punctures.

Equip the punctured pillowcase with an area form. For distinct
slopes $v,w$, the curves $\beta_v,\beta_w$ determine the Floer
group $\HF(\beta_v,\beta_w)$ over a field extension $\K$ of
$\FF$, which is usually dropped from the notation. Its differential counts strips avoiding the punctures,
and the group is invariant under Hamiltonian isotopies supported
away from them. The straight representatives bound no
puncture-free bigons, so the differential is zero and the
intersection points form a basis. Consequently
\begin{equation}\label{eq:pair-intersection}
 \#(\beta_v\cap\beta_w)=\dim_\K\HF(\beta_v,\beta_w)
       =2|\det(v,w)|.
\end{equation}

\begin{figure}[t]
\centering
\begin{tikzpicture}[scale=2.5]
 \fill[blue!3] (0,0) rectangle (2,2);
 \draw[gray!55,dashed] (0,0) rectangle (2,2);
 \draw[gray!25] (1,0)--(1,2) (0,1)--(2,1);
 \fill[teal!13] (.5,1)--(.5,1.5)--(1,1.25)--cycle;
 \draw[blue!75!black,very thick] (.5,0)--(.5,2);
 \draw[teal!75!black,very thick] (0,1.75)--(2,.75);
 \draw[orange!85!black,very thick] (0,.75)--(2,1.75);
 \foreach \x in {0,1,2}{\foreach \y in {0,1,2}{
   \fill[black!80] (\x,\y) circle (1.3pt);}}
 \node[blue!75!black,above] at (.5,2.05) {$\beta_\infty$};
 \node[teal!75!black,right] at (2.04,.75) {$\beta_{1/2}$};
 \node[orange!85!black,right] at (2.04,1.75) {$\beta_{-1/2}$};
\end{tikzpicture}
\caption{Chosen lifts of three rational curves. The dots are integer
lattice points above the four punctures, and the dashed square is a
$2\times2$ period cell. Only one lift of each curve is drawn; each
line continues beyond the displayed cell.}
\label{fig:planar}
\end{figure}
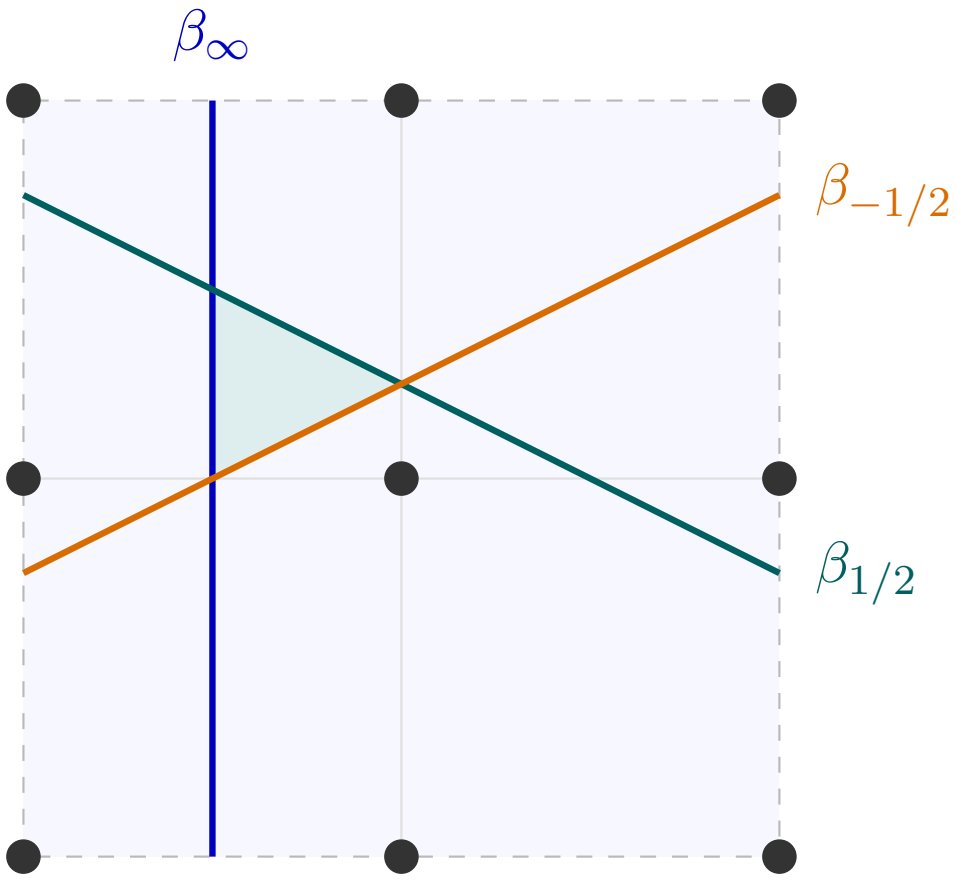

\begin{definition}\label{def:admissibility}
A triple $(v_0,v_1,v_2)$ of slopes is \emph{admissible} when there is a nonzero
linear functional $\lambda$, called a {\emph{witness}}, with
\[
\lambda:(\Z/2)^2\longrightarrow\Z/2,
\qquad\lambda(v_i\bmod2)=1\quad(i=0,1,2).
\]
Write $\beta\otimes V$ for the direct sum of graded copies of
$\beta$ specified by a finite-dimensional graded space $V$.
A map from $\beta\otimes V$ to $\beta'\otimes V'$ is a sum of
intersection generators between $\beta$ and $\beta'$ with coefficients in $\Hom_\K(V,V')$.
An admissible triple is \emph{exact} if there are nonzero such
spaces $V_i$, over a finite extension $\K/\FF$, and an exact
triangle
\[
 \beta_{v_0}\otimes V_0\xrightarrow{f_0}
 \beta_{v_1}\otimes V_1\xrightarrow{f_1}
 \beta_{v_2}\otimes V_2\xrightarrow{f_2}
 (\beta_{v_0}\otimes V_0)[1].
\]
Here exactness means that $\beta_{v_2}\otimes V_2$ is equivalent
to the Floer mapping cone of $f_0$, with $f_1,f_2$ the cone
maps. The equivalence is given by closed maps whose compositions
are homotopic to the continuation maps. All products and
homotopies are defined by polygons avoiding the punctures.
\end{definition}

Pairing this triangle with a test curve, or a properly embedded
arc joining punctures, gives the ordinary mapping cone of the
induced Floer map, and hence the corresponding exact sequence
on Floer homology. Section~\ref{sec:local-proof} gives the
polygon identities that establish this cone equivalence.

If an integral coordinate change acts on slope vectors by
$M\in\mathrm{SL}(2,\Z)$, it transports the witness to
$\lambda\circ M^{-1}$ modulo two. Since a primitive vector has
nonzero reduction modulo two, a witness exists precisely when
the three reductions omit at least one of the three nonzero
vectors of $(\Z/2)^2$.

For an ordered triple $(v_0,v_1,v_2)$ of distinct slopes, set
\begin{equation}\label{eq:signed}
\Delta_0=\det(v_1,v_2),\quad
\Delta_1=\det(v_2,v_0),\quad
\Delta_2=\det(v_0,v_1),
\qquad a_i=|\Delta_i|.
\end{equation}
We choose the contributing cyclic orientation, characterized by
\begin{equation}\label{eq:positive-product}
\Delta_0\Delta_1\Delta_2<0.
\end{equation}
This convention matches the orientation of nontrivial planar triangle
counts in \cite{ES26}. Changing the representative $v_i$ to $-v_i$ (which does not change the corresponding rational slope) changes two determinants and does not change their product. 
Define
\begin{equation}\label{eq:kappa}
\kappa(v_0,v_1,v_2)=\Delta_0^2+\Delta_1^2+\Delta_2^2
+2\Delta_0\Delta_1\Delta_2,\quad
 g=\gcd(a_0,a_1,a_2).
\end{equation}
Under \eqref{eq:positive-product},
\[
\kappa=a_0^2+a_1^2+a_2^2-2a_0a_1a_2.
\]
The value is invariant under the numerical quotient mutations
\begin{equation}\label{eq:mutation-numerical}
(a,b,c)\longmapsto (2bc-a,c,b)
\end{equation}
and their cyclic counterparts. 

\begin{prop}\label{prop:numerical}
Let $(v_0,v_1,v_2)$ be an exact triple of distinct slopes, and let $a_i$ and $g$ be as in \eqref{eq:signed} and \eqref{eq:kappa}. Then
\[
\dim V_i=\frac{Na_i}{g}\quad\text{for some } N\in\Z_{>0}\qquad\text{and}
\qquad \kappa\le2g^2.
\]
The equality case $\kappa=2g^2$ is constructed by evaluation
triangles and their permitted quotient mutations.
\end{prop}
\begin{proof}
Set $v_i=(p_i,q_i)$, $\beta_i=\beta_{v_i}$, and
$n_i=\dim_\K V_i$. Let $\alpha_i$ be the projection of the
union 
\[\{p_ix+q_iy=0\}\cup\{p_ix+q_iy=1\}.\] 
It consists of two arcs disjoint from
$\beta_i$, one joining the two punctures in each complementary
disk. 
Pairing the exact triangle with $\alpha_i$ gives
\[
 \HF(\alpha_i,\beta_{i+1})\otimes V_{i+1}
 \xrightarrow{\simeq}
 \HF(\alpha_i,\beta_{i-1})\otimes V_{i-1},\qquad \forall\ i\in\Z/3=\{0,1,2\}.
\]
The two arc groups have dimensions $2a_{i-1}$ and $2a_{i+1}$.
Consequently
\begin{align*}
& a_2n_1=a_1n_2,\qquad a_0n_2=a_2n_0,\qquad a_1n_0=a_0n_1,\\
\Rightarrow\qquad&(n_0,n_1,n_2)=\frac Ng(a_0,a_1,a_2),\qquad \text{for some}\ \ N\in\Z_{>0}.
\end{align*}

Write $f_0=\sum_jx_0^j\otimes A_0^j$ and define its coefficient
map by
\[
 J:V_0\longrightarrow\HF(\beta_0,\beta_1)\otimes V_1,
 \qquad J(v)=\sum_jx_0^j\otimes A_0^j(v).
\]
Pairing with $\alpha_2$ makes $f_0$ an isomorphism. If $J(v)=0$,
then every $u\otimes v$ lies in the kernel of that isomorphism;
since $\HF(\alpha_2,\beta_0)\ne0$, this forces $v=0$.
Thus $J$ is injective. For its cokernel $W$,
\[
 \dim W=2a_2n_1-n_0
       =\frac{N(2a_1a_2-a_0)}g\ge0.
\]
In particular, $a_0\le2a_1a_2$, with equality exactly when $W=0$.
Factor $f_0$ as $\id_{\beta_0}\otimes J$ followed by the
evaluation map
\[
 \beta_0\otimes\HF(\beta_0,\beta_1)\otimes V_1
       \longrightarrow\beta_1\otimes V_1.
\]
The evaluation cone is $\tau_{\beta_0}(\beta_1)\otimes V_1$,
where $\tau_{\beta_0}$ is the Dehn twist with the convention of
the evaluation triangle~\cite{Seidel}. The mapping-cone identity
for this factorization gives
\[
 \beta_0\otimes W\longrightarrow\beta_2\otimes V_2
 \longrightarrow\tau_{\beta_0}(\beta_1)\otimes V_1
 \longrightarrow(\beta_0\otimes W)[1].
\]
Choose the signs of the primitive vectors so that
$(\Delta_0,\Delta_1,\Delta_2)=(a_0,-a_1,a_2)$. The twisted
slope and the signed determinants of the new ordered triple are
\[
 v'_1=v_1-2a_2v_0,\qquad
 (\Delta'_0,\Delta'_1,\Delta'_2)
       =(2a_1a_2-a_0,-a_2,a_1).
\]
In particular $v'_1\equiv v_1\pmod2$, so the witness is
preserved. When $W\ne0$, the new half-intersection tuple is
$(2a_1a_2-a_0,a_2,a_1)$, which agrees with
\eqref{eq:mutation-numerical}. If $W=0$, the last two curve
terms are equivalent and the descent stops. The reverse
construction factors the rotated last arrow through the
coevaluation map, which is the Floer dual of evaluation. Its coefficient
projection is surjective by the same arc argument.

At any vertex we may make this construction after a cyclic
rotation. Mutate a largest coordinate whenever $a>bc$.
The new coordinate $2bc-a$ is nonnegative and smaller than
$a$, so the coordinate sum decreases, while both $\kappa$ and $g$
are preserved. At a positive terminal tuple, order the
coordinates as $a\ge b\ge c>0$. Then our assumption (that this is a terminal tuple) implies $a\le bc$. If $c\ge2$,
\begin{align*}
 \kappa
  &=(a-b)(a+b-2bc)+2b^2+c^2-2b^2c\\
  &\le 2b^2+c^2-2b^2c
   \le3c^2-2c^3<0.
\end{align*}
If $c=1$, then $a=b$ and $\kappa=1$. This cannot occur:
admissibility gives at most two distinct nonzero slope vectors
modulo two, hence $a+b+c$ is even, and mutations preserve this
parity. At a zero coordinate the two corresponding primitive
slope vectors are parallel, hence equal up to sign. Their
intersections with the third slope agree, so the terminal tuple
is $(0,g,g)$ up to permutation and $\kappa=2g^2$.
This proves the inequality.

Finally suppose an admissible triple satisfies $\kappa=2g^2$.
At each descending step,
\[
 2bc-a=\frac{b^2+c^2-2g^2}{a}\ge0,
\]
since $b,c$ are positive multiples of $g$. A positive
terminal tuple is excluded by the preceding calculation, so
the descent reaches $(0,g,g)$. Its first nondegenerate
predecessor has tuple $(2g^2,g,g)$ and is the evaluation
triangle with coefficient dimensions $(2g,1,1)$. Reversing
the remaining quotient constructions gives the original
triple. This proves the equality assertion.
\end{proof}

\begin{conj}\label{conj:general}
For every admissible triple of distinct rational slopes in the cyclic order~\eqref{eq:positive-product}, the inequality
\[
\kappa\le2g^2
\]
is sufficient for exactness of the triple. In particular, every admissible triple with $\kappa<0$ is exact.
\end{conj}

The equality case \(\kappa=2g^2\) is established in Proposition~\ref{prop:numerical}, while the conjecture for \(\kappa<0\) remains open in general. We have verified the conjecture for several infinite families of triples, including
\[
\left(\infty,\frac1m,-\frac pq\right),\qquad
\left(\infty,\frac pq,-\frac pq\right),\qquad
\left(p,\frac1q,-\frac pq\right),
\]
where \(m,p,q\) are positive integers, \(\gcd(p,q)=1\), and the admissibility and numerical conditions of the conjecture are satisfied. More generally, the conjecture holds whenever two of the slopes admit a common Farey neighbor, i.e., a slope whose geometric intersection number with each of the corresponding pillowcase curves is two.
The proofs for these more general families are not included here
and none of them is in fact needed below.
The conjecture has also been verified for all admissible triples with
$\kappa\leq2g^2$ and $\sum_{i=0}^2a_i^2<400$. 
The verification uses the ordinary and marked matrix conditions of
Proposition~\ref{prop:completion} and the quotient mutations of
Proposition~\ref{prop:numerical}. These are also not included in the paper.

In the next section, we present a proof for the family \((\infty,1/2,-p/q)\), modulo technicalities that are included in Appendix~\ref{app:coefficient-construction}. This suffices for the main theorems of this paper.

\section{The pillowcase exact triangle}\label{sec:reciprocal}
\label{sec:local-category}
\label{sec:local-proof}

We prove the local result used in the rational reconstruction theorem (Theorem~\ref{thm:main-all}). Throughout this section the three curves are
\[
 \beta_0=\beta_\infty,\qquad
 \beta_1=\beta_{1/2},\qquad
 \beta_2=\beta_{-p/q},
 \qquad p,q>0,\quad \gcd(p,q)=1.
\]
Their signed determinants and half-intersection numbers are
\begin{equation}\label{eq:reciprocal-deltas}
 (\Delta_0,\Delta_1,\Delta_2)=(q+2p,-q,2),\qquad
 (a_0,a_1,a_2)=(q+2p,q,2).
\end{equation}
In particular,
\begin{equation}\label{eq:reciprocal-kappa}
 \kappa=4p^2-4pq-2q^2+4,\qquad g=\gcd(q,2).
\end{equation}
These triples are admissible: when $p$ is odd we may use the witness
$\lambda(x,y)=x$, and when $p$ is even, $q$ is odd and we may use
$\lambda(x,y)=x+y$.

\begin{thm}[The Pillowcase Triangle]\label{thm:infinity}
\label{thm:local}
Suppose that $\kappa\leq 2g^2$. There is a finite extension
$\K/\FF$ and an exact triangle
\begin{equation}\label{eq:local-main-triangle}
 \beta_0\otimes\K^{q+2p}
 \xrightarrow{\ f_0\ }
 \beta_1\otimes\K^q
 \xrightarrow{\ f_1\ }
 \beta_2\otimes\K^2
 \xrightarrow{\ f_2\ }
 \beta_0\otimes\K^{q+2p}[1].
\end{equation}
Each map has the form
$f_i=\sum_j x_i^j\otimes A_i^j$, where $x_i^j$ are the intersection
generators of $\HF(\beta_i,\beta_{i+1})$.
Each coefficient space is concentrated in one total $\delta$-degree. After
shifting the three curves compatibly, all three spaces may be placed
in $\delta$-degree zero. The matrices depend only on the three slopes and
their marking.
In particular, the theorem applies whenever $0<p\leq q$.
\end{thm}

The proof has two geometric ingredients. Triangles between straight
curves determine the products of intersection generators and a point on
one curve detects the continuation term in the corresponding square
count. We first obtain a criterion for exactness in terms of these
counts. Proposition~\ref{prop:unit-matrices}, proved in Appendix~\ref{app:coefficient-construction}, supplies the matrices in the unit interval for odd numerators. The quotient construction of Proposition~\ref{prop:numerical} then gives the full numerical range.

\subsection{Triangle products and a test for exactness}
We use homological Floer complexes: the differential lowers degree
by one, triangle maps have degree zero, and square maps have
degree one. For a straight essential curve $\beta$, choose a
small Hamiltonian translate meeting it in two points. Its Floer
complex has zero differential, and continuation identifies
\[
 \HF(\beta,\beta)
      =\langle1,\eta\rangle_\K,
 \qquad |1|=0,\quad |\eta|=-1.
\]
Here $1$ and $\eta$ are the usual top and bottom generators, respectively. We sometimes refer to $1$ as the continuation unit, while $\eta$ corresponds to the
Poincar\'e dual of a point of the circle $\beta$. Floer duality
is normalized by setting the pairing $(1,\eta)$ equal to $1$. 

A constant line field
on the torus cover descends to the pillowcase.
 With this line field every
straight curve is gradable, and all intersections of a fixed ordered
pair have the same total degree. We choose the shifts of the curves
and coefficient spaces accordingly. In the global diagrams this is
the total grading $\delta=(M_w+M_z)/2$.
More explicitly, the contributing cyclic order has
$d_{01}+d_{12}+d_{20}=-1$, where $d_{ij}$ denotes the degree of
an intersection in $\HF(\beta_i,\beta_j)$. We can normalize these
degrees to $d_{01}=d_{12}=0$, $d_{20}=-1$. Floer duality gives $d_{ij}+d_{ji}=-1$. In the constructions
below we take the coefficient spaces to be concentrated in one
total degree. The first two triangle
maps then have degree zero, and the third has degree $-1$ before
the indicated shift of its target.

For the moment let $\beta_0,\beta_1,\beta_2$ be any three distinct
straight curves in the contributing cyclic order. Set
$a_i=\tfrac12\#(\beta_{i+1}\cap\beta_{i+2})$, and let
$n_i=\dim V_i$ be positive integers proportional to $a_i$,
with each $V_i$ placed in degree zero after the above shifts.
Indices are read modulo three.
Write the first map as
\[
 f_0=\sum_{j=1}^{2a_2}x_0^j\otimes A^j,
 \qquad A^j:V_0\longrightarrow V_1.
\]
We call $A^j$ the {\emph{first matrices}}. Counting triangles with successive sides on
$\beta_2,\beta_0,\beta_1$, and inserting $f_0$ at the
$\beta_0$--$\beta_1$ corner, gives a square-size linear map
\begin{equation}\label{eq:ordinary-contraction-new}
 N(A):E_0:=\HF(\beta_2,\beta_0)\otimes V_0
       \longrightarrow
       \HF(\beta_2,\beta_1)\otimes V_1=:E_1.
\end{equation}
Its size is $2a_1n_0=2a_0n_1$. Both $E_0$ and $E_1$ are concentrated in degree $-1$.
Choose a point $z$ on $\beta_2$, away from the intersections.
Define
$\dot N(A)$ by the same triangle count, weighting each individual
triangle by the number, modulo two, of preimages of $z$ on its
$\beta_2$-side. The weight is assigned before triangles with the same
three corners are combined.

Consider linear maps
\[
 C:V_2\longrightarrow E_0,
 \qquad B:E_1\longrightarrow V_2.
\]
As maps of graded vector spaces they have degrees $-1$ and $1$,
respectively. Their coefficient matrices are defined by
\[
 C(v)=\sum_{k=1}^{2a_1}x_2^k\otimes C^k(v),
 \qquad
 B\bigl((x_1^\ell)^\vee\otimes w\bigr)=B^\ell(w),
\]
where $(x_1^\ell)^\vee\in\HF(\beta_2,\beta_1)$ is the Floer-dual
basis to $x_1^\ell\in\HF(\beta_1,\beta_2)$, and
\[
 C^k:V_2\longrightarrow V_0,
 \qquad B^\ell:V_1\longrightarrow V_2.
\]
Thus $C$ and $B$ specify the candidate maps
\begin{align*}
 f_2&=\sum_k x_2^k\otimes C^k:
       \beta_2\otimes V_2\longrightarrow\beta_0\otimes V_0[1],\\
 f_1&=\sum_\ell x_1^\ell\otimes B^\ell:
       \beta_1\otimes V_1\longrightarrow\beta_2\otimes V_2.
\end{align*}
Both have degree zero with the indicated target shift.

The two-term cone of $f_0$ has summands
$(\beta_1\otimes V_1)\oplus(\beta_0\otimes V_0)[1]$.
Define its incoming and outgoing maps by
\begin{align*}
 \iota_C&=\binom{0}{f_2}:
       \beta_2\otimes V_2\longrightarrow\Cone(f_0),\\
 \pi_B&=(f_1\ \ 0):
       \Cone(f_0)\longrightarrow\beta_2\otimes V_2.
\end{align*}
After pairing with a test curve, the induced maps include the
usual square counts containing $f_0$. In particular, the
composition $\pi_B\iota_C$ is counted by quadrilaterals with
successive sides on $\beta_2,\beta_0,\beta_1$, and a small
Hamiltonian translate of $\beta_2$.
The triangle pairing identifies their closedness conditions with
\[
 NC=0,\qquad BN=0,
\]
respectively. These are precisely the two zero products
$f_0f_2=0$ and $f_1f_0=0$, with the shifts understood.

\begin{lemma}\label{lem:marked-unit}
If $NC=0$ and $BN=0$, then
\[
 [\pi_B\iota_C]
   =1\otimes B\dot N(A)C
 \quad\text{in}\quad
 \HF(\beta_2,\beta_2)\otimes\End(V_2).
\]
\end{lemma}
\begin{proof}
Let us work over $\K_\varepsilon=\K[\varepsilon]/(\varepsilon^2)$.
Give the test copy of $\beta_2$ a rank-one local system whose
holonomy around the circle is $1+\varepsilon$, using $z$ as a cut.
For a triangle whose $\beta_2$-side crosses the cut $k$ times,
\[
 (1+\varepsilon)^k
      =1+(k\bmod2)\varepsilon.
\]
Consequently the triangle matrix for this local system is
\[
 N_\varepsilon=N+\varepsilon\dot N(A).
\]
The associated Floer complex of the cone has underlying module
$(E_1\oplus E_0[1])\otimes\K_\varepsilon$ and differential
\[
 d_{N_\varepsilon}(y,x)=(N_\varepsilon x,0).
\]

For self-comparison, use a small Hamiltonian translate of $\beta_2$
with the trivial local system. Its two generators are $1,\eta$.
The two small bigons have weights $1$ and $1+\varepsilon$, so
\[
 d_\varepsilon(1)=\varepsilon\eta,
 \qquad d_\varepsilon(\eta)=0.
\]
Transport $f_1$ to this translate by continuation. The distinct-curve
complexes still have zero differential, so its product with $f_0$
remains zero. The closed map $\pi_B$ induces a degree-zero map
\[
 T_\varepsilon:
 \bigl((E_1\oplus E_0[1])\otimes\K_\varepsilon,
                  d_{N_\varepsilon}\bigr)
 \longrightarrow
 \bigl(\langle1,\eta\rangle_{\K_\varepsilon}\otimes V_2,
                  d_\varepsilon\bigr).
\]
Its $E_1$ component counts triangles with coefficient $f_1$, while
its $E_0[1]$ component counts quadrilaterals with coefficients
$f_0,f_1$. The boundary of the corresponding one-dimensional
quadrilateral moduli space gives
\[
 d_\varepsilon T_\varepsilon
       =T_\varepsilon d_{N_\varepsilon}.
\]
The additional comparison-triangle boundary term contains
$f_1f_0$, which is zero since $BN=0$.
The other ends are exactly the strip and triangle breakings in
this chain-map identity. All polygons avoid the punctures;
the punctured surface has no sphere classes, and an essential
curve bounds no disk in it, so there are no disk or sphere bubbles.

Define $U\in\End_\K(V_2)$ by pairing the Floer factor of
$[\pi_B\iota_C]$ with $\eta$, i.e., $U=\left([\pi_B\iota_C],\eta\right)$.
At $\varepsilon=0$, Floer duality and the definition of cone
composition give
\[
 T_0(y,0)=\eta\otimes B(y),
 \qquad
 T_0(0,Cv)=1\otimes Uv.
\]
Now, apply the chain-map identity to $(0,Cv)$. Since $NC=0$, we find
\[
 \varepsilon\eta\otimes Uv
 =d_\varepsilon T_\varepsilon(0,Cv)
 =T_\varepsilon(\varepsilon\dot N(A)Cv,0)
 =\varepsilon\eta\otimes B\dot N(A)Cv.
\]
Comparison of the $\varepsilon\eta$ coefficients yields
$U=B\dot N(A)C$. The composition has degree zero, and
$V_2$ is supported in one degree, implying that it has no $\eta$ component.
This proves the formula.

A change of cut and trivializations, equal to the identity
at $\varepsilon=0$, replaces the matrix by
\[
 (I+\varepsilon X)N_\varepsilon(I+\varepsilon Y),
 \qquad X\in\End(E_1),\quad Y\in\End(E_0).
\]
Thus $\dot N$ changes by $XN+NY$, and
\[B(\dot N+XN+NY)C=B\dot NC.\] 
The formula is thus independent of these choices.
\end{proof}

\begin{prop}\label{prop:completion}
Suppose that
\begin{equation}\label{eq:completion-test-new}
	\begin{split}
	&\bigcap_j\ker A^j=0,  \qquad\sum_j\im A^j=V_1,\qquad  \dim\ker N(A)=n_2,\\ &\text{and}\qquad \qquad[\dot N(A)]:\ker N(A)\xrightarrow{\simeq}\coker N(A).
\end{split}
\end{equation}
Then $f_0$ completes to an exact triangle with third term
$\beta_2\otimes\K^{n_2}$.
Choose coordinate isomorphisms for the kernel and cokernel, and let
\[
 \iota:\K^{n_2}\xrightarrow{\cong}\ker N(A)\hookrightarrow E_0,
 \qquad
 \rho:E_1\twoheadrightarrow\coker N(A)\xrightarrow{\cong}\K^{n_2}.
\]
The remaining maps are obtained by arranging the intersection-indexed
entries of
\begin{equation}\label{eq:canonicalBC}
 C=\iota,\qquad
 B=(\rho\dot N(A)\iota)^{-1}\rho
\end{equation}
as coefficient matrices.
Conversely, an exact triangle of these dimensions satisfies the
test, provided $N(A)$ has positive rank. Whenever one such triangle
exists, its first coefficient matrices belong to an irreducible
algebraic family of codimension at most $n_2^2$ in
$\Hom(V_0,V_1)^{\oplus 2a_2}$, with an open subset consisting of
exact triangles.
\end{prop}

\begin{proof}
The formulas give $NC=0$, $BN=0$, and $B\dot NC=I$. The first
two identities say that the indicated cone maps are closed, while Lemma~\ref{lem:marked-unit} says that their composite is the identity.
Consequently
\[
 \Cone(f_0)\simeq(\beta_2\otimes\K^{n_2})\oplus W
\]
for a homotopy summand $W$. Here the direct summand is taken in
the idempotent completion of the category of Floer cones. Working
in this completion does not change morphisms between the given
curves or their cones. We show explicitly that $W$ vanishes.
For this purpose, apply $\CF(\beta_0,-)$ to the cone. The part of its differential
coming from the units in $\HF(\beta_0,\beta_0)\otimes V_0$ is
the stacked map $v\mapsto(A^jv)_j$, of rank $n_0$. The point-class
part maps to zero by degree. The resulting homology therefore has
dimension
\[
 2n_0+2a_2n_1-2n_0=2a_2n_1=2a_1n_2.
\]
The summand $\beta_2\otimes\K^{n_2}$ already has this dimension.
Similarly, applying $\CF(\beta_1,-)$, the dual intersection products
map onto the point-class part of
$\HF(\beta_1,\beta_1)\otimes V_1$ since the arrow images span
$V_1$. The homology dimension is
$2a_2n_0=2a_0n_2$. Thus
\[
 \HF(\beta_0,W)=\HF(\beta_1,W)=0.
\]
Now, apply $\CF(-,W)$ to the defining cone of $f_0$. Its two terms have
zero homology, so $\HF(\Cone(f_0),W)=0$. Since $W$ is a summand
of this cone, its identity is zero in $\HF(W,W)$. Hence $W$ is
contractible. This proves the first assertion, using the
ordinary Floer mapping cone.

This computation also verifies the claimed simplicity of the total
grading. In $\CF(\beta_0,\Cone(f_0))$, the shifted units have
degree one and cancel their image in degree zero. The shifted
point classes and the remaining forward intersections both have
degree zero. Hence its entire homology lies in degree zero.
Since $\HF(\beta_0,\beta_2)$ is supported in a single degree,
all copies of $\beta_2$ in the cone have the same shift. The analogous computation at
$\beta_1$ gives the same normalization. Thus completion does
not introduce coefficient spaces supported in different degrees.

For the converse, apply an exact triangle to either complementary
arc disjoint from $\beta_2$. The resulting triangle map is an
isomorphism, which forces both coefficient-rank conditions.
Applying it to $\beta_2$ gives
\[2\corank N=\dim\HF(\beta_2,\beta_2)\,n_2=2n_2.\]
Since $N$ has positive rank, the single degrees supporting
its source and target agree. The two inverse cone maps consequently have their nonzero
components in the kernel and cokernel, respectively. Lemma~\ref{lem:marked-unit}
identifies their unit composition with $B\dot NC$, proving
marked nondegeneracy.

Finally, invert a nonzero minor of size $\rank N$ at an exact
tuple and write
\[
 N=\begin{pmatrix}D&E\\ F&G\end{pmatrix},\qquad D\text{ invertible}.
\]
On this open set, the required corank is equivalent to the
$n_2^2$ scalar equations $G-FD^{-1}E=0$. Each irreducible component
through the tuple has codimension at most $n_2^2$ by the height
bound for an ideal with that many generators \cite{height}.
The two rank conditions and marked nondegeneracy are open.
Intersecting with these open sets proves the final assertion.
\end{proof}

\begin{prop}\label{prop:unit-matrices}
Suppose $0<p\leq q$, $\gcd(p,q)=1$, and $p$ is odd. For the
curves $(\beta_\infty,\beta_{1/2},\beta_{-p/q})$, there exist first
matrices
\[
 A^j:\K^{q+2p}\longrightarrow\K^q,\qquad 1\leq j\leq4,
\]
over a finite extension $\K/\FF$ satisfying
\eqref{eq:completion-test-new} with $n_2=2$.
\end{prop}
The proof of Proposition~\ref{prop:unit-matrices} is given in
Appendix~\ref{app:coefficient-construction}.

\subsection{Proof of Theorem~\ref{thm:local}}

\begin{proof}
For $0<p\leq q$ with $p$ odd, Proposition~\ref{prop:unit-matrices}
provides matrices satisfying \eqref{eq:completion-test-new}. Applying
Proposition~\ref{prop:completion} gives the triangle
\eqref{eq:local-main-triangle}. We use this case to deal with even
numerators, and then with $p>q$.

For a known exact triangle \eqref{eq:local-main-triangle} with
$3q-2p>0$, factor the first map through evaluation, as in the proof of
Proposition~\ref{prop:numerical}:
\[
 \beta_0\otimes\K^{q+2p}
 \longrightarrow \beta_0\otimes\K^{4q}
 \longrightarrow \beta_1\otimes\K^q.
\]
The coefficient inclusion is injective by the complementary-arc
isomorphism. Its quotient has dimension $3q-2p$. The evaluation
cone is the Dehn twist of $\beta_{1/2}$ about $\beta_\infty$,
namely $\beta_{-3/2}$, with the compatible shift
\cite{Seidel}. The mapping-cone identity for a composition
therefore replaces \eqref{eq:local-main-triangle} by a triangle
on
\begin{equation}\label{eq:quotient-at-infinity-new}
 (\beta_\infty,\beta_{-p/q},\beta_{-3/2})
 \quad\text{with dimensions}\quad (3q-2p,2,q).
\end{equation}
The construction is reversible. In the reverse direction the
dual coefficient map is onto, again by a complementary-arc
isomorphism; its kernel reconstructs the first coefficient
space of dimension $q+2p$. This is just the two ways of
forming the cone of the displayed composition.

For $0<p<q$, apply the reflection $G(x)=-x-1$ to
\eqref{eq:quotient-at-infinity-new} and reverse the cyclic order
by Floer duality. One obtains
\[
 (\beta_\infty,\beta_{1/2},\beta_{-(q-p)/q})
 \quad\text{with dimensions}\quad (3q-2p,q,2).
\]
Modulo $2$, the coordinate change interchanges
$\lambda_0(x,y)=x$ and $\lambda_1(x,y)=x+y$.
If $p$ is even, $q$ is odd and $q-p$ is odd. The triangle for
$(q-p)/q$ has already been proved with witness $\lambda_0$, and
reversing this construction proves the original triangle with
witness $\lambda_1$. The case $p=q$ is $(p,q)=(1,1)$ and is
already covered by Proposition~\ref{prop:unit-matrices}. Thus every primitive
slope in the unit interval has the stated triangle.

For the remaining numerical range, suppose that $\kappa<0$ and $p>q$. Then
\[
 \frac pq<\frac{1+\sqrt3}{2}<\frac32,
\]
so all dimensions in \eqref{eq:quotient-at-infinity-new} are
positive. Apply the determinant-one coordinate change
\[
 F(x)=\frac{x+1}{2x+3}.
\]
It takes that ordered triple to
$(1/2,-p'/q',\infty)$, where
\[
 p'=p-q>0,\qquad q'=3q-2p>0.
\]
After a cyclic rotation this is again our fixed-pair triple.
Moreover $p'<p$, $q'<q$, and
$q'+2p'=q$, so its coefficient dimensions are exactly those
asserted by Theorem~\ref{thm:local}. The coordinate matrix is unimodular,
preserves primitiveness, and interchanges the two witnesses.
The quotient construction preserves $\kappa$ and $g$.
Repeating therefore terminates in the unit interval, already
proved for either marking. Reversing the finitely many
constructions proves every negative-$\kappa$ case.

For clarity, the numerical condition in Theorem~\ref{thm:local} has no
remaining positive cases except the boundary $\kappa=2g^2$.
If $q$ is odd, then $g=1$ and $\kappa\equiv2\pmod8$.
If $q$ is even, then $p$ is odd, $g=2$, and $\kappa$ is
divisible by eight. Writing $q=2h$, the
equation $\kappa=0$ would imply
$(p-h)^2-3h^2=-1$, which is impossible modulo $3$, so $\kappa$ can not be zero. Thus
$\kappa\leq2g^2$ means $\kappa<0$ or $\kappa=2g^2$.
The latter is the evaluation boundary case of
Proposition~\ref{prop:numerical}. Its evaluation triangle has
dimensions $(2g,1,1)$ at the tuple $(2g^2,g,g)$. Taking $g$ copies
and reversing the quotient steps gives dimensions
$(a_0,a_1,a_2)=(q+2p,q,2)$.

The matrices in Proposition~\ref{prop:unit-matrices} are defined
over a finite extension of $\FF$. The subsequent quotient constructions
use only finitely many linear-algebra operations. Thus the resulting
triangle is also defined over a finite extension of $\FF$.
Restriction of scalars gives finite-dimensional coefficient spaces
over $\FF$ itself.
\end{proof}

\section{Exact triangles for rational tangle replacements}\label{sec:gluing}

\subsection{The four companion families}
Write a slope as $r=p/q$, with $q\geq0$,
$\gcd(p,q)=1$, and $(p,q)=(1,0)$ for $\infty$.
We identify the two endpoints $-\infty$ and $\infty$ of the
displayed slope intervals. The following table specifies an ordered triple
$(r_0,r_1,r_2)$ with $r_2=r$. We continue to write
$\beta_i=\beta_{r_i}$ and $V_i$ for its coefficient spaces.
\begin{center}
\begin{tabular}{lll}
\toprule
Range for $r$\qquad\qquad & $(r_0,r_1,r_2)$\qquad\qquad & $(\dim V_0,\dim V_1,\dim V_2)$\\
\midrule
$r\in[-\infty,-1]$ & $(2,0,r)$ & $(|p|,|p|+2q,2)$\\
$r\in[-1,0]$ & $(\infty,\tfrac12,r)$ & $(q+2|p|,q,2)$\\
$r\in[0,1]$ & $(-\tfrac12,\infty,r)$ & $(q,q+2p,2)$\\
$r\in[1,\infty]$ & $(0,-2,r)$ & $(p+2q,p,2)$\\
\bottomrule
\end{tabular}
\end{center}
At $r=0,\pm1$ either adjacent row may be used.
The endpoint $r=\infty=-\infty$ belongs to both unbounded
intervals.

\begin{prop}\label{prop:four-charts}
Every triple in the table has a pillowcase exact triangle with the
displayed coefficient dimensions. Away from $r=0,\infty$, its witness and coefficient
matrices are transported from $(\infty,1/2,-p/q)$ with
$0<p\leq q$. 
\end{prop}
\begin{proof}
For these coordinate changes, take relatively prime $p,q>0$
with $p\le q$ and start from $(\infty,\tfrac12,-\tfrac pq)$.
The second row is Theorem~\ref{thm:local}. Reflecting the slope coordinate
$t\mapsto-t$ and reversing the arrows gives
$(-\tfrac 12,\infty,\tfrac pq)$, proving the third row. The integral coordinate
change $t\mapsto-1/t$ sends the original triple to
$(0,-2,\tfrac qp)$, giving the fourth. Finally, $t\mapsto1/t$, together
with reversal of arrows, gives $(2,0,-\tfrac qp)$. A reflection reverses
the orientation of the surface, so its polygon counts are the
dual counts with the cyclic order reversed. Thus each operation
carries the zero-product and continuation identities to the same
identities in the new triple. Graded duals and a cyclic shift give
the displayed coefficient spaces.

These transformations preserve the signed determinant expression
and transport the witness from Definition~\ref{def:admissibility}.
Alternatively, the first two slopes of each row have the same
nonzero reduction modulo $2$, so every third slope admits a witness.
For the original triple,
\[
 \kappa=4p^2-4pq-2q^2+4\le4-2q^2.
\]
It is negative for $0<p<q$; the remaining reduced endpoint is
$p=q=1$, where $\kappa=2$. The dimensions in the table follow
directly from the three determinants.
For $r=0$ or $\infty$, the half-intersection numbers are
$(1,1,2)$ and $\kappa=2$. Proposition~\ref{prop:numerical}
gives the endpoint triangles with coefficient dimensions
$(1,1,2)$, completing the closed intervals in the table.
\end{proof}

\begin{figure}[t]
	\centering
	\begin{tikzpicture}[x=1.9cm,y=1cm,>=Stealth]
		\draw[very thick,-{Stealth[length=2mm]}] (-3.65,0)--(3.68,0);
		\foreach \x/\lab in {-3/{-\infty},-1/{-1},0/{0},1/{1},3/{+\infty}}{
			\draw (\x,.085)--(\x,-.085);\node[below] at (\x,-.1) {$\lab$};}
		\draw[line width=3pt,blue!65] (-3.36,.34)--(-1.02,.34);
		\node[above,blue!65!black] at (-2.2,.35) {$(2,0,r)$};
		\draw[line width=3pt,teal!70!black] (-.98,.34)--(-.045,.34);
		\node[above,teal!65!black] at (-.53,.35) {$(\infty,\frac12,r)$};
		\draw[line width=3pt,orange!80!black] (.045,.34)--(.99,.34);
		\node[above,orange!70!black] at (.52,.35) {$( -\frac12,\infty,r)$};
		\draw[line width=3pt,violet!70] (1.02,.34)--(3.36,.34);
		\node[above,violet!70!black] at (2.17,.35) {$(0,-2,r)$};
	\end{tikzpicture}
	\caption{The reference pair used for a target slope in each interval.
		All four intervals come from $-1\le -p/q\mathrel{\rev{\le}}0$ by pillowcase symmetries.}
	\label{fig:charts}
\end{figure}
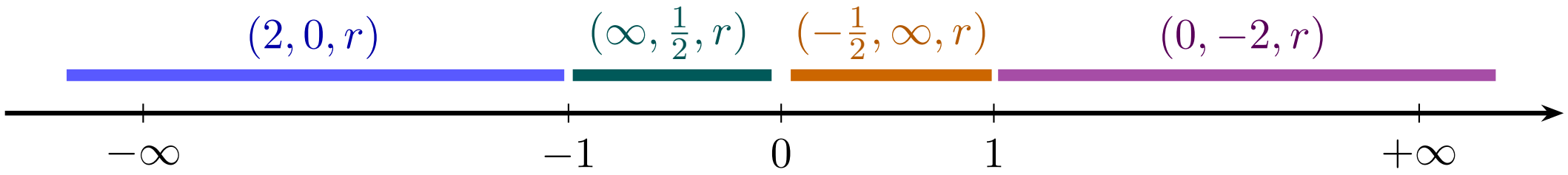

Another change of coordinates keeps the familiar reference fillings
$1$ and $-1$ and gives the families used in Theorem~\ref{thm:main-two}.

\begin{cor}\label{cor:crossing-charts}
Let $p/q$ be reduced, with $q\ge0$ and $(p,q)=(1,0)$ for
$\infty$. The ordered triples
\[
 \left(1,-1,\frac pq\right)\quad\text{if }p^2>3q^2,
 \qquad
 \left(-1,1,\frac pq\right)\quad\text{if }q^2>3p^2
\]
are admissible and have pillowcase exact triangles with coefficient
dimensions $(|p+q|,|p-q|,2)$ and $(q-p,q+p,2)$, respectively.
\end{cor}
\begin{proof}
First suppose $p>\sqrt3q>0$. The integral, orientation-preserving
change of slope coordinate
\[
 t\longmapsto\frac{t-1}{t}
\]
takes $(\infty,1/2,-q/(p-q))$ to $(1,-1,p/q)$.
The positive pair $(q,p-q)$ is primitive, and its numerical
quantity is
\[
 \kappa=4-2(p^2-3q^2)\le2.
\]
The inequality holds since $p^2-3q^2$ is a positive integer.
Thus Theorem~\ref{thm:local} applies. Reflection $t\mapsto-t$
and inversion $t\mapsto1/t$ give the other three intervals;
each reverses the surface orientation, so the arrows are reversed
as in Proposition~\ref{prop:four-charts}. The inner intervals
have 
\[\kappa=4-2(q^2-3p^2)\le2.\]

For $p/q=0$ and $\infty$, the half-intersection numbers are
$(1,1,2)$ and $\kappa=2$. These are the evaluation triangles
of Proposition~\ref{prop:numerical}. The displayed dimensions
follow in every case from the signed determinants.
For $(1,-1,p/q)$, the signed determinants are $(-p-q,p-q,2)$,
whose product is
$2(q^2-p^2)$. This explains the two arrow orders.

Finally, both crossing slopes reduce to $(1,1)$ modulo two.
If $p$ is odd, take the admissibility witness $\lambda(x,y)=x$;
if $p$ is even, $q$ is odd and we take $\lambda(x,y)=y$.
Thus no parity exclusion is required.
\end{proof}

\subsection{Common bridge diagrams and comparison generators}
Let $Y$ be a closed, connected, oriented $3$-manifold, let
$B\subset Y$ be a ball, and let $T\subset Y\setminus\operatorname{int}(B)$
be a tangle with four endpoints on $\partial B$. The tangle has
two interval components and possibly $\ell$ closed components.
An initial rational completion is denoted by $L$; replacing its
tangle in $B$ by $R_r$ gives $L_r=T\cup R_r$.

Close each of the two interval components of $T$ by a path in $B$, and denote the resulting classes, with either orientation, by $u_1,u_2\in H_1(Y;\Z)$.
The classes are independent of the closing paths, since $B$ is
a ball. Throughout, we assume that $T$ is \emph{componentwise
null-homologous}, meaning that
\begin{equation}\label{eq:exterior-null-homology}
 u_1=u_2=0,\qquad [K_a]=0\quad(1\leq a\leq\ell),
\end{equation}
where $K_1,\ldots,K_\ell$ are the closed components of $T$.
Equivalently, every rational completion is componentwise null-homologous.
Fix the marked points
\[
 \pp=\qq\sqcup\ww\sqcup\zz,\qquad
 \qq=\{q_1,q_2,q_3,q_4\}=T\cap\partial B,\quad |\ww|=|\zz|=N.
\]
Each interval component of $T$ carries only its two endpoints.
Each closed component carries a positive even number of points
of $\ww\sqcup\zz$, alternating between the two sets. Fix the
orientations of these closed components. The four points of
$\qq$ are initially uncolored. Their coloring for an individual
completion will be discussed in Section~\ref{sec:gradings}.

Choose a common bridge diagram
\[
 \Hcalo=(\Sigma,\alphas,\betaso,\pp),\qquad
 |\alphas|=h+N+1,\quad |\betaso|=h+N,
\]
where $\Sigma$ has genus $h$. Cutting $\Sigma$ along $\alphas$
gives $N+2$ planar components $A_0,A_0',A_1,\ldots,A_N$, while
cutting along $\betaso$ gives $N+1$ planar components
$B_0,B_1,\ldots,B_N$. Each $A_j,B_j$, $j\geq1$, contains
one point of $\ww$ and one of $\zz$. Each of $A_0,A_0'$ contains
two points of $\qq$, and $B_0$ contains all four.
The attaching curves bound compressing disks in the two
handlebodies with common boundary $\Sigma$. Cutting the upper
handlebody along these disks gives $N+2$ balls containing the
upper trivial bridges. Cutting the lower handlebody along the
$\betaso$ disks gives $N$ ordinary bridge balls and the
exceptional replacement ball $B$. Gluing the ordinary bridges
recovers $T$.
Such a diagram is obtained by choosing a Heegaard splitting
adapted to $T$ and stabilizing it until the indicated bridges
are boundary parallel. Increasing the genus allows the interval
components to have no additional marked points.

A periodic domain of $\Hcalo$ is an integral $2$-chain on
$\Sigma$ whose boundary is an integral combination of whole
attaching curves. Capping its boundary by compressing disks
gives the exact sequence
\begin{equation}\label{eq:exterior-periodic-domains}
 0\longrightarrow
 \langle A_0,A_0',A_1,\ldots,A_N,B_0,\ldots,B_N\rangle_\Z
 \longrightarrow\PDom(\Hcalo)
 \longrightarrow H_2(Y;\Z)\longrightarrow0.
\end{equation}
The subgroup on the left is the subgroup generated by these
domains; its generators satisfy
\[
 A_0+A_0'+\sum_{j=1}^N A_j=\sum_{j=0}^N B_j=\Sigma.
\]
The kernel consists exactly of boundaries of sums of the
complementary balls, which proves \eqref{eq:exterior-periodic-domains}.
We choose the diagram admissible: every nonzero periodic domain
with zero coefficients at $\ww\cup\qq$ has both positive and
negative coefficients. For a finite collection of slopes the
associated multi-diagrams are also chosen admissible for the
polygon counts avoiding $\pp$. The usual winding of the upper
curves, together with admissible small perturbations of the
common lower curves, achieves these conditions while leaving the
rational comparison curves fixed~\cite{OSdisks,OStri}.

Identify the planar component $B_0$ with a subsurface of the
pillowcase
\[
 \Sbb=\widetilde\Sbb/((x,y)\sim(-x,-y)),\qquad
 \widetilde\Sbb=\R^2/(2\Z)^2,
\]
so that $\qq$ corresponds to the four images of $\Z^2$.
Choose disjoint small disks $D_1,\ldots,D_4$ around these
points so that
\[\Sbb\setminus\bigcup_a\operatorname{int}(D_a)\subset B_0.\]
All boundary components of $B_0$ lie in the corner disks in this
model. The pieces attached there in $\Sigma$ may contain handles.
For any finite collection of slopes, shrink the disks so that
the corresponding standard curves $\beta_r$ avoid them. In fact, in the identification of the capped planar surface with $\Sbb$, we may take all the capping disks to lie in a single small disk in $D_1\setminus\{q_1\}$.
This choice  will be useful in the grading calculation. 

For these slopes, take coherent small Hamiltonian translates $\betaso_r$
of $\betaso$. For each $\beta\in\betaso$, choose a product neighborhood
$U_\beta\simeq\beta\times(-1,1)$, disjoint from the markings, the other
such neighborhoods, and the rational curves. The corresponding
translates lie in $U_\beta$. Each pair meets in two points and bounds
the standard pair of small empty bigons. Set
\[
 \betas_r=\betaso_r\cup\{\beta_r\}\qquad\text{and}\qquad
 \Hcal_r=(\Sigma,\alphas,\betas_r,\pp).
\]
The curve $\beta_r$ cuts the exceptional lower ball into the two
bridge balls representing $R_r$. Hence $\Hcal_r$ is a common
pointed Heegaard diagram for $(Y,L_r,\pp)$. This is the
positive-genus version of the bridge construction in
\cite[Section~3]{E25}.
Write
\[
 (C_r,d_r)=\widehat{\CFK}(\Hcal_r;\FF),\qquad
 \Hbb_r(T)=\HFKh(Y,L_r,\pp;\FF)=H_*(C_r,d_r).
\]
Its generators are the intersection tuples of $\alphas$ and
$\betas_r$, and
\[
 d_r\mathbf x=
 \sum_{\mathbf y}\;
 \sum_{\substack{\phi\in\pi_2(\mathbf x,\mathbf y)\\
       \mu(\phi)=1,\ n_{\pp}(\phi)=0}}
 \#\widehat{\mathcal M}(\phi)\,\mathbf y,
 \qquad n_{\pp}=\sum_{p\in\pp}n_p.
\]
Here $\widehat{\mathcal M}(\phi)$ is the moduli space of disks
modulo translation, and counts are taken in $\FF$.
An orientation of $L_r$ extending those on the closed components
colors $\qq$ and identifies this with the usual pointed hat
complex. Its differential avoids every marked point and does
not depend on the chosen coloring.

The complexes split over $\spinc\in\SpinC(Y)$ and we write
$C_r(\spinc)$ and $\Hbb_r(T,\spinc)$ for the summands.
They have a relative $\delta$ grading and the relative Alexander
gradings of $K_1,\ldots,K_\ell$. Choose Seifert surfaces for
these closed components in $Y\setminus\operatorname{int}(B)$
and use them for every filling. The grading origins can then
be chosen compatibly. Their precise grading groups, and the
additional Alexander grading of the sublink meeting $B$, are
described in Section~\ref{sec:gradings}.

All polygon maps below avoid $\pp$. Choose generic
almost-complex structures for strips, triangles, rectangles and
pentagons, agreeing on the broken boundary strata. Admissibility
gives finite counts and the standard compactifications of the
zero- and one-dimensional moduli spaces~\cite{OStri}.
If a further winding is needed for a target slope, continuation
identifies its associated complexes with the previously fixed
ones. 
Thus their maps on homology can be fixed
independently of the target slope.

For an ordered slope triple, write $\beta_i=\beta_{r_i}$,
$\betaso_i=\betaso_{r_i}$ and $\betas_i=\betas_{r_i}$ for $i=0,1,2$. For $i\geq 3$ let $\beta_i$ be a small Hamiltonian isotope of $\beta_{i-3}$ meeting it transversely in two points, let $\betaso_{i}$ be a Hamiltonian isotope of $\betaso_{i-3}$ supported in $\cup_\beta U_\beta$, and set $\betas_i=\betaso_i\cup\{\beta_i\}$. The top intersection points between the corresponding curves in $\betas_i$ and $\betas_{i+3}$ give the closed generator 
\[\ones_{i,i+3}\in \widehat{\CF}(\betas_{ i},\betas_{{i+3}};\pp).\] 
Let $x_i^j\in\beta_i\cap\beta_{i+1}$ be the local generators from
Section~\ref{sec:local-proof}. Associated with each $\beta\in\betaso$ and in $U_\beta$, choose the degree-zero generator (representing the continuation unit
between its two small Hamiltonian translates). Let
$\Theta_i^{\rm o}$ be the product of these top generators. 
Define the comparison generators
\begin{equation}\label{eq:comparison-generators}
 \Theta_i^j=x_i^j\times\Theta_i^{\rm o}
 \in\widehat{\CF}(\betas_{ i},\betas_{{i+1}};\pp).
\end{equation}
These are cycles in the adapted comparison diagrams below.
The rational factor has no puncture-free bigons, and the two
small bigons in each unchanged factor cancel over $\FF$.

For attaching collections $\gammas_0,\ldots,\gammas_k$, let
\[
 F_{\gammas_0,\ldots,\gammas_k}:
 \bigotimes_{j=1}^{k}
 \widehat{\CF}(\gammas_{j-1},\gammas_{j};\pp)
 \longrightarrow
 \widehat{\CF}(\gammas_0,\gammas_k;\pp)
\]
be the polygon map defined by counting rigid $(k+1)$-gons with
$n_{\pp}=0$. We extend scalars to $\K$ and compose matrix
coefficients in the order of the corners. We denote $F_{\betas_{j_0},\ldots,\betas_{j_k}}$ simply by $F_{j_0,\ldots,j_k}$.
For a local exact triangle
$f_i=\sum_jx_i^j\otimes A_i^j$ with coefficient spaces $V_i$, set
\[
 \vartheta_{i}=\sum_j\Theta_i^j\otimes A_i^j
 \in\widehat{\CF}(\betas_{ i},\betas_{{i+1}};\pp)
       \otimes\Hom_\K(V_i,V_{i+1}),\qquad \text{with}\ \ V_{i+3}=V_i.
\]

\begin{lemma}\label{lem:comparison-polygons}
Let $(r_0,r_1,r_2)$ be an ordered slope triple of
Theorem~\ref{thm:local}, Proposition~\ref{prop:four-charts} or
Corollary~\ref{cor:crossing-charts}, with the local maps $f_i$
provided by their constructions. For coherent split polygon data,
the associated chains $\vartheta_i$ satisfy
\begin{align}\label{eq:comparison-zero-product}
	\partial\vartheta_i&=0,\qquad
	F_{i,{i+1},{i+2}}
	(\vartheta_i,\vartheta_{i+1})=0,\qquad
	F_{i,{i+1},{i+2},{i+3}}
	(\vartheta_i,\vartheta_{i+1},\vartheta_{i+2})
	=\ones_{i,i+3}\otimes\id_{V_i}.
\end{align}
All identities hold at the chain level.
\end{lemma}
\begin{proof}
Write
\[
 \Sigmai=\Sbb\setminus\bigcup_{a=1}^4\operatorname{int}(D_a)
       \subset B_0,\qquad
 \Sigmao=\Sigma\setminus\operatorname{int}(\Sigmai).
\]
The two surfaces meet along the circles $\gamma_a=\partial D_a$.
Each component of $B_0\setminus\Sigmai$ contains the corresponding
marking $q_a\in\qq$. The other planar components $B_j$ contain their
ordinary marked pairs. Shrink the annular neighborhoods $U_\beta$
if necessary, so that each complementary region outside $\Sigmai$
and the $U_\beta$ is joined to a marking without crossing a
comparison curve. Thus a positive domain with boundary on the
$\beta$-collections and with $n_{\pp}=0$ vanishes near every $\gamma_a$
and outside $\Sigmai\cup\bigcup_\beta U_\beta$.

Choose the almost complex structures to be nearly symmetric,
with positivity of domains, and split in the product region
$\Sigmai\times\prod_{\beta\in\betaso}U_\beta$ of the symmetric
product. Every comparison polygon with $n_{\pp}=0$ lies in this
region: positivity gives the stated restriction on its support,
and each divisor has one coordinate in each factor by the corner
conditions. In particular there is no intersection with the
diagonal between these factors. Given a contributing class $\phi$ of $n$-gons, for a fixed conformal structure $\zeta$ of the source polygon, its moduli space is the product
\[
 \mathcal M_{\zeta}(\phi)=
 \mathcal M_{\zeta}(\phi_{\Sigmai})\times
 \prod_{\beta\in\betaso}\mathcal M_{\zeta}(\phi_\beta).
\]
For $n=3,4$, all annular inputs are units (i.e. top intersection points). At fixed conformal structure an annular factor has index zero for a unit  output and one for a bottom output. If $m$ outputs are bottom generators, the
pillowcase factor of a rigid $n$-gon has index $3-n-m$. Allowing the
$n-3$ conformal parameters gives expected dimension $-m$, so regularity
forces $m=0$. The fixed-parameter unit count in each annulus is one
for triangles and hence also for quadrilaterals by degeneration to
two triangles, since the annular differential vanishes.

For strips, the rational factor has no empty bigons and the two
small bigons in each annulus cancel. Thus $\partial\vartheta_i=0$.

Denote the product of the outside units from $\betaso_i$ to
$\betaso_j$ by $\ones^{\rm o}_{i,j}$. For $k=2,3$, the preceding
calculation gives
\begin{equation}\label{eq:composition-rule}
\begin{split}
	F_{i,\ldots,{i+k}}
	(\vartheta_i,\ldots,\vartheta_{i+k-1})&=\sum_{j_0,\ldots,j_{k-1}}
	F_{\beta_i,\ldots,\beta_{i+k}}
	(x_i^{j_0},\ldots,x_{i+k-1}^{j_{k-1}})
	\times \ones^{\rm o}_{i,i+k}
	\otimes
	A_{i+k-1}^{j_{k-1}}\cdots A_i^{j_0}\\
	&= F_{\beta_i,\ldots,\beta_{i+k}}\left(f_i,\ldots,f_{i+k-1}\right)\times \ones^{\rm o}_{i,i+k}.
\end{split}
\end{equation}
On the pillowcase the consecutive products of the $f_i$ vanish at the chain level. In fact, they vanish in Floer homology by exactness, and the distinct-curve
complexes have zero differential implying the claim. Therefore, from $f_{i+1}\circ f_i=0$ we find
\[F_{i,i+1,i+2}(\vartheta_i,\vartheta_{i+1})
=F_{\beta_i,\beta_{i+1},\beta_{i+2}}(f_i,f_{i+1})\times 
\ones^{\rm o}_{i,i+2}
=0.\]

Finally, if we apply \eqref{eq:composition-rule} with $k=3$ we find
\begin{align*}
	F_{i,i+1,i+2,i+3}(\vartheta_i,\vartheta_{i+1},\vartheta_{i+2})
	&=F_{\beta_i,\beta_{i+1},\beta_{i+2},\beta_{i+3}}(f_i,f_{i+1},f_{i+2})\times\ones^{\rm o}_{i,i+3}.
\end{align*}	
Degree comparisons imply that $F_{\beta_i,\beta_{i+1},\beta_{i+2},\beta_{i+3}}(f_i,f_{i+1},f_{i+2})$ can only use the top intersection point $1_{i,i+3}$ between $\beta_i$ and $\beta_{i+3}$. Therefore, the latter expression is of the form $1_{i,i+3}\otimes A$ for an endomorphism $A\in\Hom_\K(V_i,V_i)$. 
In the cone presentation of the cyclically rotated local triangle,
this return square represents the composite of the inverse cone maps
on $\beta_i\otimes V_i$. Indeed, a null-homotopy component for two
successive arrows would have degree $d_j+d_{j+1}+1=-d_{j+2}$,
whereas the reverse intersection space is concentrated in degree
$-1-d_{j+2}$, with the local arrow degrees $d_0=d_1=0$, $d_2=-1$.
The self-comparison differential vanishes, so the unit identity in
homology gives $A=\id_{V_i}$ on chains. In particular, 
\begin{align*}
	F_{i,i+1,i+2,i+3}(\vartheta_i,\vartheta_{i+1},\vartheta_{i+2})
	&=(1_{i,i+3}\times\ones^{\rm o}_{i,i+3})\otimes \id_{V_i}=\ones_{i,i+3}\otimes \id_{V_i}.
\end{align*}	
This completes the proof.
\end{proof}

\subsection{The triangle and its proof}
The comparison chains and the polygon identities above give the
maps on the knot Floer complexes. In the following theorem the
gradings on each coefficient space and the relative origins of the
three complexes are chosen compatibly, as in Section~\ref{sec:local-proof}.

\begin{thm}[Rational tangle replacement]\label{thm:global}
Let $Y$ be a closed, connected, oriented $3$-manifold and $T$ a
componentwise null-homologous four-ended exterior tangle with the common marking $\pp$ as before. Let $(r_0,r_1,r_2)$ be a triple in
Proposition~\ref{prop:four-charts}, Corollary~\ref{cor:crossing-charts}
or Theorem~\ref{thm:local} and  fix the corresponding local triangle
maps $f_i=\sum_j x_i^j\otimes A_i^j$, where
$A_i^j\in\Hom_\K(V_i,V_{i+1})$. For every $\spinc\in\SpinC(Y)$,
set
\begin{equation}\label{eq:global-maps}
 \Fmap_i=\sum_j
 F_{\alphas,\betas_{ i},\betas_{{i+1}}}(-,\Theta_i^j)
       \otimes A_i^j:
 C_{r_i}(\spinc)\otimes V_i
 \longrightarrow  C_{r_{i+1}}(\spinc)\otimes V_{i+1}.
\end{equation}
Then the $\Fmap_i$ are chain maps, and there is a chain homotopy
equivalence
\begin{equation}\label{eq:global-cone}
 \Cone(\Fmap_0)\simeq C_{r_2}(\spinc)\otimes V_2.
\end{equation}
Moreover, 
the induced triangle is exact:
\[
 \Hbb_{r_0}(T,\spinc)\otimes V_0\xrightarrow{(\Fmap_0)_*}
 \Hbb_{r_1}(T,\spinc)\otimes V_1\xrightarrow{(\Fmap_1)_*}
 \Hbb_{r_2}(T,\spinc)\otimes V_2\xrightarrow{(\Fmap_2)_*}
 (\Hbb_{r_0}(T,\spinc)\otimes V_0)[1].
\]
For the relative grading $(\delta,A_1,\ldots,A_\ell)$, the unshifted
maps have degrees
\[
 \deg(\Fmap_0)=\deg(\Fmap_1)=(0,0,\ldots,0),\qquad
 \deg(\Fmap_2)=(-1,0,\ldots,0).
\]
The equivalence \eqref{eq:global-cone} has degree zero. In a
nontorsion $\SpinC$ summand the $\delta$ coordinate is taken modulo
$d(\spinc)>0$, where
\[
d(\spinc)\Z=
\{\langle c_1(\spinc),H\rangle:H\in H_2(Y;\Z)\}.
\]
 The $V_i$ are supported
in a single $\delta$ degree and in degree zero for each $A_a$,
$1\leq a\leq\ell$.
The coefficient spaces and matrices may be chosen independently of
$Y,T,\spinc$. The four
companion families yield such a triangle for every non-reference
rational completion.
\end{thm}
\begin{proof}
Identify the lower translates across their annuli and close the rational
edges in $B$. In the flow-line formula the basepoint paths agree on the
closed components, and changing the $w$ endpoint on the $j$th exterior
arc contributes $\pm u_j=0$ by \eqref{eq:exterior-null-homology}.
The remaining cycle bounds the polygon domain, so its Poincar\'e
dual, the difference of the ambient $\SpinC$ labels, vanishes~\cite{OSdisks,OSlinks,OStri,ZemkeQS}.

Write $C_i=C_{r_i}(\spinc)$ and use the small translates for
$C_{i+3}$. Inserting $\ones_{i,i+3}$ gives the continuation equivalence
$\Phi_i:C_i\to C_{i+3}$. Since $\partial\vartheta_i=0$, the triangle
relation makes $\Fmap_i$ a chain map. Set
\begin{equation}\label{eq:global-homotopy}
\begin{split}
& \Hmap_i(u)=F_{\alphas,\betas_i,\betas_{i+1},\betas_{i+2}}
                    (u,\vartheta_i,\vartheta_{i+1})
 :C_{i}\otimes V_i\longrightarrow C_{i+2}\otimes V_{i+2}.\\
 &\mathsf K_i(u)=
 F_{\alphas,\betas_i,\betas_{i+1},\betas_{i+2},\betas_{i+3}}
 (u,\vartheta_i,\vartheta_{i+1},\vartheta_{i+2}):C_i\otimes V_i\longrightarrow 
 C_{i+3}\otimes V_{i}.
 \end{split}
\end{equation}
By Lemma~\ref{lem:comparison-polygons} the comparison triangle
vanishes and the comparison rectangle is the continuation unit. The
rectangle and pentagon relations consequently give
\begin{equation}\label{eq:global-nullhomotopy}
 \partial\Hmap_i+\Hmap_i\partial=\Fmap_{i+1}\Fmap_i\rev{,}
\end{equation}
\begin{equation}\label{eq:global-continuation}
 \Fmap_{i+2}\Hmap_i+\Hmap_{i+1}\Fmap_i
     =\Phi_i\otimes\id_{V_i}+\partial\mathsf K_i+\mathsf K_i\partial.
\end{equation}
 Manolescu's lemma~\cite[Lemma~4]{Manolescu} gives exactness after continuation.
The cone map $P(y,x)=\Fmap_1(y)+\Hmap_0(x)$ restricts to $\Fmap_1$
on $C_1\otimes V_1$. The same two identities give
$\Fmap_2P\simeq(\Phi_0\otimes\id)\operatorname{pr}_2$ by the homotopy
$(\Hmap_1,\mathsf K_0)$. The five lemma applied to the cone sequence
and this triangle shows that $P_*$ is an isomorphism.

For the gradings put $I_\delta=\mu-n_{\pp}$ and
$I_a=n_{\zz_a}-n_{\ww_a}$, using the markings of $K_a$ for $a\ge1$
and also the corner markings for $a=0$ when the coloring is common.
Each rational curve bounds a disk on the side away from the capping
disks, so the lower collections have the same span in $H_1(\Sigma;\Z)$.
Transferring each lower boundary to the next collection in its
homology class decomposes a multiperiodic domain into periodic domains
for successive lower pairs and one $(\alphas,\betas_i)$ pair.
On a lower pair the generators are the complementary regions of the
individual collections and the signed annuli between translates. A
planar region with $b$ boundary circles has $\mu=(2-b)+b=2=n_{\pp}$
and balanced markings for each $I_a$. A signed annulus is the
difference of two empty bigons of index one. On the
$(\alphas,\betas_i)$ pair the disk grading formulas give
$I_\delta\in d(\spinc)\Z$ and $I_a=0$ by componentwise
null-homology~\cite{OSdisks,OSlinks,ZemkeGr}. Thus for fixed polygon
corners each $I_a$ is well defined, and $I_\delta$ is well defined
modulo $d(\spinc)$.

For a $\beta$ comparison corner $\xi$, take its pillowcase degrees
and set $A_a(\xi)=0$ for $a\ge1$. The pillowcase line field has Maslov
winding one at each puncture, giving the correction $n_{\qq}$.
For a common coloring the class in $H^1(\Sbb\setminus\qq;\Z)$ with
meridian values $+1$ at $z$ and $-1$ at $w$ vanishes on each rational
curve and gives $I_0$.
Subtracting $n_{q_1}(D)\Sbb$ from a pillowcase domain $D$ lets it
extend by zero across the capping disks. This preserves both indices
since $\mu(\Sbb)=n_{\qq}(\Sbb)=4$ and the colors are balanced when
defined. The exterior unit factors have index and marking multiplicities
zero.

In a nonempty summand fix the grading of a generator $\mathbf x_*$
on a small translate of one vertex. Transport it by a formal triangle $\psi$ with
comparison corner $\xi$, setting
\[G(\mathbf x)=G(\mathbf x_*)+G(\xi)-I_G(\psi)\] 
for each grading $G$. Such a triangle exists because its boundary obstruction
in $H_1(Y;\Z)$ is the generator difference class computed above.
For a mixed polygon $\phi$ from $\mathbf x$ to $\mathbf y$ with corner
inputs $\xi_j$ (between $\beta$ collections), glue $\phi$ to the reference triangle for $\mathbf x$. Gluing the lower polygon with these comparison corners to the reference
triangle for $\mathbf y$ gives the same corners. The periodic-domain calculation and Maslov
additivity~\cite{OStri,SarkarIndex} give
\begin{equation}\label{eq:mixed-polygon-grading}
 \begin{split}
 \delta(\mathbf y)-\delta(\mathbf x)
   &=\sum_j\delta(\xi_j)-\mu(\phi)+n_{\pp}(\phi),\\
 A_a(\mathbf y)-A_a(\mathbf x)
   &=\sum_j A_a(\xi_j)-I_a(\phi).
 \end{split}
\end{equation}
The first equality is in $\Z/d(\spinc)\Z$, with $\Z/0\Z=\Z$.
The reference arrows in \eqref{eq:graded-reference-data} form two
paths, so one can choose origins along them to give each reference
arrow $\delta$-degree zero. For a common coloring, the four Hopf
maps on that arrow have the $A_0$-degrees of their respective corners.
Continuation transports these origins.

Rigid triangles, rectangles and pentagons avoid $\pp$ and have
Maslov indices $0,-1,-2$, respectively. With the local arrow degrees
$d_0=d_1=0$, $d_2=-1$, equation~\eqref{eq:mixed-polygon-grading} gives
$\delta$-degrees $d_i$, $d_i+d_{i+1}+1$ and $1$ for
$\Fmap_i,\Hmap_i,\mathsf K_i$, respectively. Their $A_a$-degrees are
zero for $a\ge1$. Thus $P$ has degree zero on the shifted cone and,
over $\K$, is a graded chain homotopy equivalence.
\end{proof}

\section{Maslov and Alexander gradings}\label{sec:gradings}

\subsection{Ambient structures, closed components and the parity of the exterior pairing}\label{sec:parity}
For $\spinc\in\SpinC(Y)$, recall that $d(\spinc)\geq0$ is defined by
\[
 d(\spinc)\Z=
 \{\langle c_1(\spinc),H\rangle:H\in H_2(Y;\Z)\}.
\]
The Maslov and $\delta$ gradings on $C_r(\spinc)$ are
relative $\Z/d(\spinc)\Z$ gradings, with
$\Z/0\Z=\Z$. In particular, torsion $\spinc$ gives an
integral relative grading. An Alexander grading is an affine
integer grading once a Seifert surface is fixed; its normalized
origin may be half-integral. These distinctions are needed when
$b_1(Y)>0$~\cite{OSdisks,ZemkeGr}.

Color the marked points of an oriented completion alternately as
$\ww_r\sqcup\zz_r=\pp$, extending $\ww,\zz$ on the closed
components. For a Whitney disk $\phi$ from $\mathbf x$ to
$\mathbf y$, the relative grading formulas are
\begin{equation}\label{eq:maslov-gradings}
\begin{split}
 M_w(\mathbf x)-M_w(\mathbf y)&=\mu(\phi)-2n_{\ww_r}(\phi),\\
 M_z(\mathbf x)-M_z(\mathbf y)&=\mu(\phi)-2n_{\zz_r}(\phi).
\end{split}
\end{equation}
With compatible origins, $M=M_w$ and the total Alexander grading
is $A=(M_w-M_z)/2$. The difference is taken using compatible
lifts of the relative Maslov gradings. Its periodic-domain
ambiguity cancels, and a Seifert surface fixes the Alexander
origin. Thus
\begin{equation}\label{eq:delta-grading}
\begin{split}
 A(\mathbf x)-A(\mathbf y)&=n_{\zz_r}(\phi)-n_{\ww_r}(\phi),\\
 \delta=M-A&=(M_w+M_z)/2,\\
 \delta(\mathbf x)-\delta(\mathbf y)&=\mu(\phi)-n_{\pp}(\phi).
\end{split}
\end{equation}
The last formula is independent of the coloring. Since the
components are null-homologous, recoloring an entire component
also leaves the ambient $\SpinC$ label unchanged. This gives the
common relative $\delta$ grading used in
Theorem~\ref{thm:global}. See also~\cite{OSSunoriented,Wong}.

Let $A_a$ denote the Alexander grading of the closed component
$K_a\subset T$. Its relative difference is obtained by restricting
$n_{\zz_r}-n_{\ww_r}$ to the markings on $K_a$. Fix a Seifert
surface $S_a$ for $K_a$ in $Y\setminus\operatorname{int}(B)$.
The same surface is used for all slopes. Theorem~\ref{thm:global}
preserves each $A_a$. Replacing $S_a$ by $S_a'$ changes its
origin in the $\spinc$ summand by
\[
 \frac12\langle c_1(\spinc),[S_a'-S_a]\rangle,
\]
the same constant for all fillings~\cite[Theorem~2.13]{ZemkeGr}.
Thus no orientation condition on the active strands is needed
to recover $(\delta,A_1,\ldots,A_\ell)$.

We use homological shifts, $C[1]_d=C_{d-1}$. The first two
triangle maps have $\delta$ degree zero, and the connecting map
has degree $-1$ before shifting its target. For a degree-zero
map $f:C\to C'$, this means
\[
 \Cone(f)_d=C'_d\oplus C_{d-1},\qquad
 \partial(y,x)=(\partial y+f(x),\partial x).
\]
All coefficient spaces in Theorem~\ref{thm:global} are
concentrated in one $\delta$ degree and have degree zero in
the closed-component Alexander coordinates. Absolute Maslov
normalizations, when available, require the usual normalization
of the reference groups and maps.

Identify $\qq$ with $(\Z/2)^2$ using the pillowcase coordinates.
The endpoint matching of $R_{p/q}$ pairs each point $u$ with
$u+(q,p)$ modulo two: the two points lie on the same side of
$\beta_{p/q}$. There are three matching types, which we label
by $\infty,0,1$, or equivalently by
$(1,0),(0,1),(1,1)$. Let
\[
 v_T\in\{(1,0),(0,1),(1,1)\}
\]
be the type of the two interval components of the exterior, 
which records only which endpoints are joined.
For a witness $\lambda$, color the puncture with coordinate
$u=(a,b)$ by
\begin{equation}\label{eq:witness-coloring}
 c_\lambda(a,b)=\lambda(b,a)\in\Z/2;
\end{equation}
color zero is $w$ and color one is $z$. Every pair of corners
is an affine line in $(\Z/2)^2$. Interchanging the corner colors
reverses all components meeting $B$.

\begin{prop}\label{prop:exterior-parity}
Let $v_0,v_1,v_2\in(\Z/2)^2\setminus\{0\}$ denote the reductions
of the three primitive slope vectors, and let $v_T$ denote the
exterior matching type. Put
\[
 \mathcal W_T=\{\lambda\in\Hom((\Z/2)^2,\Z/2):
       \lambda(v_i)=1\ (i=0,1,2),\ \lambda(v_T)=1\}.
\]
The colorings \eqref{eq:witness-coloring} for $\lambda\in\mathcal W_T$
are precisely the common $w/z$ colorings of $L_{r_0},L_{r_1},L_{r_2}$
that extend over $T$, up to simultaneous interchange of the four
corner colors. In particular, for an admissibility witness $\lambda$,
its coloring extends over $T$ if and only if
\begin{equation}\label{eq:exterior-witness}
 \lambda(v_T)=1.
\end{equation}
With $D=\{v_0,v_1,v_2,v_T\}$, the number of such witnesses is
\[
 |\mathcal W_T|=\begin{cases}
 2,&|D|=1,\\
 1,&|D|=2,\\
 0,&|D|=3.
 \end{cases}
\]
\end{prop}

For the reference pairs used in this paper, the following table lists
all exterior matching types admitting a common coloring with the
reference pair and the target $p/q$.
\begin{center}
\begingroup
\setlength{\tabcolsep}{12pt}
\renewcommand{\arraystretch}{1.35}
\begin{tabular}{@{}lccc@{}}
\toprule
 & \multicolumn{3}{c}{Target parity $(p,q)\bmod 2$}\\
\cmidrule(l){2-4}
Reference pair & \shortstack{$(1,0)$\\[-1pt]\footnotesize odd, even}
 & \shortstack{$(0,1)$\\[-1pt]\footnotesize even, odd}
 & \shortstack{$(1,1)$\\[-1pt]\footnotesize odd, odd}\\
\midrule
$(\infty,\pm\tfrac12)$ & $\{\infty,0,1\}$ & $\{\infty,0\}$ & $\{\infty,1\}$\\
$(0,\pm2)$            & $\{\infty,0\}$ & $\{\infty,0,1\}$ & $\{0,1\}$\\
$(1,-1)$              & $\{\infty,1\}$ & $\{0,1\}$ & $\{\infty,0,1\}$\\
\bottomrule
\end{tabular}
\endgroup
\end{center}
Each cell lists exterior matching types. A prescribed orientation
selects the witness whose color classes are the incoming and outgoing
endpoint pairs. The color at one corner fixes the interchange.
Signs of slopes and reversal of the arrows do not affect the table.

\subsection{A bigraded refinement}\label{sec:bigraded}
Fix a witness satisfying \eqref{eq:exterior-witness}. In addition
to $A_1,\ldots,A_\ell$, let $A_0$ be the sum of the Alexander
gradings of the components meeting $B$. These components are
grouped together because their number can change with the slope.
Then $A=A_0+\cdots+A_\ell$ is the total Alexander grading.

The local coefficient spaces must also carry an Alexander
grading. With the comparison-generator shifts included in
$A(x_i^j)$, its compatibility condition is
\begin{equation}\label{eq:separate-gradings}
 (A_i^j)_{wv}\ne0\quad\Longrightarrow\quad
 A(w)-A(v)=-A(x_i^j)
\end{equation}
for homogeneous coefficient vectors $v,w$. The local
Alexander grading is assigned to $A_0$. With $\delta=A_1=\cdots=A_\ell=0$
on the coefficients, a vector of local Alexander degree $a$ has
multidegree $(a,a,0,\ldots,0)$ in $(M,A_0,A_1,\ldots,A_\ell)$.

\begin{prop}\label{prop:bigraded-transfer}
In the setting of Theorem~\ref{thm:global}, fix
$\lambda\in\mathcal W_T$ from Proposition~\ref{prop:exterior-parity}.
Let $n_i>0$ satisfy $n_0/a_0=n_1/a_1=n_2/a_2$, and let $V_0,V_1$
be bigraded spaces with $\dim_\K V_i=n_i$ for $i=0,1$,
supported in $\delta=0$ after compatible shifts. Suppose the first matrices $A^j:V_0\to V_1$
are homogeneous as in \eqref{eq:separate-gradings} and satisfy
\[
 \begin{gathered}
 \bigcap_j\ker A^j=0,\qquad \sum_j\im A^j=V_1,\qquad
 \dim\ker N(A)=n_2,\\
 [\dot N(A)]:\ker N(A)\xrightarrow{\simeq}\coker N(A).
 \end{gathered}
\]
Then the coefficient space $V_2$ of dimension $n_2$ and the remaining
coefficient matrices may be chosen so that the global cone equivalence
\[
 \Cone(\Fmap_0)\simeq C_{r_2}(\spinc)\otimes V_2
\]
is homogeneous of degree zero in $(M,A_0,A_1,\ldots,A_\ell)$, for
every $\spinc\in\SpinC(Y)$. In the resulting exact triangle,
\[
 \deg(\Fmap_0)=\deg(\Fmap_1)=(0,0,\ldots,0),\qquad
 \deg(\Fmap_2)=(-1,0,\ldots,0)
\]
before shifting the target of $\Fmap_2$. The coefficient Alexander
grading is assigned to $A_0$, and $V_i$ has degree zero in $A_a$
for $1\leq a\leq\ell$.
\end{prop}
\begin{proof}
Choose the common coloring determined by $\lambda$. On the
pillowcase the ordinary contraction $N$ is homogeneous in
Alexander degree; $\dot N$ counts the same triangles with an
additional scalar weight and has the same degree. Hence
$[\dot N]:\ker N\to\coker N$ is a graded isomorphism.
In the normalization of Section~\ref{sec:local-proof}, $E_0$ and
$E_1$ have $\delta$-degree $-1$. Take $V_2=(\ker N)[1]$, where
$[1]$ raises $M$ by one and leaves $A$ fixed. The inclusion of the
kernel and the map $[\dot N]^{-1}$ on the cokernel in
\eqref{eq:canonicalBC} preserve $A$, so all three coefficient
tuples satisfy \eqref{eq:separate-gradings}. The point class and the continuation
unit have Alexander degree zero. Thus Lemma~\ref{lem:marked-unit}
and Proposition~\ref{prop:completion} give the homogeneous local
triangle.

For a mixed polygon from $\mathbf x$ to $\mathbf y$ avoiding
$\pp$, \eqref{eq:mixed-polygon-grading} gives
$A_0(\mathbf y)-A_0(\mathbf x)=\sum_j A(\xi_j)$.
Along a nonzero product of coefficient entries,
\eqref{eq:separate-gradings} gives the opposite difference.
Thus $\Fmap_i,\Hmap_i,\mathsf K_i$ and continuation preserve $A_0$.
The cone equivalence of Theorem~\ref{thm:global} is therefore graded
in $A_0$ as well, and $M=\delta+\sum_{a=0}^\ell A_a$ gives the
stated Maslov degrees.
\end{proof}

\begin{thm}[Bigraded rational replacements]\label{thm:bigraded}\label{thm:bigraded-reciprocal}
Let $Y$ be a closed, connected, oriented $3$-manifold and $T$ a
componentwise null-homologous four-ended exterior tangle with the common marking $\pp$ as before.
Choose the positive and relatively prime integers $p,q$, set $g=\gcd(q,2)$ and $(r_0,r_1,r_2)=(\infty,1/2,-p/q)$, and
suppose that
\begin{equation}\label{eq:bigraded-range}
 4p^2-4pq-2q^2+4\leq2g^2.
\end{equation}
For every
$\lambda\in\mathcal W_T$, orient $L_{r_i}$ by the corresponding
common coloring. There exist a finite extension $\K/\FF$,
coefficient spaces $V_i$ graded by $(M,A_0,\ldots,A_\ell)$, and maps $A_i^j:V_i\to V_{i+1}$,
depending only on $(p,q,\lambda)$, such that
\[
 (\dim_\K V_0,\dim_\K V_1,\dim_\K V_2)=(q+2p,q,2),\qquad
 V_2=\K_{(0,0)}\oplus\K_{(1,1)}.
\]
Here $\K_{(a,a)}$ denotes a line of multidegree
$(a,a,0,\ldots,0)$. Each $V_i$ is a direct sum of such lines.
 For every $\spinc\in\SpinC(Y)$, the triangle
\begin{equation}\label{eq:bigraded-global-triangle}
 \Hbb_\infty(T,\spinc)\otimes V_0\xrightarrow{(\Fmap_0)_*}
 \Hbb_{1/2}(T,\spinc)\otimes V_1\xrightarrow{(\Fmap_1)_*}
 \Hbb_{-p/q}(T,\spinc)\otimes V_2\xrightarrow{(\Fmap_2)_*}
 (\Hbb_\infty(T,\spinc)\otimes V_0)[1]
\end{equation}
is exact in the grading $(M,A_0,A_1,\ldots,A_\ell)$. The maps
$\Fmap_i$ are given by \eqref{eq:global-maps} and have degrees
$(0,0,\ldots,0)$ for $i=0,1$ and $(-1,0,\ldots,0)$ for $i=2$
before shifting the target. The corresponding cone equivalence is
homogeneous of degree zero.
The assertion also holds after integral pillowcase coordinate changes,
with the witness and the exterior matching transported. For an
orientation-reversing change, the arrows are reversed by graded
Floer duality. In particular it holds for the four families of
Proposition~\ref{prop:four-charts} and their images under these
coordinate changes, for every compatible exterior orientation.
\end{thm}
\begin{proof}
Theorem~\ref{thm:bigraded-local} gives the homogeneous local
triangle with the specified coefficient gradings throughout
\eqref{eq:bigraded-range}.
Proposition~\ref{prop:exterior-parity} identifies precisely the
orientations that extend over $T$, and
Proposition~\ref{prop:bigraded-transfer} gives
\eqref{eq:bigraded-global-triangle} with its claimed gradings.
Coordinate changes transport the coloring and the polygon
domains. Reflection additionally uses graded Floer duality,
which reverses coefficient Alexander degrees. These operations
preserve adjacent degrees in $V_2$, up to an overall shift.
At $r=0,\infty$ in Proposition~\ref{prop:four-charts} and
Corollary~\ref{cor:crossing-charts}, the rotated evaluation triangle
has $V_2$ equal, up to shift and duality, to the Floer group of two
curves of half-intersection one. Its two generators differ by one
in Alexander degree, by the bigon containing one marking.
\end{proof}

For torsion $\spinc$, the theorem gives the ordinary relative
Maslov--Alexander bigrading. For nontorsion $\spinc$, the
Maslov coordinate is taken modulo $d(\spinc)$, while all
Alexander coordinates remain affine integral.
When two components meet $B$, $A_0$ records the sum of their
Alexander gradings. For $p=q=1$ the witness is $\lambda(a,b)=a$,
$V_1$ is a line, and the two arc
polynomials in \eqref{eq:graded-incidence-arc-profiles} are $1$ and
$x^{-2}+1+x^2$. The arc isomorphism therefore forces the three
generators of $V_0$ into consecutive $A_0$-degrees.

On the fixed pair, the admissibility witnesses are
\[
 \lambda_0(a,b)=a\quad(p\text{ odd}),\qquad
 \lambda_1(a,b)=a+b\quad(p+q\text{ odd}).
\]
When $q$ is odd there is exactly one, and when $q$ is even both
are available. A witness is compatible with the exterior
matching precisely when $\lambda(v_T)=1$. Together with
Proposition~\ref{prop:numerical} and
Theorem~\ref{thm:bigraded-local}, this proves that the local
Alexander refinement has exactly the same numerical range as
the ungraded triangle for this family. This statement does not
settle the conjecture for unrestricted triples.

\subsection{The main theorems and a two-map example}\label{sec:reconstruction}
For a triangle used in either Theorem~\ref{thm:main-two} or~\ref{thm:main-all}
with target $r$, let $\Gmap_r=(\Fmap_0)_*$
be the corresponding homology map. All tensor products with the
coefficient spaces are taken after extension of scalars to $\K$.
The cone equivalences of Theorems~\ref{thm:global} and~\ref{thm:bigraded}
identify the pointed group, with its coefficient factor, as
\begin{equation}\label{eq:reconstruction-cone-splitting}
 \Hbb_r(T,\spinc)\otimes V_2
 \cong \coker\Gmap_r\oplus(\ker\Gmap_r)[1],
\end{equation}
noncanonically in the relevant grading. Here the splitting is the
standard one over a field. In each $(\delta,A_1,\ldots,A_\ell)$
degree, $V_2$ doubles the dimension. Retaining $A_0$ gives the
following recursion.
Write $h_{m,\mathbf b}=\dim_\FF\Hbb_r(T,\spinc)_{m,\mathbf b}$,
where $\mathbf b=(b_0,\ldots,b_\ell)$, and let $\mathbf e_0$
be the unit vector in the $A_0$ coordinate. For
$V_2=\K_{(0,0)}\oplus\K_{(1,1)}$, the equality of graded dimensions is
\begin{equation}\label{eq:intro-graded-recovery}
 h_{m,\mathbf b}+h_{m-1,\mathbf b-\mathbf e_0}
 =\dim_\K(\coker\Gmap_r)_{m,\mathbf b}
  +\dim_\K(\ker\Gmap_r)_{m-1,\mathbf b}.
\end{equation}
Starting below the finite $A_0$-support and increasing $b_0$
determines the $h_{m,\mathbf b}$ uniquely, also when $m$ is taken
modulo $d(\spinc)$.

The usual extra-point factors are removed from the resulting pointed
group, using their known gradings~\cite[Proposition~5.3]{ZemkeQS}.
In particular an extra pair on a component indexed by $j$ contributes
$\FF_{(0,\mathbf 0)}\oplus\FF_{(-1,-\mathbf e_j)}$ in
$(M,A_0,\ldots,A_\ell)$, where $\mathbf e_j$ is the $j$th Alexander
coordinate vector (use $j=0$ on the active sublink).

\begin{proof}[Proof of Theorem~\ref{thm:main-two}]
Let $r=p/q$ satisfy $p^2>3q^2$. Corollary~\ref{cor:crossing-charts}
gives the triangle on $(1,-1,r)$ with coefficient dimensions
$(|p+q|,|p-q|,2)$. Inversion of the slope coordinate and reversal
of arrows give the triangle on $(-1,1,1/r)$ and interchange the
first two dimensions. The cases $r=\infty$ and $1/r=0$ are the
evaluation triangles in that corollary. Pass to a common finite
extension and identify the underlying coefficient spaces in the
two triangles with $V_+^r,V_-^r,V$; their grading shifts are chosen
separately for each triangle.

Theorem~\ref{thm:global} gives the cone equivalences in each
$\spinc$ and $(\delta,A_1,\ldots,A_\ell)$ degree. Equation
\eqref{eq:reconstruction-cone-splitting} gives the computation from
the two sets of Hopf maps. Whenever one of these
triples has a common coloring extending over $T$,
Theorem~\ref{thm:bigraded} gives its homogeneous coefficient
matrices; the endpoint cases use homogeneous evaluation.
Equation~\eqref{eq:intro-graded-recovery} then determines
its full graded group. The two displayed
triangles use their own compatible colorings and coefficient
gradings.
\end{proof}

\begin{proof}[Proof of Theorem~\ref{thm:main-all}]
Choose the origin at a $w$ corner. The two nonzero vectors on which
$\lambda$ takes value one form a basis modulo two. Using their
representatives in $\{(1,0),(0,1),(1,1)\}$ as columns, in the order
of determinant one, gives a matrix $M\in\mathrm{SL}(2,\Z)$.
In the slope coordinates $v\mapsto M^{-1}v$, the witness is
$\lambda\circ M(a,b)=a+b\bmod2$ and the exterior has type $0$ or
$\infty$, since $\lambda(v_T)=1$. This proves the claimed
normalization. In these coordinates all six reference slopes in
\eqref{eq:graded-reference-data} extend the given exterior orientation.

For a nonreference slope $r=p/q$, choose the directed pair
$(r_0,r_1)$ in the table preceding Proposition~\ref{prop:four-charts}. By
this proposition and Theorem~\ref{thm:global}, its
triangle has coefficient dimensions
\[
 (\dim_\K V_0,\dim_\K V_1,\dim_\K V_2)
 =\bigl(|\det(v_1,v_r)|,|\det(v_r,v_0)|,2\bigr),
\]
where $v_0,v_1,v_r$ are primitive vectors for the three slopes.
The first map on homology is exactly the combination of the four
Hopf maps on this arrow in \eqref{eq:intro-graded-cone-map}.
The differential and the reference polygon maps avoid $\pp$, so
changing the active corner coloring does not change these counts
or their relative $(\delta,A_1,\ldots,A_\ell)$ degrees.
Equation~\eqref{eq:reconstruction-cone-splitting} therefore gives
the computation in this grading for every $r$.

If $p+q$ is odd, all three slope vectors have value one under the
fixed normalized witness. The same holds for $v_T$. Thus
Proposition~\ref{prop:exterior-parity} and Theorem~\ref{thm:bigraded}
apply to the selected companion family and give the cone equivalence
in the full grading, with $V_2=\K_{(0,0)}\oplus\K_{(1,1)}$ in
$(M,A_0)$. Equations~\eqref{eq:intro-graded-cone} and
\eqref{eq:intro-graded-recovery} follow. Reference slopes already
have their groups among the prescribed data. This proves the theorem.
\end{proof}

The even-denominator reciprocal family admits a smaller calculation.
In the normalized parametrization, take the target $-1/(2n)$,
$n\ge1$. Appendix~\ref{app:graded-reciprocal} uses
coefficient dimensions $(n+1,n,1)$ over $\FF$ itself. Let $\fmap^j:\Hbb_\infty(T,\spinc)\to\Hbb_{1/2}(T,\spinc)$,
$1\leq j\leq4$, be the Hopf maps in the generator ordering of that
appendix. Only $\fmap^2,\fmap^4$ occur, and the homology map is
\begin{equation}\label{eq:two-map-reciprocal}
 \Gmap_n=
 \fmap^4\otimes\begin{pmatrix}I_n&0\end{pmatrix}
 +\fmap^2\otimes\begin{pmatrix}0&I_n\end{pmatrix}:
 \Hbb_\infty(T,\spinc)^{\oplus(n+1)}
 \longrightarrow\Hbb_{1/2}(T,\spinc)^{\oplus n}.
\end{equation}
For the normalized witness $\lambda(a,b)=a+b$, the corners
$x_0^2,x_0^4$ have the same Alexander degree, so each direct
sum has a single coefficient shift as in Appendix~\ref{app:graded-reciprocal}.
Normalize the line $V_2$ at $-1/(2n)$ to bidegree $(0,0)$. The cone sequence splits over $\FF$ to give a
noncanonical graded vector-space isomorphism
\[
 \Hbb_{-1/(2n)}(T,\spinc)
 \cong\coker\Gmap_n\oplus(\ker\Gmap_n)[1].
\]
Hence these two fixed homogeneous maps determine this entire
reciprocal family in $(M,A_0,\ldots,A_\ell)$ over $\FF$.

\subsection{A reusable collection of calculations}
For a fixed normalized exterior, record the graded reference
data of Theorem~\ref{thm:main-all} over $\FF$, including the grading
origins and map degrees. The universal coefficient matrices and
their gradings may be tabulated independently. For a target slope,
select an arrow as in Proposition~\ref{prop:four-charts}, extend
scalars to $\K$, and apply \eqref{eq:intro-graded-recovery} or
\eqref{eq:reconstruction-cone-splitting} to its four-map combination.
Only the coefficient dimensions grow with the numerator and
denominator of the target; the exterior data remain fixed.

For comparison, summing over the gradings in a fixed $\spinc$
summand, we set $n_i=\dim_\K V_i$. With $n_2=2$,
\eqref{eq:reconstruction-cone-splitting} gives
\[
 \frac{\left|n_0\dim\Hbb_{r_0}(T,\spinc)
          -n_1\dim\Hbb_{r_1}(T,\spinc)\right|}{2}
 \le\dim\Hbb_r(T,\spinc)
 \le\frac{n_0\dim\Hbb_{r_0}(T,\spinc)
          +n_1\dim\Hbb_{r_1}(T,\spinc)}{2}.
\]
The four recorded maps replace these bounds by an exact rank
calculation, and their homogeneous components give the result in
each prescribed grading. The resulting data determine the graded
hat groups up to isomorphism; an Alexander-filtered chain complex
requires the corresponding chain data.

\appendix
\section{Construction of the coefficient matrices}\label{app:coefficient-construction}

We prove Proposition~\ref{prop:unit-matrices} for the fixed pair
$(\beta_0,\beta_1)=(\beta_\infty,\beta_{1/2})$. The coefficient
dimensions for $\beta_2=\beta_{-p/q}$ are $(a,b,2)=(q+2p,q,2)$.
By Proposition~\ref{prop:completion}, a nonempty family of exact
first matrices has a component of codimension at most four in
$\Hom_\K(\K^a,\K^b)^{\oplus4}$. This freedom will be used to assemble
triangles at neighboring slopes. We call the map obtained by pairing
with one component of $\alpha_i$ an \emph{arc contraction}.

\subsection{The triangles at reciprocal slopes}\label{app:reciprocal-slopes}

We begin with the case $p=1$.
Choose distinct elements
$\xi_0,\xi_1,\zeta_0,\ldots,\zeta_{q-1}$ in a characteristic-two
extension and form the $2\times q$ Cauchy matrix
\[
 s_{vu}=\frac1{\xi_v+\zeta_u},\qquad
 S=(s_{vu})_{0\leq v<2,\ 0\leq u<q}.
\]
Every entry and every $2\times2$ minor of $S$ is nonzero. Indeed,
the determinant on columns $u,u'$ is
\[
 \frac{(\xi_0+\xi_1)(\zeta_u+\zeta_{u'})}
 {(\xi_0+\zeta_u)(\xi_1+\zeta_u)(\xi_0+\zeta_{u'})(\xi_1+\zeta_{u'})}.
\]
Use the standard coefficient bases $(e_u)_{0\le u<q}$ of
$\K^q$ and $(e_v)_{0\le v<2}$ of $\K^2$. We read the intersection labels
 cyclically, with the last label denoted by zero, as specified by the lifts below. Define the middle map
$f_1:\beta_1\otimes\K^q\to\beta_2\otimes\K^2$
by its matrix entries in these bases:
\begin{equation}\label{eq:cauchy-middle-new}
 (f_1)_{vu}=s_{vu}
       \bigl(x_1^{\,2+u-v}+x_1^{\,2q+2-u+v}\bigr).
\end{equation}
Its contraction against $\beta_0$ has size $4q$; the required
kernel dimension is $q+2$. This is a cyclic use of
Proposition~\ref{prop:completion}.

Here are the triangle counts needed for the calculation. Lift the
$\beta_0$-side to $x=1/2$. The other two sides lie on
\[
 x+2y=i+\tfrac12,\qquad -x+qy=j-\tfrac12.
\]
The three vertex heights are $i/2$, $j/q$, and $(i+j)/(q+2)$.

The first two heights label the intersections on the vertical line
by $i\bmod4$ and $j\bmod 2q$, respectively. To label the middle
intersection, use the lift $x+2y=1/2$ of $\beta_1$ and label the
intersection of height $s/(q+2)$ by $s\bmod 2(q+2)$. The involution
and an even horizontal translation take the lift $x+2y=i+1/2$ to
this chosen line, so the middle label is
\[
 s\equiv(-1)^i(i+j)\pmod{2(q+2)}.
\]

At a triple intersection (e.g. $(i,j)=(2,q)$), make a small
generic Hamiltonian displacement in a disk avoiding the punctures
and auxiliary mark, without introducing pairwise intersections.
Nondegenerate triangles and their puncture multiplicities persist.
Each zero-area limit becomes one small contributing triangle. We use
these limiting labels also in the calculations below, while the marked
crossing numbers are unchanged. See~\cite{ES26} for more details.

Choose $1\leq i\leq4$. The triangle avoids the integer lattice
exactly for $(i,j)$ satisfying
\begin{equation}\label{eq:seed-row-intervals-new}
	j\in I_i:=\left[\left\lfloor\frac{i-1}{2}\right\rfloor q, \left\lceil\frac{i+1}{2}\right\rceil q\right]=\begin{cases}[0,q]&\text{if }\ i=1;\\ [0,2q]&\text{if }\ i=2;\\  
		 [q,2q]&\text{if }\ i=3;\\  [q,3q]&\text{if }\ i=4.
		\end{cases}.
\end{equation}
See~\cite[Theorem 4.2]{ES26}. Distinct triangles with identical
corner labels are counted separately before reduction modulo two.
On either component of $\alpha_0$, the intersections with $\beta_1$
and $\beta_2$ have labels $0\leq h<2$ and $0\leq l<q$, respectively.
The middle triangle label is $\pm(h+l+1)$. By
\eqref{eq:cauchy-middle-new}, a contraction entry is nonzero precisely
when $2+u-v=h+l+1$, or $h-u=1-v-l$. Grouping by the latter integer
makes each block a square submatrix of $S$ of size one or two, hence
invertible. The sign reversal exchanges the two terms in
\eqref{eq:cauchy-middle-new}, so both arc contractions are invertible.

For the closed contraction, let $(x_2^j)^\vee\in
\HF(\beta_0,\beta_2)$ be the dual basis to
$x_2^j\in\HF(\beta_2,\beta_0)$. Set
\[d_n(j)=\min(j,2n-j),\qquad\text{for}\ \  0\leq j<2n.\]
Extend $d_n$ periodically to $\Z$. An entry from $x_0^i\otimes e_u$ to
$(x_2^j)^\vee\otimes e_v$ can be nonzero only if
\begin{equation}\label{eq:seed-block-degree-new}
 t=u-d_2(i)=v-2+d_q(j),\qquad -2\leq t\leq q-1.
\end{equation}

The row intervals give the following blocks for $q\geq2$.
At $t=-2,q-1$ the block is the $1\times1$ zero matrix. At
$t=-1,q-2$ it has the form
\begin{equation}\label{eq:seed-three-block-new}
 D_t=\begin{pmatrix}0&r&r\\c&h&0\\c&0&h\end{pmatrix},
 \qquad\text{with }
 \begin{pmatrix}\sigma&r\\c&h\end{pmatrix}
 \text{ a }2\times2\text{ submatrix of }S.
\end{equation}
The row and column lists of this submatrix are $(1,0),(1,0)$ for
$t=-1$ and $(0,1),(q-2,q-1)$ for $t=q-2$. The entry $\sigma$
occurs in two endpoint triangles and cancels. For $0\leq t\leq q-3$,
let $C_0,C_1,H$ be columns $t,t+2,t+1$ of $S$, respectively. Then
\begin{equation}\label{eq:seed-four-block-new}
 D_t=\begin{pmatrix}C_0&C_1&H&0\\ C_0&C_1&0&H\end{pmatrix}
\end{equation}
is $4\times4$. The endpoint labels $i=0,2$ and the reflected pair
$i=1,3$ give these blocks via~\eqref{eq:seed-block-degree-new}.

Every block has corank one. For~\eqref{eq:seed-three-block-new},
the right and left kernels are generated by
$(1,c/h,c/h)^T$ and $(1,r/h,r/h)$. For~\eqref{eq:seed-four-block-new},
a right kernel vector is $(x_0,x_1,y,y)^T$ with
$C_0x_0+C_1x_1+Hy=0$. All maximal minors of $(C_0\ C_1\ H)$
are nonzero, so its kernel is a line with nonzero coordinates.
The ordinary contraction thus has corank $q+2$.

To compute the marked contraction, place $z$ at a sufficiently
small negative height on the vertical $\beta_0$-side. Its lifts
have period two. A triangle in
\eqref{eq:seed-row-intervals-new} has marked weight
\[
 k(i,j)=\left\lfloor\frac{j}{2q}\right\rfloor
          -\left\lfloor\frac{i}{4}\right\rfloor\pmod2.
\]
Consequently the marked triangles are exactly determined by
\begin{equation}\label{eq:seed-marked-support-new}
 \{(i,j)\mid j=2q,\ i=2,3\}\ \cup\
 \{(i,j)\mid i=4,\ q\leq j<2q\}.
\end{equation}
In an endpoint pair this selects one of the two triangles which
cancelled in the ordinary count. It also preserves the block
index $t$.

For $t=-2,q-1$ the induced marked scalars are $s_{00},s_{1,q-1}$,
respectively. For~\eqref{eq:seed-three-block-new}, marking one endpoint
row or column and one reflected half gives, in the displayed kernel
and cokernel coordinates,
\[
 \sigma+rc/h=\frac{\det\begin{pmatrix}\sigma&r\\c&h\end{pmatrix}}{h}\ne0.
\]
For~\eqref{eq:seed-four-block-new}, write $H=(h_0,h_1)^T$. The
left kernel is generated by $(h_1,h_0,h_1,h_0)$; marking the $C_0$
column in one half gives $x_0\det(C_0,H)\ne0$, where we may take
$x_0=\det(C_1,H)$. If $q=1$, the two extreme zero blocks are unchanged
and the middle block is
$\left(\begin{smallmatrix}s_{00}&s_{00}\\s_{10}&s_{10}\end{smallmatrix}\right)$,
of rank one with induced marked scalar $s_{00}s_{10}\ne0$.

The arc isomorphisms and block calculations verify
\eqref{eq:completion-test-new}.  Applying
Proposition~\ref{prop:completion} cyclically gives an exact triangle of dimensions
$(q+2,q,2)$ for every $q\geq1$.

\subsection{Choosing compatible coefficient matrices}\label{app:compatible-matrices}

Let $A=(A^j)_{j=1}^4$ and $D=(D^j)_{j=1}^4$, where
\[
 A^j:\K^a\longrightarrow\K^b,
 \qquad D^j:\K^d\longrightarrow\K^e,\qquad\text{for some }d,e>0.
\]
A compatible pair from $A$ to $D$ consists of maps
\[
 h_0:\K^a\longrightarrow\K^d,\qquad
 h_1:\K^b\longrightarrow\K^e,
 \qquad D^jh_0=h_1A^j\quad(1\leq j\leq4).
\]
The block construction in Section~\ref{app:assembly} requires
vanishing of the compatible-pair spaces in both directions.

An exact triangle imposes a useful dimension inequality. If
$U\subset\K^a$ and $W\subset\K^b$ satisfy $A^jU\subset W$
for all $j$, restrict an invertible complementary-arc contraction
to these subspaces. It is still injective, and its source and
target dimensions give
\begin{equation}\label{eq:subspace-inequality-new}
 b\dim U\leq a\dim W.
\end{equation}
For a nonzero compatible pair, set $(r,s)=(\rank h_0,\rank h_1)$
and apply this to its
kernel in the source and its image in the target. One obtains
\begin{equation}\label{eq:rank-ratios-new}
 0<r,s,\qquad \frac ab\leq\frac rs\leq\frac de.
\end{equation}
In particular, the direction from the larger ratio to the smaller
one always has only the zero pair.

\begin{lemma}\label{lem:compatible-choices-new}
Let $p/q,p'/q'\in(0,1)$ be distinct reduced fractions, and put
$(a,b)=(q+2p,q)$, $(d,e)=(q'+2p',q')$. Suppose there are exact
triangles for $(\infty,1/2,-p/q)$ and $(\infty,1/2,-p'/q')$ with
coefficient dimensions $(a,b,2)$ and $(d,e,2)$, respectively.
Over a common finite extension $\K/\FF$ their first tuples
$A=(A^j)_{j=1}^4$, $D=(D^j)_{j=1}^4$ can be chosen so that
\begin{align*}
 \{(h_0,h_1)\in\Hom_\K(\K^a,\K^d)\oplus\Hom_\K(\K^b,\K^e):\;&
 D^jh_0=h_1A^j\ (1\leq j\leq4)\}=\{(0,0)\},\\
 \{(h_0,h_1)\in\Hom_\K(\K^d,\K^a)\oplus\Hom_\K(\K^e,\K^b):\;&
 A^jh_0=h_1D^j\ (1\leq j\leq4)\}=\{(0,0)\}.
\end{align*}
\end{lemma}

\begin{proof}
Work over $\overline{\FF}$ and order the dimensions by $a/b\le d/e$.
For fixed $h_0,h_1$ of ranks $(r,s)$, each equation
$D^jh_0=h_1A^j$ imposes $sa+re-rs$ independent conditions: in
rank normal form the matching block has size $s\times r$, and the
zero blocks have sizes $s\times(a-r)$ and $(e-s)\times r$.
The rank-map parameter dimensions are $r(a+d-r),s(b+e-s)$.
Projectivizing their common nonzero scalar gives the incidence
codimension bound
\begin{equation}\label{eq:incidence-new}
 C=4(sa+re-rs)-r(a+d-r)-s(b+e-s)+1.
\end{equation}

We check that this number exceeds eight. Since
$0<p<q$ and $0<p'<q'$, \eqref{eq:rank-ratios-new} gives
\[
 r=s+t,\quad 1\leq t<2s,\quad
 a\geq\max\{r,b+2\},\quad d\leq3e-2,\quad
 b,e\geq\max\{s,2\}.
\]
Substitution of $a\geq b+2$ and $d\leq3e-2$ in
\eqref{eq:incidence-new} yields
\[
 C-1\geq(2s-t)b+te+8s-2s^2-2st+t^2.
\]
If $s=1$, then $t=1$ and $C\geq10$. If $s\geq2$ and
$t\leq2$, substituting $b,e\geq s$ gives
\[
 C\geq8s-2st+t^2+1\geq4s+5>8.
\]
If $t\geq3$, keep $a\geq\max\{r,b+2\}$. The expression
$(4s-r)a-sb$ is smallest at $b=r-2$, and is therefore at least
$(3s-r)r+2s$. Also
\[(4r-s)e-rd\geq(r-s)s+2r.\]
Together with the remaining terms in \eqref{eq:incidence-new},
these inequalities give $C\geq2(s+r)+1\geq15$.

The product of two exact components has codimension at most eight
by Proposition~\ref{prop:completion}, whereas every bad rank stratum
has codimension greater than eight. Its exact open subset therefore
contains a pair avoiding their finitely many closures. Equation
\eqref{eq:rank-ratios-new} excludes the reverse direction, and the
entries of the chosen matrices lie in a finite extension of $\FF$.
\end{proof}

The endpoint $-1$ requires a separate
calculation. At that endpoint choose the following first matrices
$A^j:\K^3\to\K$:
\begin{equation}\label{eq:minus-one-tuple-new}
 A^4=(0,0,1),\quad A^1=A^3=(0,1,0),\quad A^2=(1,0,0).
\end{equation}
At $-1/2$ there is a triangle with the smaller dimensions
$(2,1,1)$ and first matrices $D^j:\K^2\to\K$
\begin{equation}\label{eq:minus-half-tuple-new}
 D^4=(0,1),\quad D^1=(0,0),\quad
 D^2=(1,0),\quad D^3=(0,1).
\end{equation}
For completeness, these particular choices can be verified by the
same triangle count as above. In cyclic intersection bases the
ordinary contractions are $N_A:\K^6\to\K^6$ and
$N_D:\K^8\to\K^8$. On coordinate columns $\mathbf z$ they are
\begin{align*}
 N_A(\mathbf z)&=(z_3,z_2+z_6,z_1+z_5,z_4,z_1+z_5,z_2+z_6),\\
 N_D(\mathbf z)&=(z_2,z_2+z_4,z_1+z_6+z_8,z_3+z_6,
                      z_5,z_7,z_1+z_6,z_8).
\end{align*}
Both arc contractions for $A$ reverse the three coordinates. The
two for $D$, viewed as maps $\K^4\to\K^4$, are
\[
 (z_2,z_4,z_1+z_4,z_3),\qquad
 (z_2,z_2+z_4,z_1,z_3),
\]
and are invertible. Let $e_i$ denote the standard coordinate
columns and $E_{ij}$ the matrix units. Then
\[
 \dot N_A=E_{5,1}+E_{2,2},\qquad
 \dot N_D=E_{7,1}+E_{2,2}.
\]
The kernel and left-kernel bases for $N_A$ are
$(e_1+e_5,e_2+e_6)$ and
$((e_2+e_6)^T,(e_3+e_5)^T)$; the marked map
between them is
$\left(\begin{smallmatrix}0&1\\1&0\end{smallmatrix}\right)$.
For $N_D$ they are respectively
\[
 (1,0,1,0,0,1,0,0)^T,\qquad (0,0,1,0,0,0,1,1),
\]
and the marked scalar is one. This verifies \eqref{eq:completion-test-new}.

Here the marked point is on $\beta_2$, rather than on
$\beta_0$ as in the middle-map calculation. To verify the stated
marked matrices directly for $q=1,2$, straighten $\beta_{-1/q}$
by $(x',y')=(-x+qy,-y)$. Normalizing its supporting line to
$x'=1/2$ changes its height to $(-1)^j y$. The marked weight of
the triangle with vertical labels $(i,j)$ is consequently
\[
 \left\lfloor\frac{(-1)^j(i+j)}{2(q+2)}\right\rfloor
 -\left\lfloor\frac{(-1)^j j}{2q}\right\rfloor\pmod2.
\]
Together with \eqref{eq:seed-row-intervals-new}, this gives exactly
the contractions displayed above.

Since $A^1=A^3$, a compatible pair $D\to A$ satisfies
$h_1(D^1+D^3)=0$. This forces $h_1=0$ and then $h_0=0$ by
stacked injectivity of $A$. The reverse direction is excluded by
$3>2$ in~\eqref{eq:rank-ratios-new}. Doubling $D$ gives dimensions
$(4,2,2)$ and preserves vanishing.

More generally, for a tuple $D$ of dimensions $(q+2p,q)$, a pair
$D\to A$ is determined by the row $h_1:\K^q\to\K$ via
\[
 h_1(D^1+D^3)=0,\qquad
 h_0=\begin{pmatrix}h_1D^2\\h_1D^1\\h_1D^4\end{pmatrix}.
\]
Vanishing is thus equivalent to $\rank(D^1+D^3)=q$. Failure
has codimension $2p+1>4$ for $p\geq2$, so it cannot contain an
exact component. Recall that two reduced fractions $p/q,p'/q'$
are Farey neighbors if $|pq'-p'q|=1$. The only reciprocal Farey
neighbor of $1$ in $(0,1)$ is $1/2$, already covered. The required
choices therefore exist for every Farey-neighbor pair in $(0,1]$
whose two exact triangles have been constructed.

\subsection{Assembling neighboring slopes}\label{app:assembly}

We spell out the mapping-cone step which uses the preceding choices.
Normalize the total shifts so that
$\HF(\beta_0,\beta_1)$ has degree zero. The reverse intersection
basis has degree $-1$, and products of dual basis elements give
the point class on the corresponding curve. For two first tuples,
write
\[
 A^j:\K^{a_A}\to\K^{b_A},
 \qquad D^j:\K^{a_D}\to\K^{b_D},
\]
and let
\begin{align*}
 T_A&=\Cone\Big(\beta_0\otimes\K^{a_A}
       \xrightarrow{\ \sum_jx_0^j\otimes A^j\ }
       \beta_1\otimes\K^{b_A}\Big),\quad
 T_D=\Cone\Big(\beta_0\otimes\K^{a_D}
       \xrightarrow{\ \sum_jx_0^j\otimes D^j\ }
       \beta_1\otimes\K^{b_D}\Big).
\end{align*}
An extension of $T_A$ by $T_D$ means a triangle
$T_D\to E\to T_A\to T_D[1]$.

\begin{lemma}\label{lem:block-extension-new}
Let $T_A,T_D$ be the two cones above and assume
\[
 \left.\begin{gathered}
 h_0:\K^{a_D}\to\K^{a_A},\quad h_1:\K^{b_D}\to\K^{b_A},\\
 A^jh_0=h_1D^j\qquad(1\leq j\leq4)
 \end{gathered}\right\}\ \Longrightarrow\ h_0=h_1=0.
\]
For every extension triangle $T_D\to E\to T_A\to T_D[1]$ there
exist $Z^j:\K^{a_A}\to\K^{b_D}$ such that
\begin{equation}\label{eq:block-assembly-new}
 F^j=\begin{pmatrix}D^j&Z^j\\0&A^j\end{pmatrix},\qquad 1\leq j\leq4,
\end{equation}
and
\[
 E\simeq\Cone\Big(\beta_0\otimes\K^{a_D+a_A}
       \xrightarrow{\sum_jx_0^j\otimes F^j}
       \beta_1\otimes\K^{b_D+b_A}\Big).
\]
The same assertion holds with $T_A,T_D$ replaced by arbitrary finite
direct sums of copies of the respective cones.
\end{lemma}

\begin{proof}
Represent the extension by a closed map of homological degree $-1$
on the two cones. Its components are forward intersection terms
$\sum_jx_0^j\otimes Z^j$ and two diagonal point-class terms. A
reverse homotopy $Y^j:\K^{b_A}\to\K^{a_D}$ changes the latter by
\[
 (Y^j)_j\longmapsto\Big(\sum_jY^jA^j,\sum_jD^jY^j\Big).
\]
Under the trace pairing the dual kernel is precisely the compatible
pair space $D\to A$. Surjectivity eliminates both diagonal terms.
The quadrilateral correction changes only the forward terms by
degree, so regrouping the $\beta_i$ summands gives
\eqref{eq:block-assembly-new}. For direct sums the same elimination
applies block by block, since each compatible pair between the
original tuples is zero.
\end{proof}

Let $u,v$ be primitive slope vectors with positive denominators,
$|\det(u,v)|=1$, and a common witness taking value one on both.
The notation $u<v$ refers to the corresponding rational slopes. The boundary
case of Proposition~\ref{prop:numerical}, obtained by the
evaluation triangle and its quotient constructions, gives the
triangle whose middle curve has slope
\begin{equation}\label{eq:farey-fan-new}
 w_j=(j+1)u+jv,\qquad j\geq0,
\end{equation}
and, for $j\geq1$, whose outer curves are $\beta_u$ with
multiplicity $j+1$ and $\beta_v$ with multiplicity $j$.
The initial point $w_0=u$ is already known. The nontrivial
triangles have half-intersection numbers $1,j,j+1$ and
$\kappa=2$. More explicitly, if the slopes satisfy
$u<v$, the contributing order with the new curve in the middle is
\[
 \beta_v\otimes\K^j\longrightarrow\beta_{w_j}
 \longrightarrow\beta_u\otimes\K^{j+1}
 \longrightarrow\beta_v\otimes\K^j[1].
\]
For $v<u$ the order of the two outer terms is reversed.
Both orders will be available since the compatible-pair
condition has been arranged in both directions.
One can obtain this boundary triangle directly by successively
factoring the two-generator evaluation map: quotienting its
coefficient inclusion changes $(j+1,j,1)$ to $(j-1,j,1)$,
decreasing the sum of the multiplicities by two. Repeat at a
largest multiplicity. The process terminates at $(0,1,1)$;
the two curves of nonzero multiplicity then coincide, and their
map is the identity. Reversing these geometric cone
factorizations constructs the displayed triangle with its
stated multiplicities.

Suppose now that $u,v$ represent two slopes in $[-1,0)$ for which our fixed-pair triangles have
been constructed. Choose their coefficient matrices as in the
preceding subsection, tensor this boundary triangle by $\K^2$,
and apply Lemma~\ref{lem:block-extension-new}. The result is a
fixed-pair triangle for $w_j$, with coefficient dimensions
obtained by adding $j+1$ copies of those for $u$ and $j$ copies
of those for $v$. Since determinants are linear in this interval,
these are precisely $(q_j+2p_j,q_j,2)$ when
$w_j=(-p_j,q_j)$.

Pair the boundary triangle with $\beta_0$. The middle Floer dimension
is the sum of the outer dimensions, so the sequence is short exact.
Since the middle group is concentrated in one total degree, a common
shift aligns both outer terms with $T_A,T_D$.

These operations reach every slope permitted by the witness
between two Farey neighbors. Here is an explicit termination
argument. Write its primitive vector as $w=ru+sv$, where
$r,s>0$, $\gcd(r,s)=1$, and $r+s$ is odd. Interchange the
endpoints if necessary so that $r>s$, and put
\[
 d=r-s,\qquad j=\lfloor s/d\rfloor,\qquad
 b=s-jd,\qquad a=d-b.
\]
If $b=0$, coprimality forces $d=1$ and $w=w_j$.
Otherwise
\[
 w=a w_j+b w_{j+1},\qquad a,b>0,\quad a+b=d<r+s.
\]
The new endpoints are Farey neighbors, have witness one, and
have already been constructed by \eqref{eq:farey-fan-new}.
Repeat with these endpoints. The positive sum of the target
coefficients decreases strictly, so the process ends. Whenever
a new endpoint pair is used, the preceding subsection supplies
compatible first matrices afresh. Thus no compatibility of an
old choice is assumed to survive an intervening construction.

\begin{proof}[Proof of Proposition~\ref{prop:unit-matrices}]
For odd $p$ and $0<p\leq q$, either $p/q=1/k$, or
$1/(k+1)<p/q<1/k$. The former are the reciprocal triangles; in the
latter case apply the compatible choices and terminating assembly
above to the enclosing reciprocal Farey edge with witness
$\lambda(x,y)=x$. The dimensions are $(q+2p,q,2)$ with the prescribed
total shifts. The contraction against $\beta_2$ has corank two, hence
positive rank $2q(q+2p)-2$, so the converse in
Proposition~\ref{prop:completion} gives~\eqref{eq:completion-test-new}.
The Cauchy seeds and the nonempty algebraic open sets used in this
finite recursion over $\overline{\FF}$ require only finitely many
coefficients, which lie in a common finite extension $\K/\FF$.
\end{proof}

\subsection{Graded matrices for reciprocal slopes}\label{app:graded-reciprocal}

For $p=1$, we construct the separate Maslov and Alexander gradings
for the witness $\lambda(p,q)=p$ and, when $q$ is even, also for
$\lambda(p,q)=p+q$.

We use the labels of Appendix~\ref{app:reciprocal-slopes}, and put
$d_n(j)=\min(j,2n-j)$ for $0\leq j<2n$, extended periodically
to $\Z$. Give the corners of
$\Sbb$ with $y=0$ one color and those with $y=1$ the other.
The punctured bigons between consecutive intersection points
determine the relative Alexander gradings.  With compatible
origins they are
\[
 A(x_0^i)=-d_2(i),\qquad
 A((x_2^j)^\vee)=d_q(j)-2,\qquad
 A(x_1^s)=d_{q+2}(s)-2.
\]
The punctured-bigon difference $n_{\zz}-n_{\ww}$ gives the first two
folded sequences. The coordinate change $(x,y)\mapsto(x+2y,y)$
preserves the colors and gives the third. Compatibility of the three
origins follows also from the identity on the intervals
\eqref{eq:seed-row-intervals-new}:
\[
 d_{q+2}\bigl((-1)^i(i+j)\bmod 2(q+2)\bigr)
       =d_2(i)+d_q(j\bmod2q).
\]

The two labels of~\eqref{eq:cauchy-middle-new} have degree $u-v$,
since $d_{q+2}(s)=d_{q+2}(-s)$ and $1\leq2+u-v\leq q+1$. Assign
Alexander degree $u$ to $e_u\in V_1$ and $v$ to $e_v\in V_2$;
then $f_1$ is homogeneous of degree zero. Both contractions preserve
$t=u-d_2(i)=v-2+d_q(j)$. The block calculation in
Appendix~\ref{app:reciprocal-slopes} gives one kernel and cokernel line
in every degree $-2\leq t\leq q-1$, with an invertible marked map on
each. Homogeneous completion by Proposition~\ref{prop:completion}
gives $V_0$ with these degrees and homogeneous remaining maps. The
point class and continuation unit have Alexander degree zero; the
Maslov degrees follow from $M=\delta+A$ and Theorem~\ref{thm:local}.

\paragraph{\color{black!50!blue}The witness $\lambda(p,q)=p+q$.}
When $q=2n$ is even, the triple $(\infty,1/2,-1/q)$ admits the
second witness $\lambda(p,q)=p+q$. We give a homogeneous construction
for this witness. Adding a $(1,1)$-shifted copy of this smaller triangle
gives the dimensions and target grading of Theorem~\ref{thm:bigraded-local}.

Work over $\FF$. Set $V_0=\FF^{n+1}$ and $V_1=\FF^n$, and define
\[
 A^4=\begin{pmatrix}I_n&0\end{pmatrix},\qquad
 A^2=\begin{pmatrix}0&I_n\end{pmatrix},\qquad
 A^1=A^3=0.
\]
Thus $A^4e_v=e_v$ for $0\le v<n$ and $A^2e_v=e_{v-1}$
for $1\le v\le n$, with the remaining images zero. Their common
kernel is zero and their images span $V_1$.

Use the triangle labels of Appendix~\ref{app:reciprocal-slopes}.
Write a vector in
$\HF(\beta_2,\beta_0)\otimes V_0$ as $(X_{j,v})$, where
$j\in\Z/(4n)$ and $0\le v\le n$. The target of its ordinary
contraction has coordinates $(s,u)$, where
$s\in\Z/(4n+4)$ and $0\le u<n$. The nonzero contributions are
\[
 \begin{array}{c|c|c|c}
 i&j&s&\text{entry in row }(s,u)\\\hline
 2&0\le j\le4n&j+2&X_{j,u+1}\\
 4&2n\le j\le6n&j+4&X_{j,u}.
 \end{array}
\]
All subscripts are reduced in their indicated cyclic index sets.
Therefore $NX=0$ is equivalent to
\begin{align*}
	&X_{0,u}=X_{1,u}=X_{4n-1,u}=0,
	&&&&X_{2n-1,u+1}=X_{2n,u+1}=X_{2n+1,u+1}=0,\\
	&X_{j,u}+X_{j-2,u+1}=0\qquad (2\le j\le2n),
	&&&&X_{j,u+1}+X_{j-2,u}=0\qquad (2n+2\le j\le4n),
\end{align*}
for $0\le u<n$. The odd-indexed coordinates vanish. On the even
indices the equations propagate the single value $X_{0,n}$,
first from $(0,n)$ to $(2n,0)$ and then back to $(0,n)$.
Thus $\ker N=\FF\langle k\rangle$, where
\[
 k_{j,v}=\begin{cases}
 1,&j=2a,\ v=|n-a|,\quad0\le a<2n,\\
 0,&\text{otherwise}.
 \end{cases}
\]
Both the source and the target of $N$ have dimension $4n(n+1)$.
The left kernel is therefore also one-dimensional. Its nonzero
vector $l$ is supported on
\[
 (s,u)=(2a,n-a)\quad(1\le a\le n),\qquad
 (s,u)=(2a,a-n-2)\quad(n+2\le a\le2n+1).
\]
Indeed, the sum of these rows contains each nonzero coordinate
of $k$ twice and no other coordinates, so $lN=0$.

For the marked contraction, place the auxiliary point just below
height zero on the lift $-x+2ny=-1/2$ of $\beta_2$. Only even $j$
can contribute to $l\dot Nk$. Translating the lift
$-x+2ny=j-1/2$ horizontally by the even integer $j$ identifies it
with this chosen lift. The two vertex heights on it are
$j/(2n)$ and $(i+j)/(2n+2)$, and its period is two. Its marked
weight is consequently
\[
 \left\lfloor\frac{i+j}{4n+4}\right\rfloor
       -\left\lfloor\frac{j}{4n}\right\rfloor\pmod2.
\]
For $i=4$ this is zero for every relevant even $j$. For $i=2$ it
is zero except at $j=4n$, where it is one. That triangle has
source coordinate $(0,n)$ and target coordinate $(4n+2,n-1)$,
both in the displayed supports. Hence
\[
 l\dot Nk=1.
\]
Proposition~\ref{prop:completion} gives an exact triangle over $\FF$ of
coefficient dimensions $(n+1,n,1)$.

For the coloring $a+b\bmod2$, the Alexander degrees of the four
Hopf corners $x_0^0,x_0^1,x_0^2,x_0^3$ are $-1,0,-1,-2$,
respectively (use~\cite[Theorem~2.6]{ES26}
after $(p,q)\mapsto(p+q,q)$). In particular $x_0^2,x_0^4$ have
equal degrees. Place $V_0,V_1$ in single degrees, with the shift
making $f_0$ homogeneous. Both contractions are homogeneous and
$l\dot Nk=1$ gives matching kernel and cokernel degrees. Apply the local completion in Proposition~\ref{prop:completion}
with homogeneous bases in \eqref{eq:canonicalBC} (the first part
of the proof of Proposition~\ref{prop:bigraded-transfer}), and tensor by
$\K_{(0,0)}\oplus\K_{(1,1)}$, shifting the original target line to
zero, to obtain dimensions $(q+2,q,2)$ and the required bidegrees.

\section{Homogeneous coefficient matrices}\label{app:full-alexander}

The following graded version of Theorem~\ref{thm:local} supplies the
local triangles of Theorem~\ref{thm:bigraded}.

\begin{thm}[Graded Pillowcase Triangles]\label{thm:bigraded-local}
Let $p,q\in\Z_{>0}$ be relatively prime, and set
\[
 \beta_0=\beta_\infty,\quad \beta_1=\beta_{1/2},\quad
 \beta_2=\beta_{-p/q},\quad g=\gcd(q,2),\quad
 \kappa=4p^2-4pq-2q^2+4.
\]
For every admissibility witness $\lambda$, the following are equivalent:
\begin{enumerate}[label=\textup{(\roman*)}]
\item $\kappa\leq2g^2$.
\item Over some finite extension $\K/\FF$, there exist nonzero
finite-dimensional bigraded spaces $V_i$ and a local exact triangle
\[
 \beta_0\otimes V_0\xrightarrow{f_0}\beta_1\otimes V_1
 \xrightarrow{f_1}\beta_2\otimes V_2
 \xrightarrow{f_2}(\beta_0\otimes V_0)[1]
\]
in the $(M,A)$ grading determined by $\lambda$.
\end{enumerate}
When these conditions hold, the spaces may be chosen with
\[
 (\dim_\K V_0,\dim_\K V_1,\dim_\K V_2)=(q+2p,q,2),\qquad
 V_2=\K_{(0,0)}\oplus\K_{(1,1)}.
\]
With compatible origins, each coefficient vector of Alexander
degree $a$ has Maslov degree $a$. Thus $\delta=0$ on every $V_i$.
The unshifted arrow degrees are
\[
 \deg f_0=\deg f_1=(0,0),\qquad \deg f_2=(-1,0).
\]
The maps are of the form $f_i=\sum_jx_i^j\otimes A_i^j$, with
\[
 (A_i^j)_{wv}\ne0\quad\Longrightarrow\quad
 A(w)-A(v)=-A(x_i^j).
\]
The field, graded coefficient spaces, matrices and cone equivalence
may be chosen using only $(p,q,\lambda)$.
\end{thm}

Starting with the graded reciprocal triangles, we establish the
homogeneous exact-locus estimate of Lemma~\ref{lem:graded-exact-locus}
and the compatible choices in Lemmas~\ref{lem:graded-compatible-interior}
and~\ref{lem:graded-endpoint}. The assembly in
Appendix~\ref{app:graded-assembly} then reaches the full numerical range.

\subsection{The homogeneous exact locus}
\label{app:graded-determinant}
Fix the bigraded first coefficient spaces $V_0,V_1$ and the witness.
In the notation of Proposition~\ref{prop:completion}, denote by
$\mathcal A_{\rm hom}$ the affine space of quadruples $A^j$ satisfying
\eqref{eq:separate-gradings}. The blocks of $N(A)$ and $\dot N(A)$
are indexed by Alexander degree. We work over an algebraic closure
of $\FF$ when taking dimensions of algebraic loci.

\begin{lemma}\label{lem:graded-exact-locus}
Suppose that an exact homogeneous tuple $A_*$ has third coefficient
space of dimension two supported in two consecutive Alexander
degrees. The space $\mathcal A_{\rm hom}$ contains an irreducible
subvariety of codimension at most two, with a nonempty open subset
of exact homogeneous tuples of these same coefficient gradings.
\end{lemma}
\begin{proof}
At $A_*$, the converse in Proposition~\ref{prop:completion}
applies since $\rank N=2q(q+2p)-2>0$. The kernel has the two
Alexander degrees of $V_2$, with multiplicity one, and $[\dot N]$
identifies it with the cokernel in these degrees.
Thus every Alexander block of $N$ is square; all but two are
invertible. In the two blocks with corank one, fix nonzero minors
of size one less than the block size. Restrict to the open set
where these minors and the determinants of all other blocks are
nonzero. On this set the required kernel dimensions are equivalent
to the vanishing of the determinants of the two exceptional blocks.
Stacked injectivity, joint-image surjectivity and the invertibility
of the induced marked map are open conditions on this locus. They
hold at $A_*$. The height bound for two equations in the affine
space $\mathcal A_{\rm hom}$ gives the asserted codimension;
Proposition~\ref{prop:completion} gives the homogeneous triangles.
\end{proof}

The following improvement will be needed only for two reciprocal
slopes. Its proof uses the triangle intervals directly, without
any deformation statement about local systems on a cone.

\begin{lemma}\label{lem:graded-small-loci}
For $(p,q)=(1,2)$ or $(1,3)$, with the witness
$\lambda(p,q)=p$, the conclusion of
Lemma~\ref{lem:graded-exact-locus} holds with codimension at most one,
for the coefficient gradings of Appendix~\ref{app:graded-reciprocal}.
\end{lemma}
\begin{proof}
Use the uncentered Alexander degrees $-2,\ldots,q-1$ on $V_0$ and
$0,\ldots,q-1$ on $V_1$. With the labels $i=1,2,3,4$ (where $4$
represents $0$), write $m_{iu}$ for the entry of $A^i$ from degree
$u-d_2(i)$ to degree $u$. These are all the allowed entries.
For the ordinary contraction against $\beta_2$, a row $(s,u)$
and a column $(j,t)$ have common degree
\[
 \nu=u+2-d_{q+2}(s)=t+2-d_q(j).
\]
By \eqref{eq:seed-row-intervals-new}, the entry of the block $N_\nu$
is the sum of $m_{iu}$ over
\[
 i\in\{1,2,3,4\},\quad j'\in I_i,\quad
 j'\equiv j\pmod{2q},\quad
 s\equiv(-1)^i(i+j')\pmod{2(q+2)},\quad t=u-d_2(i).
\]
All sums are in characteristic two. For the determinant calculation write the two subscripts of
$m_{iu}$ without a comma, and set
\begin{align*}
 P={}&m_{10}m_{31}+m_{11}m_{30},\\
 Q={}&m_{10}m_{12}m_{31}+m_{10}m_{22}m_{41}
       +m_{11}m_{30}m_{32}\\
    &+m_{12}m_{21}m_{40}+m_{21}m_{32}m_{40}
       +m_{22}m_{30}m_{41}.
\end{align*}
Expansion in increasing order of the integer labels $s,u$ and $j,t$
gives the following table (a dash indicates an absent block):
{\footnotesize{
\begin{center}
	\begin{tabular}{l|l|l|l|l|l|l|l|l}
		$\nu$&$-3$&$-2$&$-1$&$0$&$1$&$2$&$3$&$4$\\\hline
		$q=2$&--&$m_{20}$&$m_{20}^2m_{21}$&$m_{20}m_{21}P$&$m_{40}m_{41}P$&$m_{40}m_{41}^2$&$m_{41}$&--\\ \hline
		$q=3$&$m_{20}$&$m_{20}^2m_{21}$&$m_{20}^2m_{21}^2m_{22}$&
		$m_{20}m_{21}m_{22}Q$&
		$m_{40}m_{41}m_{42}Q$&
		$m_{40}m_{41}^2m_{42}^2$&
		$m_{41}m_{42}^2$&
		$m_{42}$
	\end{tabular}
\end{center}}}
In particular the two central determinants have the same residual
factor, $P$ or $Q$. For example, when $q=2$ their matrices are
\[
 \begin{pmatrix}
 m_{20}&0&m_{40}&m_{30}\\0&m_{21}&m_{31}&0\\
 0&0&m_{11}&m_{21}\\m_{20}&m_{10}&m_{40}&0
 \end{pmatrix},\qquad
 \begin{pmatrix}
 m_{30}&m_{40}&0&0\\m_{21}&0&m_{41}&m_{31}\\
 m_{21}&m_{11}&m_{41}&0\\m_{10}&0&0&m_{40}
 \end{pmatrix}.
\]
The reciprocal Cauchy construction gives an exact tuple for which
the two central blocks have corank one and all remaining blocks are
invertible. The monomial factors in the central determinants are
then nonzero. On the corresponding open rank chart, both corank
conditions are imposed by the single equation $P=0$ or $Q=0$.
The marked and coefficient-rank conditions are open there as in
Lemma~\ref{lem:graded-exact-locus}. This proves the improvement.
\end{proof}

\subsection{Alexander polynomials of the coefficient spaces}
\label{app:graded-incidence-profiles}

Throughout this subsection the witness is $\lambda(p,q)=p$.
Thus the numerators under consideration are odd. We use the
Alexander grading of the four-pointed pillowcase, including its
four markings. If $W$ is a finite-dimensional Alexander-graded
space, write
\[
 P_W(x)=\sum_d\dim_\K W_d\,x^{2d}.
\]
Half-integral origins are convenient here; the factor $2$ in the
exponent keeps the polynomials integral. A common monomial shift
will not affect any of the arguments below. For Laurent polynomials,
$P\le Q$ will mean that $Q-P$ has nonnegative coefficients. Set
\begin{displaymath}
 [n]=x^{n-1}+x^{n-3}+\cdots+x^{1-n},\qquad
 z=[2]=x+x^{-1},\qquad h=z^2,\qquad
 \sigma=x^2+x^{-2}.
\end{displaymath}
We set $[0]=0$, so that $h=\sigma+2$ and $[3]=\sigma+1$.
The elementary identities used below are
\begin{equation}\label{eq:graded-incidence-quantum-identities}
 [n+1]+[n-1]=z[n],\qquad
 [n]^2-[n-1][n+1]=1.
\end{equation}
In particular,
\[
 \frac{[2k]}z=x^{2k-2}+x^{2k-6}+\cdots+x^{2-2k}
 \quad(k\ge1)
\]
has nonnegative coefficients.

For coherent origins, use an integral translation of the planar
cover interchanging $\ww,\zz$. It descends to a half-period translation
preserving all straight rational curves and empty polygons. On the
Alexander lift of a curve $\beta$ it acts as $d\mapsto-d+c_\beta$;
center at $c_\beta/2$. Morphism shifts are differences of endpoint
shifts, so polygon degrees remain additive and all pairwise Floer
polynomials are symmetric under $x\mapsto x^{-1}$.

For odd $p>0$ and $q>0$ with $\gcd(p,q)=1$, define
\begin{equation}\label{eq:graded-incidence-walk}
	\begin{split}
 &s_0=0,\qquad
 s_i=\sum_{j=1}^{i}(-1)^{\lfloor jp/q\rfloor}\quad(1\le i<q),\\
 &t_i=2s_i-\min_{0\le j<q}s_j-\max_{0\le j<q}s_j\quad (0\le i<q),\qquad
 S_{p,q}(x)=\sum_{i=0}^{q-1}x^{t_i}.
 \end{split}
\end{equation}
We explain the relation between the walk and the four-pointed
Floer polynomial, including the inverse numerator in the grading
formula of \cite[Theorem~2.6]{ES26}. For the pair with $\beta_\infty$,
that formula gives a cyclic sequence of $2q$ successive Alexander
increments, up to cyclic relabeling and an overall reversal, of the
form $(-1)^{\lfloor jk/q\rfloor}$ with $k$ an inverse of the odd
numerator modulo $2q$. We may interchange the two curves before
computing their centered polynomial. Indeed, if $ap+bq=1$ with
$b$ even, the matrix $\left(\begin{smallmatrix}a&b\\-q&p\end{smallmatrix}\right)$
takes $(p,q)$ to $(1,0)$ and $(1,0)$ to $(a,-q)$, preserving the
witness modulo two. Since $a\equiv p^{-1}\pmod{2q}$, applying the
pair grading formula in this chart, and using Floer duality, gives
the increments with numerator $p$ up to sign and cyclic shift.

Put $\epsilon_j=(-1)^{\lfloor jp/q\rfloor}$. Primitiveness and oddness
of $p$ imply $\epsilon_{q-j}=\epsilon_j$ for $0<j<q$ and
$\epsilon_{q+j}=-\epsilon_j$. Starting the cyclic walk with
$\epsilon_1,\ldots,\epsilon_{q-1}$, the first $q$ heights are
$s_i$ for $0\le i<q$. The next $q$ are $s_{q-1}-1-s_i$,
which have the same multiset as $s_i-1$ because
$s_{q-1-i}=s_{q-1}-s_i$. Centering the combined walk therefore
multiplies $S_{p,q}$ by $z=x+x^{-1}$. The sign of the numerator
has no effect on the centered polynomial. Straightening the pair
$(\beta_{1/2},\beta_{-p/q})$ replaces $q$ by $q+2p$.
Thus
\begin{align*}
 P_{\HF(\beta_\infty,\beta_{-p/q})}&=zS_{p,q},&
 P_{\HF(\beta_{1/2},\beta_{-p/q})}&=zS_{p,q+2p}.
 \label{eq:graded-incidence-pair-polynomials}
\end{align*}
Reversing either ordered pair dualizes the Alexander grading and
therefore leaves its centered polynomial unchanged. We write
\begin{equation}\label{eq:graded-incidence-profile}
 X_{p/q}=(a,b)=(S_{p,q+2p},S_{p,q}).
\end{equation}
These are the prescribed coefficient polynomials for $V_0,V_1$;
we use $z$ for $V_2$. The reciprocal seeds and the graded fan
identity below produce precisely these profiles at each assembly step. The grading convention centers the four
Hopf generators at $-1,0,0,1$. It is obtained from their earlier
labels $0,-1,-2,-1$ by shifting one reference curve and the
corresponding coefficient space once.

\begin{lemma}\label{lem:graded-incidence-profile-identities}
Let $p,q\in\Z_{>0}$ satisfy $p\leq q$, $\gcd(p,q)=1$ and $p$ odd.
In $\Lambda=\Z[x,x^{-1}]$ the polynomials of
\eqref{eq:graded-incidence-walk} satisfy
\begin{equation}\label{eq:graded-incidence-bezout}
 (S_{p,q},S_{p,q+p})=\Lambda,\qquad
 S_{p,q+2p}+S_{p,q}=zS_{p,q+p}.
\end{equation}
Here $(a,b)$ denotes the ideal generated by $a,b$ when used as
an ideal of $\Lambda$. For $X_{p/q}=(a,b)$, in this sense,
\begin{equation}\label{eq:graded-incidence-profile-ideal}
 (a,b)=\begin{cases}\Lambda,&q\text{ odd},\\z\Lambda,&q\text{ even}.
 \end{cases}
\end{equation}
If $p',q'>0$ also satisfy $p'\leq q'$, $\gcd(p',q')=1$, $p'$ odd
and $|pq'-p'q|=1$, then, for $X_{p'/q'}=(d,e)$,
\begin{equation}\label{eq:graded-incidence-farey-determinant}
 ae-bd=\pm z.
\end{equation}
\end{lemma}

\begin{proof}
Use the total-degree Euler pairing while keeping the Alexander
variable:
\[
 e_{\alpha,\beta}(x)=
 \sum_{\delta,A}(-1)^\delta x^{2A}
       \dim_\K\HF^{\delta,A}(\alpha,\beta).
\]
Relative shifts are fixed before forming this expression.
For curves of half-intersection one, the two generators have the
same total degree and Alexander degrees $\pm\tfrac12$; hence their
contribution is $z$, up to one overall sign.

Take the two reference curves $\beta_\infty,\beta_{1/1}$, with
Euler pairings $z,-z$ in the two orders and zero self-pairings.
Record the two Euler coordinates of a curve $\beta$ by
\[
 \left(z^{-1}e_{\beta_\infty,\beta},
       z^{-1}e_{\beta_{1/1},\beta}\right).
\]
Evaluation and its inverse show directly that twisting about these
reference curves acts on the coordinates by the elementary matrices
\[
 \begin{pmatrix}1&0\\z&1\end{pmatrix},\qquad
 \begin{pmatrix}1&-z\\0&1\end{pmatrix},
\]
and their inverses. An overall grading shift multiplies a coordinate
pair by a common Laurent unit. Both displayed matrices have
determinant one over $\Lambda$.

On primitive slope vectors, considered up to sign, these two twists
generate $\Gamma(2)/\{\pm I\}$: in the integral basis
$(1,0),(1,1)$ they are the two elementary matrices with
off-diagonal entries $\pm2$, which generate $\Gamma(2)$ after
adjoining the central matrix $-I$. The central sign changes Euler
coordinates only by units. The two orbits of
primitive vectors with odd first coordinate are represented by
$(1,0)$ and $(1,1)$, according as the second coordinate is even
or odd. This also follows from the Euclidean algorithm with even
subtractions. The initial Euler coordinate pairs are $(0,-1)$ and
$(1,0)$. Their images are therefore unimodular over $\Lambda$.
For $\beta_{-p/q}$ these coordinates are, up to their grading
units and signs, $S_{p,q}$ and $S_{p,q+p}$. This proves the first
identity in \eqref{eq:graded-incidence-bezout}.

The graded coevaluation boundary triangle on
$(\beta_\infty,\beta_{1/1},\beta_{1/2})$ has coefficient
polynomials $1,z,1$. Pair it with $\beta_{-p/q}$.
The dimensions add in the resulting long exact sequence, so the
sequence is short exact in its nonzero total degree. Its Alexander
polynomials give the second identity in
\eqref{eq:graded-incidence-bezout}. The coherent centering above
removes the remaining common monomial.
It follows from the Bezout identity that $(a,b)=(b,z)$.
Modulo $z$, one has $x^2=-1$. Since $s_i\equiv i\pmod2$,
\eqref{eq:graded-incidence-walk} shows that $b$ is zero modulo
$z$ for even $q$, and a monomial unit modulo $z$ for odd $q$.
This proves \eqref{eq:graded-incidence-profile-ideal}.

Finally, order a compatible Farey pair with its even-denominator
endpoint first, and choose signs of its primitive vectors so that
their determinant is one. Its two columns reduce modulo two to
$(1,0),(1,1)$. Multiplying their matrix by the inverse of the
reference-basis matrix therefore gives an element of $\Gamma(2)$.
The pair is thus the simultaneous image of the two reference
curves under one word in the twists above, up to the central sign.
Its two Euler coordinate columns are obtained simultaneously by
the displayed determinant-one matrices, with possible common
grading units on individual columns. Here one uses the graded
evaluation twist about a curve of zero winding in each grading.
Each such twist has a graded lift, and its inverse has the inverse
lift. Thus any other choice of grading on its image of a curve
differs by an overall degree shift, giving one Laurent unit for
the entire coordinate column, not independent units for its two
entries. Their determinant is a
Laurent unit. On the negative-slope interval the fixed signs of
the two reference pairings identify these centered columns with
$(S_{p,q},S_{p,q+p})$, up to a common unit on each column.
Replacing the second coordinate by
$S_{p,q+2p}=zS_{p,q+p}-S_{p,q}$, and putting it first as in
\eqref{eq:graded-incidence-profile}, multiplies the determinant
by $-z$. This proves \eqref{eq:graded-incidence-farey-determinant}
up to a monomial. Both sides are centered and symmetric, so the
monomial is one.
\end{proof}

\subsection{The graded evaluation ladder}
\label{app:graded-incidence-fans}

Let $u,v$ denote primitive vectors representing positive fractions
in $(0,1]$, with odd numerators and $|\det(u,v)|=1$.
The associated pillowcase curves have slopes $-u,-v$.
For $j\ge0$ set $w_j=(j+1)u+jv$ in primitive-vector notation.
When used as a slope, $w_j$ denotes the quotient of its coordinates;
thus $\beta_{-w_j}$ has the corresponding negative rational slope.
The boundary construction used in Appendix~\ref{app:assembly}
has an explicit Alexander grading. Give its two coefficient spaces
bases
\[
 E_j=\langle e_0,\ldots,e_j\rangle,\qquad
 F_j=\langle f_0,\ldots,f_{j-1}\rangle,
 \qquad
 A(e_k)=\frac j2-k,\qquad
 A(f_k)=\frac{j-1}{2}-k.
\]
The two ladder maps are
\begin{displaymath}
 L(e_k)=\begin{cases}f_k&k<j,\\0&k=j,\end{cases}
 \qquad
 R(e_k)=\begin{cases}0&k=0,\\f_{k-1}&k>0.\end{cases}
\end{displaymath}
Their degrees are $-\tfrac12$ and $\tfrac12$. If $u>v$, use
these coefficients in the map
\[
 \beta_{-u}\otimes E_j\longrightarrow\beta_{-v}\otimes F_j.
\]
If $u<v$, reverse the direction and use the injection ladder
\begin{displaymath}
 \beta_{-v}\otimes F_j\longrightarrow\beta_{-u}\otimes E_j,
 \qquad
 \widehat L(f_k)=e_k,\qquad
 \widehat R(f_k)=e_{k+1}.
\end{displaymath}

The injection degrees are $\tfrac12,-\tfrac12$. Under
$e_k^*\leftrightarrow e_{j-k}$ and $f_k^*\leftrightarrow f_{j-1-k}$,
the transposes of $L,R$ are $\widehat R,\widehat L$. Pair each
coefficient map with the intersection generator of opposite Alexander
degree. 
For $j=0$ the assertion is $w_0=u$. For $j\ge1$,
the map $(L,R):E_j\to F_j\oplus F_j$ is injective. In its cokernel the relations are
\[
 (f_0,0)=0,\qquad (f_k,f_{k-1})=0\quad(1\le k<j),
 \qquad(0,f_{j-1})=0.
\]
Use the $j-1$ classes $(f_{k+1},0)$, $0\le k<j-1$, as basis.
The quotient maps of the two copies of $F_j$ are the projections
with one end vector zero, in the opposite order from the original
pair of projections. The degrees are those of the shorter ladder:
with the two shifts from the evaluation generators included,
the displayed relations are homogeneous and the new basis has
consecutive degrees centered at zero. The dual computation is the
corresponding inclusion ladder. Iterating the reversible evaluation
quotient of Proposition~\ref{prop:numerical} therefore reduces to
the evaluation triangle with $j=1$. Indeed, let $P=(-p_u,q_u)$,
$Q=(-p_v,q_v)$ be the signed vectors of the two curves when $u>v$;
then $\det(P,Q)=-1$. Under the evaluation quotient the new ordered
reference pair is $(Q+2P,-P)$, again of determinant $-1$. The
vector of the third curve satisfies
\[
 (j+1)P+jQ=j(Q+2P)+(j-1)(-P).
\]
After rotation the two quotient maps are the projections of the
shorter ladder. At $j=1$ the evaluation cone has vector $Q+2P$.
Reversing the quotient steps therefore gives the stated boundary
triangle with middle curve $\beta_{-w_j}$ and a single coefficient
line. The reverse order follows by duality.

Basis reversal interchanges the arrows and negates degrees, and,
together with the color-interchanging half-translation, fixes the
construction. The line therefore has centered degree zero and the
coefficient polynomials are $[j+1],[j],1$.

Pair this boundary triangle with either fixed reference curve
$\beta_\infty$ or $\beta_{1/2}$. All slopes $-u,-v,-w_j$
are negative, and determinant linearity gives
\[
 \dim\HF(\beta_i,\beta_{-w_j})
 =(j+1)\dim\HF(\beta_i,\beta_{-u})
       +j\dim\HF(\beta_i,\beta_{-v}).
\]
The remaining map in the long exact sequence has rank zero.
Taking the Alexander polynomials of the resulting short exact
sequence and canceling their common factor $z$ gives
\begin{equation}\label{eq:graded-incidence-fan}
 X_{w_j}=[j+1]X_u+[j]X_v.
\end{equation}
For reciprocal slopes $X_{1/n}=([n+2],[n])$.
The same addition of coefficient polynomials occurs in homogeneous
block assembly, so the prescribed profiles are preserved whenever
its two endpoint triangles have those profiles. Formula
\eqref{eq:graded-incidence-fan} also proves positivity of all
profiles used below, including their quotient by $z$ at an even
denominator, through the explicit formulas that follow.

Every compatible Farey edge in $(0,1]$ is obtained by these fan
subdivisions. Indeed, a reduced fraction strictly between Farey
neighbors of denominators $q,q'$ has denominator at least $q+q'$,
by expressing its vector in their unimodular basis with positive
integer coordinates. No reciprocal $1/k$ can lie strictly inside the
edge: its lower endpoint $p/q<1/k$ would give $k<q/p\leq q$.
Thus the edge lies in a reciprocal sector $[1/(k+1),1/k]$.

In the enclosing Farey basis write the two endpoints as
$(r,s),(r',s')\in\Z_{\ge0}^2$, with determinant $\pm1$ and odd sums.
Unless this is the basis edge, they cannot lie on opposite sides of
$r=s$: writing $r=s+d$, $s'=r'+d'$ in that case gives determinant
$sd'+dr'+dd'>1$. Exchange basis endpoints if needed, so that
$d=r-s,d'=r'-s'>0$ are odd. The fractions $s/d,s'/d'$ are Farey
neighbors and cannot strictly straddle an integer. Choose $j$ so
both belong to $[j,j+1]$; in the consecutive fan basis $(w_j,w_{j+1})$
their coordinates are
\[
 b=s-jd,\quad a=d-b,\qquad b'=s'-jd',\quad a'=d'-b'.
\]
They are nonnegative, with odd sums and determinant $\pm1$. The
total coordinate sum strictly decreases to $d+d'$ unless the target
was the basis edge, proving termination.

For use in the polynomial estimates, write the full profile of the
even-denominator endpoint as $zU$ and that of the odd-denominator
endpoint as $V$. The two entries of $U$ are nonnegative Laurent
polynomials and form a unimodular pair by
Lemma~\ref{lem:graded-incidence-profile-identities}.
For a consecutive fan pair, its primitive even and full odd profiles
have the form
\begin{equation}\label{eq:graded-incidence-fan-table-form}
 U'=aU+bV,\qquad V'=hcU+dV.
\end{equation}
All four parity and order possibilities are listed here:
\begin{equation}\label{eq:graded-incidence-fan-table}
\begin{array}{c|c|c|c|c|c}
 (X_u,X_v)&j&a&b&c&d\\\hline
 (zU,V)&2k&[2k+1]&[2k]/z&[2k+2]/z&[2k+1]\\
 (zU,V)&2k+1&[2k+3]&[2k+2]/z&[2k+2]/z&[2k+1]\\
 (V,zU)&2k&[2k+1]&[2k+2]/z&[2k]/z&[2k+1]\\
 (V,zU)&2k+1&[2k+1]&[2k+2]/z&[2k+2]/z&[2k+3]
\end{array}
\end{equation}
All entries are nonnegative, $a,d$ are odd quantum integers, and
\begin{equation}\label{eq:graded-incidence-fan-cassini}
 ad-hbc=(-1)^j,
 \qquad a^2-1=hb(a-b),
 \qquad d^2-1=hc(d-c).
\end{equation}
The polynomials $a-b,d-c$ are nonnegative as well. These formulas
follow immediately from \eqref{eq:graded-incidence-quantum-identities}.

\subsection{Euler estimates for neighboring slopes}
\label{app:graded-incidence-euler}

For a Laurent polynomial write $a^*(x)=a(x^{-1})$.
For arbitrary polynomial pairs $X=(a,b)$ and $Y=(d,e)$ define
\begin{equation}\label{eq:graded-incidence-euler}
 \chi(X,Y)=a^*d+b^*e-ha^*e,
 \qquad
 \langle X,Y\rangle=[x^0]\chi(X,Y).
\end{equation}
The star is needed when a profile has been shifted. For centered
profiles it may be omitted. The coefficient at $x^{2\ell}$ is
the number of degree-$\ell$ entries in a compatible pair
$(h_0,h_1)$ minus the number of its degree-$\ell$ equations.
There are four arrows, with degrees $-1,0,0,1$, which explains
the factor $h$.

\begin{lemma}\label{lem:graded-incidence-euler-bounds}
Let $u=p/q$, $v=p'/q'\in(0,1]$ be reduced fractions with odd
numerators and $|pq'-p'q|=1$. Order the endpoints so that $q$ is
even and $q'$ odd, and write $X_u=zU$, $X_v=V$. Then the following
inequalities in $\Z[x,x^{-1}]$ hold coefficientwise:
\begin{equation}\label{eq:graded-incidence-self-bounds}
 \chi(U,U)\le1-2\sigma,\qquad
 \chi(V,V)\le-\sigma,\qquad
 \chi(U,V)+\chi(V,U)\le0.
\end{equation}
If $u,v\ne1$, then
\begin{equation}\label{eq:graded-incidence-cross-bounds}
 \chi(U,V)\le-[3],\qquad \chi(V,U)\le-[3].
\end{equation}
Moreover,
\begin{align}
 [x^2]\chi(U,U)&\le-4 &&\text{if }u\ne1/2,\label{eq:strong-self-bound}\\
 [x^0]\chi(U,V)+[x^2]\chi(U,V)&\le-4,\nonumber\\
 [x^0]\chi(V,U)+[x^2]\chi(V,U)&\le-4
 &&\text{if }u,v\ne1,\ \{u,v\}\ne\{\tfrac12,\tfrac13\}.\label{eq:strong-cross-bound}
\end{align}
\end{lemma}

\begin{proof}
For the reciprocal profile $X_{1/n}=([n+2],[n])$, the
quantum-integer identities give
\[
 \chi(X_{1/n},X_{1/n})=h-2[n][n+2].
\]
If $n$ is even, divide by $h$. The nonnegative polynomial
$([n]/z)([n+2]/z)$ has coefficients at $x^{\pm2}$ at least one,
so the result is at most $1-2\sigma$. If $n$ is odd, the product
identity
\[
 [n][n+2]=[2n+1]+[2n-1]+\cdots+[3]
\]
gives the bound $-\sigma$.

For a reciprocal edge with denominators $m+1,m$, divide the
cross Euler polynomial by $z$ to use the primitive even profile.
The larger of the two directed polynomials is
\begin{equation}\label{eq:graded-incidence-reciprocal-cross}
 [3]-2\frac{[m+3][m]}z;
\end{equation}
the other is this polynomial minus $h$.
Indeed, the quantum product formula gives
\[
 [m+3][m+2]+[m+1][m]
 -(h-2)[m+3][m]=[4]+[2]=z[3].
\]
For $m\ge2$, the quotient in
\eqref{eq:graded-incidence-reciprocal-cross} contains $[3]$
coefficientwise. One factor is an odd quantum integer and the
other is an even quantum integer divided by $z$; their explicit
supports give a coefficient at least one at $x^0,x^2,x^{-2}$.
Thus both directed cross polynomials are at most $-[3]$.
For the remaining initial edge $(1/2,1)$ they are
$1-\sigma$ and $-1-2\sigma$, whose sum is $-3\sigma$.

Set $E=\chi(U,U)$, $F=\chi(V,V)$ and
$G=\chi(U,V)+\chi(V,U)$. The self-bounds imply $hE\le0$, since
\begin{displaymath}
 h(1-2\sigma)=-2[5]-\sigma\le0.
\end{displaymath}
For every row of \eqref{eq:graded-incidence-fan-table},
bilinearity and \eqref{eq:graded-incidence-fan-cassini} give
\begin{align*}
 \chi(U',U')
 &=E+hb(a-b)E+abG+b^2F\le E,\\
 \chi(V',V')
 &=F+h^2c^2E+hcdG+hc(d-c)F\le F,\\
 \chi(U',V')+\chi(V',U')
 &=2ahcE+(ad+bhc)G+2bdF\le0.
\end{align*}
This proves \eqref{eq:graded-incidence-self-bounds} throughout
the Farey subdivision. In particular,
\begin{displaymath}
 [x^{2}]\chi(U,U)=[x^{-2}]\chi(U,U)\le-2.
\end{displaymath}

Once the stronger cross bounds hold, they are also preserved:
\[
 \chi(U',V')=ahcE+ad\chi(U,V)+bhc\chi(V,U)+bdF.
\]
All terms are nonpositive. Moreover, $ad\ge1$ coefficientwise,
because $a,d$ are odd quantum integers. The second term supplies
the bound $-[3]$. The reverse expression has
$ad\chi(V,U)$ in its place and gives the other bound.

It remains to check subdivisions leaving the endpoint $1$.
Every compatible Farey neighbor of $1$ in $(0,1)$ is
$(2n-1)/(2n)$ for some $n\ge1$. Its primitive profile $U_n$
and the profile $V$ of $1$ give
\begin{align*}
 \chi(U_n,U_n)&=1-n(n+1)\sigma,&
 \chi(V,V)&=-\sigma,\nonumber\\
 \chi(U_n,V)&=1-n\sigma,&
 \chi(V,U_n)&=-1-(n+1)\sigma.
\end{align*}
These expressions follow directly from
$U_n=(n(x^2+x^{-2})+n-1,n)$ and $V=([3],1)$.
For each new fan pair, its two directed cross Euler polynomials
decrease coefficientwise with $n$. It suffices to use $n=1$.
Writing $\epsilon=ad-hbc\in\{1,-1\}$, substitution into
\eqref{eq:graded-incidence-fan-table-form} gives
\begin{equation}\label{eq:graded-incidence-endpoint-exit}
 \chi(U',V')=
 \epsilon(1+2\sigma)-ac(2[5]+\sigma)-\sigma d(3a+b).
\end{equation}
The reverse polynomial is this expression minus $\epsilon h$.
The new pair retains the endpoint $1$ precisely when $c=0$,
namely the third row of \eqref{eq:graded-incidence-fan-table}
with $k=0$. Otherwise $ac\ge1$: its odd-quantum-integer factor
contains the negatives of the exponents in its nonzero even-quotient
factor, so the constant coefficient is at least one. Also $ad\ge1$.
If $\epsilon=1$, the larger directed polynomial is bounded by
\[
 1+2\sigma-(2[5]+\sigma)-3\sigma
 =1-2[5]-2\sigma\le-[3].
\]
If $\epsilon=-1$, add $h$ to
\eqref{eq:graded-incidence-endpoint-exit}. Using $ac\ge1$ and
$bd\ge0$ gives the same upper bound. Thus every edge leaving the
endpoint branch satisfies \eqref{eq:graded-incidence-cross-bounds}.
The subsequent fan subdivisions preserve it.

We prove the stronger coefficient bounds. For an even reciprocal
endpoint $1/(2k)$, the coefficient of $x^2$ in
$([2k]/z)([2k+2]/z)$ is $k$: each exponent in the first factor
has its complement to $2$ in the second. Hence
$[x^2]E=-2k$. On the endpoint branch the bound follows from
$[x^2]E=-n(n+1)$. For the general fan step, if $b=0$ in
\eqref{eq:graded-incidence-fan-table} then $a=1$ and the even
endpoint is unchanged. If $b\ne0$, the constant coefficients of
$ab$ and $b^2$ are at least one, by their explicit symmetric
supports. In the self-pairing expansion, the term $hb(a-b)E$
is nonpositive. On interior edges $G\le-2[3]$, and on the endpoint
branch $G=-(2n+1)\sigma$. Thus $abG+b^2F$ lowers the coefficient
at $x^2$ by at least three. This proves \eqref{eq:strong-self-bound}
for every even endpoint other than $1/2$.

For the cross estimate, consider a reciprocal edge with smaller
denominator $m\ge3$. When $m=2k\ge4$, the coefficients at $1,x^2$
of $[m+3][m]/z$ are both $k$. When $m=2k+1\ge3$, those
coefficients are $k,k+1$, respectively, by the step-four support
of $[m+3]/z$. In either case their sum is at least three.
Equation~\eqref{eq:graded-incidence-reciprocal-cross} gives
\eqref{eq:strong-cross-bound}; the reverse polynomial is no larger.
Once this bound holds on an interior edge it persists in every
fan step, since all terms in the cross expansion are nonpositive,
and the constant coefficient of $ad$ is at least one. On an edge
leaving the endpoint branch, the stronger bound follows from the
upper bound $1-2[5]-2\sigma$ just obtained for both cross polynomials.

It remains to pass from the edge $\{1/2,1/3\}$ to its interior
subedges. If $c\ne0$, the constant coefficient of $ac$ is at least
one and the term $ahcE\le-ac(2[5]+\sigma)$ supplies the
additional decrease at $1,x^2$. If $c=0$, the only row of
\eqref{eq:graded-incidence-fan-table} with this property has
$k=0$, $a=b=d=1$. The extra term $bdF=F$ is now
$h-2[3][5]$, with coefficients $-4,-5$ at $1,x^2$.
Both cases prove \eqref{eq:strong-cross-bound} on the subedges,
and the persistence argument completes the proof.
\end{proof}

\subsection{Complementary arcs and compatible matrices}
\label{app:graded-incidence-matrices}
For the tuple associated to $-p/q$, let $\alpha_{p/q}$ be a
complementary arc of $\beta_{-p/q}$. Its endpoints have opposite
colors, and $\beta_{-p/q}$ bounds a thin neighborhood of this arc
and its endpoints. Each transverse intersection with a straight
curve gives two boundary intersections with Alexander degrees equal
to the arc degree plus and minus $\tfrac12$, by the punctured bigon.
Hence
\begin{equation}\label{eq:graded-incidence-arc-profiles}
 P_{\HF(\alpha_{p/q},\beta_\infty)}=b,\qquad
 P_{\HF(\alpha_{p/q},\beta_{1/2})}=a,\qquad X_{p/q}=(a,b).
\end{equation}
Use the half-period translation exchanging the arc endpoints to
center these gradings. Any two color-interchanging translations differ
by a color-preserving translation, whose constant shift on a finite
intersection set is zero. Thus both arc polynomials have the same
coherent origins as the curve polynomials.

\begin{lemma}\label{lem:graded-incidence-arc-inequality}
Let $A=(A^j)_{j=1}^4$ be an exact homogeneous first tuple on
$V_0,V_1$ with $(P_{V_0},P_{V_1})=(a,b)$. For homogeneous
subspaces $U_i\subset V_i$ with $A^j(U_0)\subset U_1$ for all $j$,
set $u_i=P_{U_i}$. Then
\begin{displaymath}
 b u_0\le a u_1.
\end{displaymath}
Let $D$ be a second exact homogeneous first tuple of profile $(d,e)$.
If $(h_0,h_1)$ is a homogeneous compatible pair $A\to D$ of degree
$\ell$, define the rank polynomials in the source gradings by
\[
 r=\sum_m\rank(h_0|_{(V_0)_m})x^{2m},\qquad
 s=\sum_m\rank(h_1|_{(V_1)_m})x^{2m}.
\]
Then
\begin{equation}\label{eq:graded-incidence-rank-inequalities}
 br\ge as,\qquad er\le ds.
\end{equation}
All inequalities are coefficientwise.
\end{lemma}

\begin{proof}
Pair the triangle with $\alpha_{p/q}$, disjoint from the third
curve. The resulting isomorphism
\[
 \HF(\alpha_{p/q},\beta_\infty)\otimes V_0
 \longrightarrow\HF(\alpha_{p/q},\beta_{1/2})\otimes V_1
\]
restricts to an injective homogeneous map on the tensor products with
$U_0,U_1$. Equation~\eqref{eq:graded-incidence-arc-profiles} gives
$bu_0\leq au_1$. Apply this to the kernel pair $(a-r,b-s)$:
$b(a-r)\leq a(b-s)$, or $br\geq as$. The image pair in $D$ has
profiles $(x^{2\ell}r,x^{2\ell}s)$ for a pair of degree $\ell$.
Apply the same inequality and cancel the common monomial to obtain
$er\leq ds$.
\end{proof}

\begin{lemma}\label{lem:graded-compatible-interior}
Let $u=p/q$, $v=p'/q'$ be reduced fractions satisfying
\[
 0<u,v<1,\qquad p,p'\text{ odd},\qquad |pq'-p'q|=1.
\]
Suppose their exact triangles have homogeneous first tuples and
coefficient polynomials
\[
 (S_{p,q+2p},S_{p,q},z),\qquad
 (S_{p',q'+2p'},S_{p',q'},z),
\]
respectively. Over a common finite extension of $\FF$, one may choose
exact homogeneous tuples $A,D$ with these profiles satisfying
\[
 D^jh_0=h_1A^j\ (1\leq j\leq4)\ \Longrightarrow\ (h_0,h_1)=(0,0),
\]
and the analogous implication with $A,D$ interchanged. The
implications hold for compatible pairs of arbitrary linear maps,
not only for maps of degree zero.
\end{lemma}

\begin{proof}
Work first over an algebraic closure of $\FF$. Normalize the
profiles as $X=(a,b)$ and $Y=(d,e)$ and order their numerical
ratios increasingly. The opposite direction has no nonzero
compatible pair by \eqref{eq:rank-ratios-new}. Any ungraded
compatible pair in the remaining direction decomposes into
homogeneous compatible pairs: the four matrix equations preserve
its homogeneous degree. It suffices to exclude these, and there
are only finitely many possible degrees because all coefficient
spaces have finite support.

Let $(r_0,s_0)=(r(1),s(1))$ be the numerical ranks of a nonzero
homogeneous pair. Evaluating
\eqref{eq:graded-incidence-rank-inequalities} at one places this
vector between the two numerical endpoint ratios. Exactly one
endpoint has even denominator. Its primitive dimension vector,
obtained by halving its full vector, together with the other
endpoint's full vector forms a unimodular basis of $\Z^2$:
\[
 \left|\det
 \begin{pmatrix}q+2p&q'+2p'\\q&q'\end{pmatrix}\right|=2.
\]
The rank vector is a nonnegative integral combination of those
primitive vectors. A combination using both exceeds the rank
bound at the odd endpoint. The coefficient of the even primitive
vector is at most two, and that of the odd vector at most one.
Thus the only possibilities are a full-source rank, a full-target
rank, or half of the even endpoint's rank.

A full numerical rank fixes every homogeneous rank at that endpoint.
For a half-even rank, the inequality at the even endpoint in
\eqref{eq:graded-incidence-rank-inequalities} is an equality,
since its nonnegative difference has value zero at one.
Write the even profile as $zU=(z a_0,z b_0)$.
In that endpoint's grading, let $(r_e,s_e)=(r,s)$ if it is
the source and $(r_e,s_e)=x^{2\ell}(r,s)$ if it is the target.
Then $b_0r_e=a_0s_e$ and $0\le(r_e,s_e)\le zU$.
The integral Bezout identity for $(a_0,b_0)$ gives
\[
 (r_e,s_e)=f(a_0,b_0),\qquad f\in\Z[x,x^{-1}],\qquad f(1)=1.
\]
The bounds $0\le fU\le zU$ force the support of $f$ to lie in
$[-1,1]$: leading and trailing degrees add under multiplication.
The parity of the full even profile is odd, whereas that of $U$
is even, so only the powers $x^{-1},x$ can occur. Their
coefficients are nonnegative, since the extreme coefficients of
$fU$ are nonnegative. Consequently
\begin{equation}\label{eq:graded-incidence-half-ranks}
 (r_e,s_e)=x^{-1}U\quad\text{or}\quad (r_e,s_e)=xU.
\end{equation}

We estimate the incidence loci for precisely these rank profiles.
Fix a homogeneous rank profile and its degree $\ell$. Shift the target
profile by $x^{-2\ell}$, so that the rank maps have degree zero, and
write $Y$ for this shifted profile during the incidence count. In each
source and target grade, bring $h_0,h_1$ in rank normal form. For an arrow from
a source grade of dimension $a_i$ to a target grade of dimension
$b_j$, the equation $D^jh_0=h_1A^j$ imposes
$s_j a_i+r_i e_j-r_i s_j$ independent scalar conditions; the
three blocks are the matching block and the two off-diagonal zero
blocks. Sum over the four arrows, with multiplicities $1,2,1$
in degrees $-1,0,1$. The parameter spaces of the rank maps have
dimensions $r_i(a_i+d_i-r_i)$ and $s_j(b_j+e_j-s_j)$.
The common nonzero scalar of the pair has no effect on the
existence of a compatible pair. Projectivizing it gives the
codimension lower bound
\begin{equation}\label{eq:graded-incidence-codimension}
 C=1-\langle X,R\rangle-\langle R,Y\rangle
            +\langle R,R\rangle.
\end{equation}
Here $R$ is the rank profile in the now common grading. The target
shift has already been included in $Y$. Formula
\eqref{eq:graded-incidence-euler}, with its star, specifies the
bracket also for these shifted profiles.

For a full-source or full-target rank,
\eqref{eq:graded-incidence-codimension} reduces to
$1-\langle X,Y\rangle$. The maximal centered Alexander degrees
of the first coefficient profiles of neighboring slopes differ by
exactly $\tfrac12$. This holds for reciprocal edges and is preserved
by \eqref{eq:graded-incidence-fan}: if the old maximal degrees
are $g_u,g_v$ with $|g_u-g_v|=\tfrac12$, the maximum for
$w_j$ is
$\max\{g_u+j/2,g_v+(j-1)/2\}=g_u+j/2$ for $j\geq1$.
For $j=0$ it is $g_u$. Consecutive maxima therefore differ by
$\tfrac12$. Centered supports have symmetric extrema; for a
full injection or surjection the smaller support, shifted by
the degree of the map (or its negative), must lie in the larger.
Consequently $|\ell|\leq\tfrac12$. The two endpoint profiles
have opposite exponent parity, so $\ell\in\tfrac12+\Z$ and
$\ell=\pm\tfrac12$.  The full cross Euler polynomial is $z\chi(U,V)$ or
its reverse. By \eqref{eq:graded-incidence-cross-bounds}, its
coefficient at each of $x,x^{-1}$ is at most $-2$. In fact,
\eqref{eq:strong-cross-bound} gives $C\ge5$ except for the edge
$\{1/2,1/3\}$, where $C\ge3$.

For a half-even rank, \eqref{eq:graded-incidence-half-ranks}
splits the even profile into $R+R'$ in the common grading.
According as the even
endpoint is the source or target, formula
\eqref{eq:graded-incidence-codimension} becomes
\[
 C=1-\langle R',R\rangle-\langle R,Y\rangle
 \quad\text{or}\quad
 C=1-\langle X,R\rangle-\langle R,R'\rangle.
\]

The bracket involving $R,R'$ is the coefficient at $x^2$ or
$x^{-2}$ in $\chi(U,U)$. By \eqref{eq:strong-self-bound}, it is at
most $-4$ unless the even endpoint is $1/2$. The other bracket
is nonpositive, by \eqref{eq:graded-incidence-cross-bounds}.
Thus $C\ge5$ if the even endpoint differs from $1/2$.

For the even endpoint $1/2$, we have $U=(\sigma,1)$. Its odd
neighbors in the unit interval are precisely
$(2k+1)/(4k+3)$ and $(2k+1)/(4k+1)$ for $k\ge0$, with the
latter's $k=0$ case being the endpoint $1$. Formula
\eqref{eq:graded-incidence-fan}, applied with $j=1$ and with the
same even endpoint, gives their profiles
\[
 V_-=([5],[3])+khU,\qquad V_+=([3],1)+khU.
\]
For interior neighbors, the first component of $U$ has maximal
exponent $2$ and that of $V$ has maximal exponent $4$. Their
centered supports are even. Containment of the half-even rank
in the odd endpoint's profile therefore forces the other bracket
above to be a coefficient at $1,x^2$ or $x^{-2}$ in one of the two
primitive cross polynomials. Direct substitution yields the
following coefficients at $1,x^2$ (symmetry gives the coefficient
at $x^{-2}$):
\[
\begin{array}{c|cc}
 &\chi(U,V)&\chi(V,U)\\\hline
 V_-&( -3-2k,-2-3k)&(-1-2k,-1-3k)\\
 V_+&( 1-2k,-1-3k)&(-1-2k,-2-3k).
\end{array}
\]
Here adding $khU$ contributes $khE=k(-2[5]-\sigma)$ to
both polynomials. Thus the other bracket is at most $-2$,
except possibly when $V_-$ has $k=0$ or $V_+$ has $k=1$.
In these two cases it is at most $-1$. The self bracket is
$-2$, so $C\ge5$ outside the two exceptional edges and
$C\ge4$ for the half-even ranks on the exceptional edges.

Every compatible pair between exact tuples has one of the finitely
many rank profiles and degrees just considered. The bad incidence
loci have ambient codimension at least five, except that the lower
bounds are three on $\{1/2,1/3\}$ and four on $\{1/2,3/5\}$.
By Lemma~\ref{lem:graded-exact-locus}, the product of two exact
homogeneous families has codimension at most four. On the edge
$\{1/2,1/3\}$, choose the reciprocal families of
Lemma~\ref{lem:graded-small-loci} at both ends, so their product
has codimension at most two. On $\{1/2,3/5\}$ use that lemma at
$1/2$; the product then has codimension at most three. In all cases
the product cannot be contained in the finite union of bad
incidence loci.

Choose a pair in its exact open subset
outside the union. It has no nonzero homogeneous compatible pair,
and hence no nonzero compatible pair at all. The reverse direction
was already excluded by the ratio inequality.
All equations and open conditions are defined over a finite field;
the finitely many entries of the chosen matrices lie in a finite
extension of $\FF$.
\end{proof}

The edges incident to $1$ are supplied by
Lemma~\ref{lem:graded-endpoint}. Together with
Lemma~\ref{lem:graded-compatible-interior}, they give the
homogeneous compatible choices required at every Farey assembly
step.

\subsection{The endpoint in the graded construction}\label{app:graded-endpoint}

The Farey neighbors of $1$ with odd numerator are
$(2n-1)/(2n)$, $n\geq1$.  We give homogeneous first matrices for
these slopes which are compatible with the endpoint choice
\eqref{eq:minus-one-tuple-new} in the sense required for the
assembly in Section~\ref{app:assembly}.

\begin{lemma}\label{lem:graded-endpoint}
For each $n\in\Z_{>0}$, there exist a finite extension $\K/\FF$
and homogeneous first matrices $A^j:\K^{6n-2}\to\K^{2n}$ for
the witness $\lambda(p,q)=p$, completing to an exact triangle for
$(\infty,1/2,-(2n-1)/(2n))$ with
\[
 (\dim V_0,\dim V_1,\dim V_2)=(6n-2,2n,2),\qquad
 V_2=\K_{(0,0)}\oplus\K_{(1,1)}
\]
up to a common bidegree shift, and satisfying
\begin{equation}\label{eq:graded-endpoint-rank}
 \rank(A^1+A^3)=2n.
\end{equation}
The compatible-pair spaces between $A$ and the fixed tuple
\eqref{eq:minus-one-tuple-new} for $-1$ are zero in both directions.
\end{lemma}

\begin{proof}
We first deform the smaller reciprocal construction from
Appendix~\ref{app:graded-reciprocal}.  Let
\[
 P_0=\begin{pmatrix}I_n&0\end{pmatrix},\qquad
 P_1=\begin{pmatrix}0&I_n\end{pmatrix},
 \qquad P_0,P_1:\FF^{n+1}\longrightarrow\FF^n,
\]
and let $E:\FF^{n+1}\to\FF^n$ have its sole nonzero entry in
position $(0,0)$, with indices starting at zero.  For a parameter
$t$ of degree zero, define four $(2n)\times(2n+2)$ matrices over
$\FF[t]$ by
\begin{equation}\label{eq:graded-endpoint-deformation}
 \begin{aligned}
 D^4&=\begin{pmatrix}P_0&0\\0&P_0\end{pmatrix},
 &D^2&=\begin{pmatrix}P_1&0\\0&P_1\end{pmatrix},\\
 D^1&=\begin{pmatrix}0&tE\\0&0\end{pmatrix},
 &D^3&=\begin{pmatrix}0&0\\tE&0\end{pmatrix}.
 \end{aligned}
\end{equation}
For the witness $\lambda(p,q)=p+q$, the coefficient-map degrees
$-A(x_0^j)$ are $(0,1,2,1)$ for $j=1,2,3,4$.  Place the two
source summands in Alexander degrees $0,1$ and the two target
summands in degrees $1,2$, respectively.  Then
\eqref{eq:graded-endpoint-deformation} is homogeneous.  As throughout
the local construction, give each coefficient vector Maslov degree
equal to its Alexander degree, so its total $\delta$ degree is zero.

Write $N$ for the ordinary contraction of the smaller reciprocal
seed with first matrices $P_0,P_1$ at corners $4,2$.  Its source
coordinates are $(j,v)$ with $j\in\Z/(4n)$ and $0\leq v\leq n$;
its target coordinates are $(s,u)$ with $s\in\Z/(4n+4)$ and
$0\leq u<n$.  Appendix~\ref{app:graded-reciprocal} proves that its
kernel is generated by the vector $k$ with
\begin{displaymath}
 k_{2a,|n-a|}=1\quad(0\leq a<2n),
\end{displaymath}
and all other entries zero, and that the marked map from its kernel
to its cokernel is an isomorphism.

Let $N_1,N_3$ be the contractions of the single coefficient entry $E$
at corners $1,3$, respectively.  The contraction of
\eqref{eq:graded-endpoint-deformation} is
\[
 N_t=\begin{pmatrix}N&tN_1\\tN_3&N\end{pmatrix}.
\]
The reciprocal triangle intervals give
\[
 N_1k=e_{2n+3,0},\qquad N_3k=e_{2n+1,0},
\]
where $e_{s,u}$ denotes the target coordinate vector.  In fact, the only
nonzero entry of $k$ with $v=0$ is $k_{2n,0}$; the corresponding
triangles at corners $1,3$ have target labels $2n+3,2n+1$.
Define two further source vectors by
\begin{displaymath}
 (h_+)_{2n+1+2a,a+1}=1,\qquad
 (h_-)_{2a+1,n-a}=1\quad(0\leq a<n),
\end{displaymath}
with all other entries zero.  Substituting in the two row families
for $N$ in Appendix~\ref{app:graded-reciprocal} gives
\[
 Nh_+=e_{2n+3,0},\qquad Nh_-=e_{2n+1,0}.
\]
The interior entries cancel in pairs along each staircase, leaving
only the indicated endpoint.  Both $h_+$ and $h_-$ vanish at $v=0$,
so both $N_1$ and $N_3$ annihilate them.  Consequently
\begin{equation}\label{eq:graded-endpoint-deformed-kernel}
 (k,th_-),\qquad(th_+,k)
 \quad\text{belong to }\ker N_t.
\end{equation}
These two vectors are homogeneous in the consecutive Alexander degrees
of the two kernel lines at $t=0$. They are independent for every $t$:
the support of $k$ has even
$j$, whereas the supports of $h_\pm$ have odd $j$.

At $t=0$, the tuple is the direct sum of two smaller reciprocal
triangles, so $N_0$ has corank two.  A minor of size
$\dim N_0-2$ which is nonzero there remains nonzero away from a finite
set of values of $t$.  Together with
\eqref{eq:graded-endpoint-deformed-kernel}, this gives corank exactly
two on that open set.  The stacked injectivity, image-spanning, and
marked nondegeneracy conditions of Proposition~\ref{prop:completion}
are also open and hold at $t=0$.  Choose a nonzero $t$ satisfying all
of them.  Such a choice exists over a finite extension $\K/\FF$,
since only finitely many nonzero polynomials in one variable must be
avoided.  Proposition~\ref{prop:completion} gives a homogeneous exact
triangle for $(\infty,1/2,-1/(2n))$ with these matrices.

Apply the evaluation quotient from Proposition~\ref{prop:numerical},
followed by the reflection $G(r)=-r-1$ and Floer duality as in
Section~\ref{sec:local-proof}.  This takes the reciprocal slope
$-1/(2n)$ to $-(2n-1)/(2n)$ and the witness $p+q$ to $p$.
The stacked coefficient inclusion is homogeneous, so its quotient
and dual inherit their Alexander gradings.  The construction therefore
preserves the separate gradings.

For clarity, we record the resulting first matrices.  Their source
is the dual of the evaluation quotient, namely the kernel of
\[
 (y^1,y^2,y^3,y^4)\longmapsto
 \sum_{j=1}^4(D^j)^*y^j.
\]
Here each $y^j=(y^{j,0},y^{j,1})$ consists of two vectors in $\K^n$.
The reflected intersection label is $i\mapsto3-i$ modulo four;
hence the new coordinate projections $(A^4,A^1,A^2,A^3)$ are the
old coordinates $(y^3,y^2,y^1,y^4)$.  To check this labeling, the
evaluation twist is represented by
$(x,y)\mapsto(x,y+2x)$, taking the normal vector $(1,2)$ to
$(-3,2)$.  On the vertical lift $x=1/2$, it changes the height index
by $i\mapsto i+2$.  The reflection is represented physically by
$(x,y)\mapsto(-x,-x+y)$.  Applying the half-turn to restore the
vertical lift changes that index to $1-(i+2)=3-i$ modulo four.

The kernel equations are
\begin{equation}\label{eq:graded-endpoint-quotient-equations}
 \begin{aligned}
 y^{4,0}_0&=t y^{3,1}_0,&
 y^{4,0}_j&=y^{2,0}_{j-1}\quad(1\leq j<n),&
 y^{2,0}_{n-1}&=0,\\
 y^{4,1}_0&=t y^{1,0}_0,&
 y^{4,1}_j&=y^{2,1}_{j-1}\quad(1\leq j<n),&
 y^{2,1}_{n-1}&=0.
 \end{aligned}
\end{equation}
Write the free coordinates as
\[
 \xi=(R_0,M_0,L_0,R_1,M_1,L_1),
 \qquad R_a,L_a\in\K^n,\quad M_a\in\K^{n-1}.
\]
Let $C_0,C_1:\K^{n-1}\to\K^n$ be the coordinate inclusions
\[
 C_0=\begin{pmatrix}I_{n-1}\\0\end{pmatrix},\qquad
 C_1=\begin{pmatrix}0\\I_{n-1}\end{pmatrix},
\]
let $e_0\in\K^n$ be the first coordinate vector, and write $R_{a,0}$
and $L_{a,0}$ for first coordinates.  Equations
\eqref{eq:graded-endpoint-quotient-equations} give
\begin{displaymath}
 \begin{aligned}
 A^4(\xi)&=(R_0,R_1),& A^2(\xi)&=(L_0,L_1),\\
 A^1(\xi)&=(C_0M_0,C_0M_1),\qquad
 &A^3(\xi)&=(C_1M_0+tR_{1,0}e_0,
             C_1M_1+tL_{0,0}e_0).
 \end{aligned}
\end{displaymath}
In the notation of these formulas, the target copies have degrees $1,0$;
the source coordinates $R_0,M_0,L_0,R_1,M_1,L_1$ have degrees
$1,0,-1,0,-1,-2$, respectively.  Thus the source multiplicities
in degrees $1,0,-1,-2$ are $n,2n-1,2n-1,n$, and the target
multiplicities in degrees $1,0$ are $n,n$.
Centering gives $(P_{V_0},P_{V_1})=z(n\sigma+n-1,n)
=X_{(2n-1)/(2n)}$. The last equality follows from
\eqref{eq:graded-incidence-fan} with $j=1$, starting at $1/2$
and adding $zX_1$ at each step.

Finally,
\[
 \im(C_0+C_1)=
 \{(z_0,\ldots,z_{n-1})\in\K^n:\textstyle\sum_u z_u=0\}.
\]
The vector $e_0$ complements this hyperplane.  In each output copy,
$A^1+A^3$ therefore has rank $n$: the middle coordinates supply the
hyperplane and an independent free coordinate supplies $t e_0$.
This proves \eqref{eq:graded-endpoint-rank}, including $n=1$.
As in Section~\ref{app:compatible-matrices}, a compatible pair from
this tuple to \eqref{eq:minus-one-tuple-new} is determined by a row
annihilating $A^1+A^3$, so it is zero.  The opposite direction is
excluded by \eqref{eq:rank-ratios-new}, since
$(6n-2)/(2n)<3$.
\end{proof}

\subsection{Completion of the graded construction}\label{app:graded-assembly}

\begin{proof}[Proof of Theorem~\ref{thm:bigraded-local}]
We first work over an algebraic closure of $\FF$; the descent to a
finite extension will be made at the end.  Use the total-degree shifts of Section~\ref{sec:local-proof}
and Appendix~\ref{app:assembly}, for which the coefficient spaces
have $\delta$-degree zero. It suffices to construct the Alexander
grading. Assigning $M=a$ to the coefficient space of Alexander degree
$a$ then gives $M=\delta+A$ on every tensor product.

Suppose first that $0<p\leq q$ and $p$ is odd, and use the witness
$\lambda_0(p,q)=p$.  We construct the first two coefficient spaces with
the centered Alexander polynomials
\begin{equation}\label{eq:graded-assembly-profiles}
 P_{V_0}=S_{p,q+2p},\qquad
 P_{V_1}=S_{p,q},\qquad
 P_{V_2}=z=x+x^{-1},
\end{equation}
using the notation of \eqref{eq:graded-incidence-profile}.  Here $x$
records twice the Alexander degree; the two summands of $V_2$ have
consecutive Alexander degrees.  Translating the grading origins puts
those degrees at $0,1$ if desired.  Evaluation at $x=1$ gives
\[
 (\dim V_0,\dim V_1,\dim V_2)=(q+2p,q,2).
\]

The reciprocal triangles of Appendix~\ref{app:graded-reciprocal}
have centered profiles $[k+2],[k],z$ for $p/q=1/k$. At a Farey
edge $u,v\in(0,1]$ for which the triangles have been constructed,
choose homogeneous tuples $A,D$ as follows. If neither endpoint
is $1$, Lemma~\ref{lem:graded-compatible-interior}, using the exact-locus
estimate of Lemma~\ref{lem:graded-exact-locus}, excludes nonzero
compatible pairs in either direction and in every degree. If an
endpoint is $1$, the other is $(2n-1)/(2n)$;
Lemma~\ref{lem:graded-endpoint} supplies the same conclusion with the
profiles~\eqref{eq:graded-assembly-profiles}.

The block extension argument of Lemma~\ref{lem:block-extension-new}
now applies degree by degree.  More explicitly, the linear map used
there to remove the two point-class components is homogeneous, and
its dual is the compatible-pair map under the graded trace pairing.
Since the latter has zero kernel in every degree, the former is
surjective in every degree.  A homogeneous extension can therefore
be represented by homogeneous block matrices
\begin{equation}\label{eq:graded-assembly-blocks}
 \begin{pmatrix}D^j&Z^j\\0&A^j\end{pmatrix}.
\end{equation}
The point classes have Alexander degree zero, and the quadrilateral
terms in the change of representative preserve Alexander degree.
Thus the matrices $Z^j$ and the accompanying homotopies have the
required degrees.  The same argument applies to any finite direct
sums of shifted copies: every entry of a compatible pair would be
one between the original tuples.

With $w_0=u$, for $j\geq1$ set
\[
 w_j=(j+1)u+jv
\]
in primitive-vector notation.  Use the graded boundary triangle of
Section~\ref{app:assembly}, whose outer coefficient polynomials are
$[j+1]$ and $[j]$ and whose middle curve is $\beta_{-w_j}$ with a
single coefficient line.  The homogeneous evaluation ladder giving these polynomials
is described in Appendix~\ref{app:graded-incidence-fans}.  Tensor that triangle with the
coefficient space of polynomial $z$.  Its two outer terms are then
sums of appropriately shifted copies of the known cones for $u,v$.
Replacing their extension by \eqref{eq:graded-assembly-blocks} gives
an exact fixed-pair triangle for $w_j$.  The new first two
coefficient profiles are
\[
 [j+1]X_u+[j]X_v=X_{w_j}
\]
by \eqref{eq:graded-incidence-fan}, while the third coefficient
space still has polynomial $z$.  This establishes
\eqref{eq:graded-assembly-profiles} at every new vertex, with all
maps and homotopies homogeneous.

The decreasing-coordinate recursion of Appendix~\ref{app:assembly},
with compatible matrices chosen afresh at every Farey edge, now
constructs all primitive fractions $0<p\leq q$ of odd numerator
for the witness $\lambda_0$.

We next establish the other compatible witness in the unit interval.
The graded evaluation factorization at $\beta_\infty$ replaces an
exact triangle on
$(\beta_\infty,\beta_{1/2},\beta_{-p/q})$ by one on
\begin{equation}\label{eq:graded-assembly-quotient}
 (\beta_\infty,\beta_{-p/q},\beta_{-3/2}),
 \qquad\text{with coefficient dimensions }(3q-2p,2,q).
\end{equation}
Indeed, the stacked inclusion
\[
 V_0\longrightarrow\HF(\beta_\infty,\beta_{1/2})\otimes V_1
\]
is homogeneous and injective.  Its graded cokernel is the first
coefficient space in \eqref{eq:graded-assembly-quotient}; evaluation
and its cone equivalence preserve the grading.  The reverse
construction uses the homogeneous coevaluation projection and its
graded kernel, so this operation is reversible with the separate
gradings retained.

For $0<p<q$, apply the reflection $G(r)=-r-1$ and reverse the cyclic
order by graded Floer duality.  The resulting fixed-pair triangle is
\begin{equation}\label{eq:graded-assembly-complement}
 (\beta_\infty,\beta_{1/2},\beta_{-(q-p)/q}),
 \qquad\text{with dimensions }(3q-2p,q,2).
\end{equation}
The coordinate change exchanges the witnesses
$\lambda_0(p,q)=p$ and $\lambda_1(p,q)=p+q$.  The quotient replaces only $V_0$. Duality takes the two
bidegrees of $V_2$ to $(-1,-1),(0,0)$, and a diagonal shift restores
$(0,0),(1,1)$.  If
$\lambda_1$ is admissible, then $p+q$ is odd, and hence $q-p$ is odd.
Apply the already proved $\lambda_0$ case to $(q-p)/q$ and reverse
\eqref{eq:graded-assembly-complement}.  This proves every compatible
witness for $0<p<q$.  The case $p=q$ is $(1,1)$ and has only the
witness $\lambda_0$.

It remains to cover $p>q$ under
\[
 \kappa=4p^2-4pq-2q^2+4\leq2g^2,
 \qquad g=\gcd(q,2).
\]
Except for $(p,q)=(3,2)$, this inequality implies $3q-2p>0$.
To see this, if $p\geq3q/2$, monotonicity in $p$ gives
$\kappa\geq q^2+4$.  For $q\geq3$ this exceeds $2g^2\leq8$;
for $q=1$ the first integer $p>q$ already violates the inequality;
and for $q=2$ only $p=3$ is allowed.

Assume therefore $3q-2p>0$.  Apply to
\eqref{eq:graded-assembly-quotient} the determinant-one coordinate
change
\[
 F(r)=\frac{r+1}{2r+3}.
\]
After a cyclic rotation the resulting triple is again of the required
form, with
\begin{equation}\label{eq:graded-assembly-descent}
 p'=p-q>0,\qquad q'=3q-2p>0,
 \qquad q'+2p'=q.
\end{equation}
Directly,
\[
 \gcd(p',q')=1,\qquad
 \kappa(p',q')=\kappa(p,q),\qquad
 \gcd(q',2)=g.
\]
Moreover $p'<p$ and $q'<q$.  This coordinate change exchanges
$\lambda_0$ and $\lambda_1$, and the quotient construction is
reversible for the transported witness.  The coefficient space at
the moving third curve is still $V_2$; its two Alexander degrees
remain consecutive.  Repeating \eqref{eq:graded-assembly-descent}
therefore reaches the unit interval, or the exceptional pair $(3,2)$,
in finitely many steps.  Reversing the steps proves the original
triangle with dimensions $(q+2p,q,2)$.

For $(p,q)=(3,2)$, the evaluation triangle itself is
\[
 \beta_\infty\otimes\HF(\beta_\infty,\beta_{1/2})
 \longrightarrow\beta_{1/2}
 \longrightarrow\beta_{-3/2}
 \longrightarrow
 \bigl(\beta_\infty\otimes\HF(\beta_\infty,\beta_{1/2})\bigr)[1].
\]
For either witness, give the evaluation coefficient space its
intersection-generator grading. Each coordinate projection has degree
opposite to its generator, so evaluation is homogeneous and its cone
is the graded twist. Tensoring this $(4,1,1)$ triangle with
$\K_{(0,0)}\oplus\K_{(1,1)}$ gives $(8,2,2)=(q+2p,q,2)$ with the
required bidegrees at the third vertex.

For a fixed $p/q$, all coefficients and inverses used in the finitely
many Farey and quotient steps lie in a common finite extension
$\K/\FF$. This defines the triangle and its homogeneous homotopies
over $\K$. Conversely, forgetting the Alexander grading and applying
Proposition~\ref{prop:numerical} gives the necessary bound
$\kappa\leq2g^2$.
\end{proof}

\section*{Use of AI and computational tools}
The author used GPT-Astra extensively in developing and testing the local
exact-triangle constructions.  Following the author's combinatorial
proposal, the tool assisted in exploring special cases of
Conjecture~\ref{conj:general}, constructing coefficient matrices and
verification programs, and formulating and developing the proofs in
Proposition~\ref{prop:unit-matrices} and Appendices~\ref{app:coefficient-construction}
and~\ref{app:full-alexander}. Its contribution to these appendices was substantial and
went beyond language editing; its contribution to the mathematical
content of the other sections was limited and marginal. The two appendices thus reflect the main content contributions by GPT-Astra.

The tool also assisted
with drafting, literature searches, proof checks and revisions throughout
the manuscript. The finite computations reported here use exact
arithmetic, while such  computer-assisted checks are distinguished from the
general proofs. The author takes responsibility for the content of
the paper, including all material produced with the assistance of
these tools.

\begingroup

\endgroup


\begin{thebibliography}{99}
\small\raggedright
\setlength{\itemsep}{2pt}
\setlength{\parsep}{0pt}
\markboth{References}{References}
\bibitem{AE20}
A.~Alishahi and E.~Eftekhary,
\emph{Knot Floer homology and the unknotting number},
Geom.\ Topol.\ \textbf{24} (2020), no.~5, 2435--2469.
\href{https://doi.org/10.2140/gt.2020.24.2435}{doi:10.2140/gt.2020.24.2435}.

\bibitem{Ef-LFH}
E.~Eftekhary,
\emph{Longitude Floer homology and the Whitehead double},
Algebr.\ Geom.\ Topol.\ \textbf{5} (2005), 1389--1418.
\href{https://doi.org/10.2140/agt.2005.5.1389}{doi:10.2140/agt.2005.5.1389}.

\bibitem{Ef-surgery}
E.~Eftekhary,
\emph{Heegaard Floer homology and Morse surgery},
Preprint (2006), \href{https://arxiv.org/abs/math/0603171}{arXiv:math/0603171}.

\bibitem{Eft25}
E.~Eftekhary,
\emph{Rational tangle replacements and knot Floer homology},
J.\ Symplectic Geom.\ \textbf{23} (2025), no.~2, 285--308. \href{https://arxiv.org/abs/2203.09319}{arXiv:2203.09319}.

\bibitem{E25}
E.~Eftekhary,
\emph{Skein exact triangles in knot Floer homology},
Preprint (2025), \href{https://arxiv.org/abs/2509.08317}{arXiv:2509.08317}.

\bibitem{EftTor}
E.~Eftekhary,
\emph{Tangle replacements and knot Floer homology torsions},
J.\ Topol.\ (2026), published online 12 November 2026.
\href{https://doi.org/10.1112/topo.70112}{doi:10.1112/topo.70112}.

\bibitem{ES26}
E.~Eftekhary and M.~Souri,
\emph{Holomorphic triangles in the Heegaard Floer pillowcase},
Preprint (2026), \href{https://arxiv.org/abs/2610.21153}{arXiv:2610.21153}.

\bibitem{HL-surgery}
M.~Hedden and A.~S.~Levine,
\emph{A surgery formula for knot Floer homology},
Quantum Topol.\ \textbf{15} (2024), no.~2, 229--336.
\href{https://doi.org/10.4171/QT/188}{doi:10.4171/QT/188}.

\bibitem{ILM25}
D.~Iltgen, L.~Lewark and L.~Marino,
\emph{Khovanov homology and rational unknotting},
Quantum Topol.\ \textbf{16} (2025), no.~4, 655--741.
\href{https://doi.org/10.4171/QT/244}{doi:10.4171/QT/244}.

\bibitem{Manolescu}
C.~Manolescu,
\emph{An unoriented skein exact triangle for knot Floer homology},
Math.\ Res.\ Lett.\ \textbf{14} (2007), no.~5, 839--852; see also the author's \href{https://web.stanford.edu/~cm5/exact_errata.pdf}{erratum}.

\bibitem{MZ23}
D.~McCoy and R.~Zentner,
\emph{The Montesinos trick for proper rational tangle replacement},
Proc.\ Amer.\ Math.\ Soc.\ \textbf{151} (2023), 1811--1822.
\href{https://doi.org/10.1090/proc/16246}{doi:10.1090/proc/16246}.

\bibitem{OSdisks}
P.~S.~Ozsv\'ath and Z.~Szab\'o,
\emph{Holomorphic disks and topological invariants for closed three-manifolds},
Ann.\ of Math.\ (2) \textbf{159} (2004), no.~3, 1027--1158.
\href{https://doi.org/10.4007/annals.2004.159.1027}{doi:10.4007/annals.2004.159.1027}.

\bibitem{OS}
P.~S.~Ozsv\'ath and Z.~Szab\'o,
\emph{Holomorphic disks and three-manifold invariants: properties and applications},
Ann.\ of Math.\ (2) \textbf{159} (2004), no.~3, 1159--1245.
\href{https://doi.org/10.4007/annals.2004.159.1159}{doi:10.4007/annals.2004.159.1159}.

\bibitem{OSknots}
P.~S.~Ozsv\'ath and Z.~Szab\'o,
\emph{Holomorphic disks and knot invariants},
Adv.\ Math.\ \textbf{186} (2004), no.~1, 58--116.

\bibitem{OStri}
P.~S.~Ozsv\'ath and Z.~Szab\'o,
\emph{Holomorphic triangles and invariants for smooth four-manifolds},
Adv.\ Math.\ \textbf{202} (2006), no.~2, 326--400.

\bibitem{OSSkein}
P.~S.~Ozsv\'ath and Z.~Szab\'o,
\emph{On the skein exact sequence for knot Floer homology},
Preprint (2007), \href{https://arxiv.org/abs/0707.1165}{arXiv:0707.1165}.

\bibitem{OSlinks}
P.~S.~Ozsv\'ath and Z.~Szab\'o,
\emph{Holomorphic disks, link invariants and the multi-variable Alexander polynomial},
Algebr.\ Geom.\ Topol.\ \textbf{8} (2008), no.~2, 615--692.
\href{https://doi.org/10.2140/agt.2008.8.615}{doi:10.2140/agt.2008.8.615}.

\bibitem{OSrational}
P.~S.~Ozsv\'ath and Z.~Szab\'o,
\emph{Knot Floer homology and rational surgeries},
Algebr.\ Geom.\ Topol.\ \textbf{11} (2011), 1--68.
\href{https://doi.org/10.2140/agt.2011.11.1}{doi:10.2140/agt.2011.11.1}.

\bibitem{GridBook}
P.~S.~Ozsv\'ath, A.~I.~Stipsicz and Z.~Szab\'o,
\emph{Grid homology for knots and links},
Mathematical Surveys and Monographs, vol.~208, American Mathematical Society, Providence, RI, 2015.

\bibitem{OSSunoriented}
P.~S.~Ozsv\'ath, A.~I.~Stipsicz and Z.~Szab\'o,
\emph{Unoriented knot Floer homology and the unoriented four-ball genus},
Int.\ Math.\ Res.\ Not.\ IMRN (2017), no.~17, 5137--5181.

\bibitem{PW}
I.~Petkova and C.-M.~M.~Wong,
\emph{Skein relations for tangle Floer homology},
Quantum Topol.\ \textbf{11} (2020), no.~1, 119--225.
\href{https://doi.org/10.4171/QT/134}{doi:10.4171/QT/134}.

\bibitem{Rasmussen}
J.~A.~Rasmussen,
\emph{Floer homology and knot complements},
Ph.D. thesis, Harvard University, 2003. \href{https://arxiv.org/abs/math/0306378}{arXiv:math/0306378}.

\bibitem{SarkarIndex}
S.~Sarkar,
\emph{Maslov index formulas for Whitney $n$-gons},
J.\ Symplectic Geom.\ \textbf{9} (2011), no.~2, 251--270.
\href{https://doi.org/10.4310/JSG.2011.v9.n2.a5}{doi:10.4310/JSG.2011.v9.n2.a5}.

\bibitem{Seidel}
P.~Seidel,
\emph{Fukaya categories and Picard--Lefschetz theory},
Zurich Lectures in Advanced Mathematics, European Mathematical Society, Z\"urich, 2008.

\bibitem{height}
The Stacks Project Authors,
\emph{The Stacks Project},
Lemma 10.60.12, Tag \href{https://stacks.math.columbia.edu/tag/0BBZ}{0BBZ}.

\bibitem{VVW}
D.~S.~Vela-Vick and C.-M.~M.~Wong,
\emph{An unoriented skein relation via bordered--sutured Floer homology},
J.\ Symplectic Geom.\ \textbf{19} (2021), no.~6, 1495--1561.
\href{https://doi.org/10.4310/JSG.2021.v19.n6.a4}{doi:10.4310/JSG.2021.v19.n6.a4}.

\bibitem{Wong}
C.-M.~M.~Wong,
\emph{Grid diagrams and Manolescu's unoriented skein exact triangle for knot Floer homology},
Algebr.\ Geom.\ Topol.\ \textbf{17} (2017), no.~3, 1283--1321.
\href{https://doi.org/10.2140/agt.2017.17.1283}{doi:10.2140/agt.2017.17.1283}.

\bibitem{ZemkeQS}
I.~Zemke,
\emph{Quasi-stabilization and basepoint moving maps in link Floer homology},
Algebr.\ Geom.\ Topol.\ \textbf{17} (2017), 3461--3518.
\href{https://doi.org/10.2140/agt.2017.17.3461}{doi:10.2140/agt.2017.17.3461}.

\bibitem{ZemkeGr}
I.~Zemke,
\emph{Link cobordisms and absolute gradings on link Floer homology},
Quantum Topol.\ \textbf{10} (2019), no.~2, 207--323.
\href{https://doi.org/10.4171/QT/124}{doi:10.4171/QT/124}.

\bibitem{ZemkeSurgery}
I.~Zemke,
\emph{A general Heegaard Floer surgery formula},
Adv.\ Math.\ \textbf{480} (2025), Paper No.~110489.
\href{https://doi.org/10.1016/j.aim.2025.110489}{doi:10.1016/j.aim.2025.110489}.

\bibitem{Zib20}
C.~Zibrowius,
\emph{Peculiar modules for 4-ended tangles},
J.\ Topol.\ \textbf{13} (2020), no.~1, 77--158.
\href{https://doi.org/10.1112/topo.12120}{doi:10.1112/topo.12120}.

\end{thebibliography}
\end{document}